\documentclass[reqno]{amsart}
\usepackage[all]{xy}

\usepackage[a4paper, top=2.4cm,bottom=2.4cm,left=2.4cm,right=2.4cm,marginparwidth=1.75cm]{geometry}
\usepackage{graphicx}
\usepackage{tikz}
\usetikzlibrary{knots}
\usepackage{amssymb}
\usepackage{amsmath}
\usepackage{float}
\usepackage{tikz-cd}
\usepackage[dvipsnames]{xcolor}
\usepackage{graphicx}
\usepackage{amsfonts}
\usepackage{eucal}
\usepackage{amsthm}
\usepackage{nicematrix}
\usepackage{stmaryrd}
\usepackage{pinlabel}
\usetikzlibrary{arrows.meta,3d}
\usepackage[colorlinks=true, allcolors=Blue]{hyperref}
\graphicspath{ {./images/} }
 \usepackage{quiver}
 \usepackage{enumitem}
 \usepackage{multirow}

\theoremstyle{definition}
\newtheorem{theorem}{Theorem}[section]
\newtheorem{define}[theorem]{Definition}
\newtheorem{notation}[theorem]{Notation}

\newtheorem{warning}[theorem]{Warning}

\newtheorem{example}[theorem]{Example}
\newtheorem{remark}[theorem]{Remark}

\newtheorem{lemma}[theorem]{Lemma}

\newtheorem{open problem}[theorem]{Open Problem}

\theoremstyle{plain}
\newtheorem{corollary}[theorem]{Corollary}
\newtheorem{proposition}[theorem]{Proposition}

\newtheoremstyle{indented}{5pt}{5pt}{\slshape}
  {20pt}
  {\bfseries}
  {.}
  {10mm}
  {}
\theoremstyle{indented}

\newcommand{\Biq}{\mathrm{Biq}}
\newcommand{\Gc}{\mathcal{G}}

\DeclareMathOperator{\GL}{GL}
\DeclareMathOperator{\Coeq}{Coeq}

\DeclareMathOperator{\Rels}{Rels}
\DeclareMathOperator{\Arcs}{Arcs}
\DeclareMathOperator{\Tube}{Tube}

\newcommand{\B}{\EuScript{B}}
\newcommand{\M}{\EuScript{M}}

\newcommand{\Lh}{ \mathbb{L}}
\newcommand{\Mh}{\mathbb{M} }

\newcommand{\C}{\EuScript{C}}

\newcommand{\Aut}{\mathrm{Aut}}

\newcommand{\Top}{\mathbf{Top}}
\renewcommand{\L}{\mathcal{L}}

\newcommand{\W}{\mathrm{W}}
\newcommand{\WB}{\mathrm{WB}}
\newcommand{\Z}{\mathbb{Z}}
\newcommand{\R}{\mathbb{R}}

\newcommand{\x}{{\boldsymbol{x}}}

\DeclareMathOperator{\Hom}{Hom}

\newcommand{\tikzlangle}[1][2ex]{%
  \tikz[baseline={(0,#1 -2.5)}]{
    \draw[line width=0.6pt] 
      (0.2,0) -- (0,#1) -- (0.2,2*#1);
  }%
}

\newcommand{\tikzrangle}[1][2ex]{%
  \tikz[baseline={(0,#1 -2.5)}]{
    \draw[line width=0.6pt] 
      (0,0) -- (0.2,#1) -- (0,2*#1);
  }%
}

\newcommand{\lb}{|}
\newcommand{\rb}{{|}}
\newcommand{\ignore}[1]{}

\title{A Higher Peripheral System for Welded Links}
\author{George Altmann,\quad Cristina %Ana-Maria 
Anghel,\quad Jo\~ao Faria Martins }
\date{\today}

\usepackage{todonotes}
\usepackage{wrapfig}

\begin{document}


\begin{abstract}
We develop a higher order homotopy invariant for welded links, which we call the \emph{fundamental $\pi$-module.} This invariant is strictly stronger than the usual Wirtinger group and contains higher order homotopical information that is not seen in the Wirtinger groups. Indeed, we give pairs of welded links that are not distinguished by their Wirtinger group but are separated by their fundamental $\pi$-module.
We then use this  fundamental $\pi$-module framework to build \emph{higher order peripheral structures} for welded links. We initially formulate our constructions combinatorially, and then provide purely topological models in terms of the action of the fundamental group of the complement of the tube of a welded link on its second homotopy group. We then move to the  fundamental group of the free loop spaces of the complement of the tube of a welded knot, which is where the higher peripheral structure of a welded link naturally takes place. 

Finally we show that higher peripheral systems retain more homotopical information than the classical one. We do so by exhibiting welded knots with trivial classical longitudes but nontrivial higher longitudes. This opens up a new perspective for the study of welded links, by higher order invariants whose combinatorial definition makes them computable and their topological model provides new geometrical data which was not seen by classical invariants.

\end{abstract}

\maketitle

\section{Introduction}

{In this paper we construct higher-homotopy invariants of welded links and define their `higher-order' peripheral structures, using fundamental groups of free loop spaces.} For classical knots, the \emph{peripheral structure} consisting of the \emph{knot group}, $\pi_1(S^3\setminus K)$,  along with the homotopy classes, $m,l \in \pi_1(S^3\setminus K)$,  of a meridian and  longitude, is a complete knot invariant. Knot complements, in $S^3$, are aspherical, and hence the knot group classifies the homotopy type of the complement. 

However, for a welded knot diagram $D$, the analogue of the knot complement is the complement of its tube, $\Tube(D)$, in $\R^4$, which is in general not aspherical. For a welded link diagram $D$,  its Wirtinger group, $\W(D)$, is a knot invariant, geometrically corresponding to the fundamental group of the complement of the tube, $\Tube(D)$, of $D$ in $\R^4$. Indeed, there are examples of pairs of welded knots with the same Wirtinger group that are distinguished by higher order homotopy information; see \cite{kauffman2008invariants,FM-CRs} and \cite{Plotnick-Sociu,Sociu-ribbon}.

{\bf Main results:} Our idea is to define new invariants of welded knots using higher order homotopical information arising from the complement of their tube. We show that these can be computed combinatorially, similarly to the case of the peripheral structure of a classical knot (which can be described via the well-known Wirtinger presentation). Our main results are the following.
\begin{itemize}
    \item (Theorem~\ref{thm: (introduction) fundamental module}) We enhance the Wirtinger group, $\W(D)$, of a welded link diagram $D$ with a $\Z[\W(D)]$-module $B(D)$. We prove that the two-sorted structure (here called a \emph{$\pi$-module} \cite{damiani2021canonical}: a group acting on an abelian group) is a welded knot invariant, which we call the \emph{fundamental $\pi$-module of $D$}, consisting of the triple $\B(D):=(\W(D),B(D),\rhd)$, where $\rhd$ is the action of $\W(D)$ on $B(D)$ .
    \item (Theorem~\ref{thm:(introduction) injectivity}) We give a topological interpretation of this invariant, by showing that $\B(D)$ embeds faithfully in the $\pi$-module obtained from $\pi_1\bigl(\R^4 \setminus \Tube(D)\bigl )$  acting on $\pi_2\bigl(\R^4 \setminus \Tube(D)\bigl)$. The submodule  of $\pi_2\bigl(\R^4 \setminus \Tube(D)\bigl)$ that is the image of the embedding $B(D) \to \pi_2\big(\R^4 \setminus \Tube(D)\big)$ intuitively consists of the  `locally realisable' elements of  $\pi_2\big(\R^4 \setminus \Tube(D)\big)$. These elements are  defined in terms of `balloons' containing local tubular sections of $\Tube(D)$ \cite{bullivant2018representations,damiani2021canonical}, as explained in Subsection \ref{sec:top-realize}.
    \item (Theorem~\ref{thm: (introduction) higher peripheral system} and Theorem~\ref{thm: (introduction) loop space}) We interpret the semidirect product $\W(D)\ltimes B(D)$ as a subgroup of the fundamental group of the free loop space of $\R^4 \setminus \Tube(D)$ and use this formulation to define a \emph{higher peripheral system} of welded knots. This enhances the invariant \(\B(D)\) with \emph{higher meridian and longitude} elements in the group $\W(D)\ltimes B(D)$, whose projection to the Wirtinger group recovers the classical peripheral system of a welded knot.
    \item (Subsection \ref{subsection: Higher structures are more powerfull than classical structures}) Finally we give examples that show that $\B(D)$ is strictly stronger than $\W(D)$ alone in distinguishing welded links, and that there are cases of welded knots with trivial longitude but non-trivial higher longitude.
\end{itemize}

\subsection{Motivation}

\

A \emph{welded link} is an equivalence class of oriented virtual link diagrams (henceforth called \emph{welded link diagrams}), considered up to classical Reidemeister moves, virtual Reidemeister moves, mixed moves, and the over-passing forbidden move, recalled in Subsection~\ref{sec:def-welded}. As observed in \cite{satoh2000virtual}, there is a \emph{tube map}, sending a welded link diagram $D$ to a knotted surface $\Tube(D)\subset \R^4$, consisting of $n$ oriented knotted tori in $\R^4$, where $n$ is the number of components of $D$; see \cite{satoh2000virtual,audoux2016welded}. The tube map is defined via the local process sketched below \eqref{eq:tubemap}. Here, on the left-hand sides, we have a welded link diagram $D$ in the vicinity of a crossing, and on the right-hand sides we have a section of the corresponding \emph{broken surface diagram} \cite{Carter-Saito} of $\Tube(D)$. Equivalent welded link diagrams hence have isotopic tubes.

\begin{equation}
    \centering
    \begin{tikzpicture}[scale=0.9, line width=1pt, >=stealth, baseline=(current bounding box.center)]

\draw (0,1) -- (0.4,0.6) ;
\draw [->](0.6,0.4) -- (1,0); 
\draw[white, line width=4pt] (0,0) -- (1,1); 
\draw [<-](0,0) -- (1,1); 

\node at (1.5,0.5){ $\mapsto$};

\node at (2.75,0.5){\includegraphics[scale = 0.6]{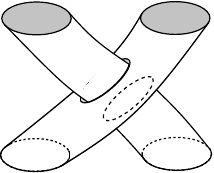}};

\begin{scope}[xshift = 5.5cm]

\draw [->](0.6,0.4) -- (1,0); 
\draw [<-](0,0) -- (1,1);
\draw[white, line width=8pt] (0,1) -- (1,0); 
\draw [->](0,1) -- (1,0) ;

\node at (1.5,0.5){ $\mapsto$};

\node at (2.75,0.5){\includegraphics[scale = 0.6]{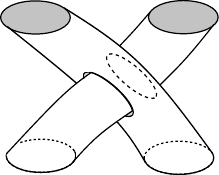}};
    
\end{scope}

\begin{scope}[xshift = 11cm]

 \draw[<-] (0,0) -- (1,1); 
  \draw[<-] (1,0) -- (0,1);
  \draw (0.5,0.5) circle (0.1);

\node at (1.5,0.5){ $\mapsto$};

\node at (2.75,0.5){\includegraphics[scale = 0.6]{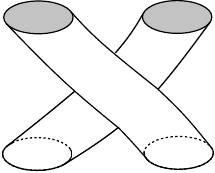}};
    
\end{scope}

\end{tikzpicture}
    \label{eq:tubemap}
\end{equation}

To each welded link diagram $D$, we can associate its \emph{Wirtinger group} $\W(D)$; see, for example, \cite{KAUFFMAN1999663,satoh2000virtual,audoux2023welded} and many other references. This group is defined combinatorially from $D$, via a presentation that associates a generator to each arc of $D$ and relations corresponding to the crossings, as shown later in Equation \eqref{eq:Wirtinger}. 
 The isomorphism class of $\W(D)$ is then an invariant of welded links. In fact, $ \W(D)\cong \pi_1\bigl(\R^4\setminus \Tube(D)\bigr)$.  

\begin{wrapfigure}{r}{0.22\textwidth} 
\setlength{\columnsep}{1pt}
\centering 
   \begin{tikzpicture}   
    \node at (0,0) {\includegraphics[width=0.2\textwidth]{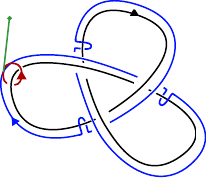}};
    \node at (-1.1,-0.05) {\small \textcolor{red}{\(m\)}};
     \node at (-1.55,-0.7) {\small \textcolor{blue}{\(l\)}};
    \end{tikzpicture}
    \end{wrapfigure}
\subsubsection{Classical peripheral systems} The peripheral system of a classical (one-component) knot $K$ is defined as the triple $\big(\pi_1(S^3\setminus K),m,l\big)$, consisting of the knot group, the meridian, $m$, and longitude, $l$, which we fix to have zero linking number with $K$. To explicitly define $(m,l)$,  we need to specify base-point data, therefore the pair $(m,l)$ is defined up to simultaneous conjugation by elements of the knot group. The peripheral system is a complete knot invariant \cite{waldhausen1968irreducible}.  In the figure on the right, we show how $m$ and $l$ look like for the trefoil, \cite{eisermann2007knot}. (The additional turns around the knot are there to ensure that the longitude $l$ has zero linking number with $K$.)

The peripheral system for knots can naturally be extended to welded knots as shown in \cite{winter2009classification}, and more recently in \cite{audoux2024characterization}. To the best of our knowledge, at the time of writing, it remains an open problem whether the peripheral system is a complete invariant of welded knots. 

In this paper, we intend to move in a separate direction and instead define higher order versions of the Wirtinger group of a welded knot and its associated peripheral structures.

\subsubsection{ $\pi$-module structures} In order to construct higher-homotopy counterparts of the Wirtinger group, we work with $\pi$-modules $(G,A,\rhd)$ \cite{damiani2021canonical}. These consist of a group $G$, an abelian group $A$, and an action $\rhd$ of $G$ on $A$ by automorphisms.  We have a category $\pi\mathbf{Mod}$ whose objects are $\pi$-modules and 
whose morphisms are pairs consisting of a group homomorphism and an abelian-group homomorphism preserving the actions (in the obvious way). Every \(\pi\)-module functorially gives rise to a semidirect product of groups, \(G\ltimes_{\rhd}A\). However, this functor is not full, and passing to the semidirect product forgets the distinguished two-sorted structure of the \(\pi\)-module. Thus, \(\pi\)-modules generally retain more information than their associated semidirect products and are often more convenient to work with. In particular, a \(\pi\)-module may admit a finite presentation, in a sense made precise later, even when the corresponding semidirect product is not finitely presentable.

 Any pointed space $(X,x)$ has a fundamental $\pi$-module, $\pi_{(1,2)}(X,x)$, given by the usual action of $\pi_1(X,x)$ on $\pi_2(X,x)$.
The \(\pi\)-module \(\pi_{(1,2)}(X,x)\) does not determine the full homotopy $2$-type of \((X,x)\), since the associated \(k\)-invariant, also known as the first Postnikov invariant, of $X$, $k(X)\in H^3\big (\pi_1(X,x),\pi_2(X,x)\big )$, is not encoded in \(\pi_{(1,2)}(X,x)\).
Nevertheless, \(\pi_{(1,2)}(X,x)\) determines the fundamental group, $\pi_1\big (\mathcal{L}(X),c_x \big)$ of the free loop space, $\mathcal{L}(X)$,  of $X$, based at the constant loop $c_x$ at $x$. Here $\mathcal{L}(X)$ is the space \(\Top(S^1,X)\) of continuous maps from \(S^1\) to \(X\) endowed with the compact-open topology. Explicitly, there is a  canonical isomorphism 
\[ \pi_1(\mathcal{L}(X),c_x)\cong \pi_1(X,x)\ltimes \pi_2(X,x). \]

This last observation is a crucial step in our development of higher-order peripheral structures of welded knots and links. It allows peripheral data to be lifted from the complement of a tube to its free loop space, where information from both \(\pi_1\) and \(\pi_2\) appears naturally. Our higher peripheral structures arise precisely from this perspective, defined in terms of the free loop spaces of the complement of tubes in $\R^4$.

\subsubsection{Free loop-space peripheral structures}

Geometrically, the  peripheral structure for a (one-component) oriented knot, $K\subseteq S^3$, arises from the boundary of a regular neighbourhood $\nu(K)$ of $K$. Choosing a certain parametrisation gives a map $S^1\times S^1 \cong \partial \nu(K) \xrightarrow{\iota}S^3 \setminus K,$ defined up to isotopy from \(K\), from which we obtain the meridian and longitude by considering the images of (a choice of) generators under the induced maps of fundamental groups. Details can be found, e.g. in \cite[Chapter 3]{BurdeZieschangHeusener+2013}. Since $S^3\setminus K$ is aspherical, the embedded torus \(\partial \nu(K)\) can be recovered up to homotopy from the meridian and longitude, and hence  there is little reason to consider the maps induced on higher homotopy groups.

Moving one dimension up,  we address embeddings of a torus into manifolds with non-trivial higher homotopy groups. Importantly, when dealing with maps from the torus \(S^1 \times S^1\) into spaces with non-trivial second homotopy group, restricting to the induced map on fundamental groups is no longer sufficient to classify the map itself. An important example is the following. Let $X$ denote the complement of the unlink, lying in the interior of $D^3$ (as depicted in the diagrams below). Consider isotopy invariants of embeddings of $S^1 \times S^1$ inside $X$ (note that we are considering isotopy of maps, and not of subsets of $X$, which given that the mapping class group of the torus is $\mathrm{SL}(2,\mathbb{Z})$ means we are not simply considering oriented knotted tori inside $X$). 
For notation, let $S^1_\gamma$ and $S^1_l$ be two copies of $S^1$, and consider the three embeddings, $\mathcal{F}_1$, $\mathcal{F}_2$ and $\mathcal{F}_3$, of the torus $S^1_\gamma \times S^1_l$ into $X$ sketched in the figure below. 
(In all figures, the restriction of $\mathcal{F}_i$ to a slice $S^1_\gamma \times \{z\}$ parametrizes a contractible loop in $X$.)  \begin{center}
    \begin{tikzpicture}
    \node at (0,0) {\includegraphics[scale=1.5]{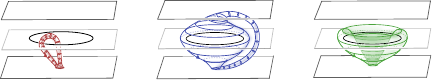}};
    \node at (-4,-1.25) {\small \(\mathcal{F}_1\)};
    \node at (0,-1.25) {\small \(\mathcal{F}_2\)};
    \node at (4,-1.25) {\small \(\mathcal{F}_3\)};
\end{tikzpicture}
\end{center}
It is clear that the induced maps on fundamental groups are not sufficient to tell $\mathcal{F}_1$ and $\mathcal{F}_3$ apart. Indeed, given the standard isomorphism $\pi_1(X)\cong \langle t \rangle=\{t^n: n \in \Z\}$, both longitudes are given by the generator \(t\). 

In this paper, we move on to the point of view of free loop spaces. Instead of directly considering $\mathcal{F}_1, \mathcal{F}_2, \mathcal{F}_3$, we `curry' these to maps  $\mathcal{F}'_1, \mathcal{F}'_2, \mathcal{F}'_3 \colon S^1_l \to \mathcal{L}(X)$, as indicated in the diagrams. The group $\pi_2\big(X\big)$ is isomorphic to the additive group of the ring $\mathbb{Z}[t,t^{-1}]$, and hence (using the fact that \(\gamma:= \mathcal{F}_i|_{S_\gamma \times \{0\}}\) is contractible) $\pi_1\big(\mathcal{L}(X), \gamma\big)\cong \langle t \rangle \ltimes \mathbb{Z}[t,t^{-1}]$. Then, let $L_1, L_2,L_3\in  \langle t \rangle \ltimes \mathbb{Z}[t,t^{-1}] $ be defined as the images of the positive generator of $\pi_1(S^1_l)$ under the homomorphisms (of fundamental groups) induced by the maps $\mathcal{F}'_1, \mathcal{F}'_2, \mathcal{F}'_3 \colon S^1_l \to \mathcal{L}(X)$. We obtain \begin{align*}
L_1=(t,0), && L_2=(1,1), && L_3=(t,1). 
\end{align*}
We can see that the loop-space peripheral-like structure is in this case strictly stronger than the usual one, and is able to distinguish the maps \(\mathcal{F}_1\) and \(\mathcal{F}_3\).

\subsection{The fundamental $\pi$-module of a welded link} We now explain our main results, which rely on the construction of a new invariant that we call ``the fundamental $\pi$-module''. First, we enhance the Wirtinger group \(\W(D)\) of a welded link diagram \(D\) with a \(\Z[\W(D)]\)-module structure using combinatorial techniques based on the diagram, as follows.

Let \(\mathbb{Z}[\W(D)]\{\Arcs(D)\}\) be the free \(\mathbb{Z}[\W(D)]\)-module with basis the set of arcs of the diagram (here \(\mathbb{Z}[\W(D)]\) is the group ring of $W(D)$). We define the $\mathbb{Z}[\W(D)]$-module \(B(D)\) as the quotient module of \(\mathbb{Z}[\W(D)]\{\Arcs(D)\}\) by a set of relations induced by each crossing \eqref{eq:higherrel}. 

Then, in Definition~\ref{def: fundamental pi-module} we introduce the \emph{fundamental \(\pi\)-module} of the welded link diagram \(D\) as the triple: \[\B(D):= (\W(D),B(D),\rhd ).\] 
\begin{theorem}\label{thm: (introduction) fundamental module}
    The isomorphism class of the fundamental \(\pi\)-module is a well-defined  invariant of welded links. For a given welded link \(L\), we denote by \(\hat{\B}(L)\) the isomorphism class of its fundamental \(\pi\)-module.
\end{theorem}

 We use $\pi$-modules in order to construct further invariants, as follows. By construction, given a welded link diagram $D$, the \(\pi\)-module \(\B(D)\) is finitely presented, in the sense that \(\W(D)\) is finitely presented as a group, and \(B(D)\) is finitely presented as a \(\mathbb{Z}[\W(D)]\)-module. This means that, for every finite \(\pi\)-module \((G,A,\rhd)\), the set of \(\pi\)-module morphisms \(\B(D)\to (G,A,\rhd)\) is finite, and easily computable. 

\begin{proposition}
    Given a finite \(\pi\)-module \((G,A,\rhd)\), we have a \emph{counting invariant}, \(I_{(G,A,\rhd)}\), of welded links, $L$. This is defined so that if $D$ is a diagram of $L$ then $I_{(G,A,\rhd)}(L)$  is the number of \(\pi\)-module morphisms \(\B(D)\to (G,A,\rhd)\).
\end{proposition}

This counting invariant allows us to prove that certain pairs of $\pi$-modules, \(\B(D)\) and \(\B(D')\), are not isomorphic, and hence that \(D\) and \(D'\) represent non equivalent  welded links. 

\begin{proposition}
    There exist examples of pairs of welded links, $L$ and $L'$, with isomorphic Wirtinger groups,  but with non-isomorphic fundamental \(\pi\)-modules.
\end{proposition}

\begin{figure}[H]
    \begin{tikzpicture}[scale = 0.4, line width=1pt, >=stealth, baseline=(current bounding box.center)]
\draw[black,line width =1,-stealth] (0,0) .. controls +(0,1) and +(-1,0) ..
(1.5,3.1);
\draw[black,line width =1] (0,0) .. controls +(0,-1) and +(-1,0) ..
(1.5,-2.6);
\draw[black,line width =1] (6.5,0) .. controls +(0,1) and +(1,0) ..
(5,3.1);
\draw[black,line width =1] (6.5,0) .. controls +(0,-1) and +(1,0) ..
(5,-2.6);
\draw[black,line width =1] (1.3,3.1).. controls +(1.5,0.01) and +(0,1) ..
(4,1.5);
\draw[white,double=black,line width = 2.5pt,double distance=1pt] (5,3.1) .. controls +(-1.5,-0.01) and +(0,1) ..
(2.5,1.5);
\draw[black,line width =1] (2.5,1.5) .. controls +(0,-1) and +(0,1) ..
(4,-1);
\draw[white,double=black,line width = 2.5pt,double distance=1pt] (4,1.5) .. controls +(0,-1) and +(0,1) ..
(2.5,-1);
\draw[black,line width =1] (2.5,-1) .. controls +(0,-1) and +(-1,0) ..
(5,-2.6)
;
\draw[white,double=black,line width = 2.5pt,double distance=1pt] (4,-1) .. controls +(0,-1) and +(1,0) ..
(1.5,-2.6);

\end{tikzpicture}\quad 
        \begin{tikzpicture}[scale = 0.35, line width=1pt, >=stealth, baseline=(current bounding box.center)]
    
\begin{scope}
\draw[black,line width =1,-stealth] (0.3,0) .. controls +(0,1) and +(-1,0) ..
(1.8,3.1);
\draw[black,line width =1] (0.3,0) .. controls +(0,-1) and +(-1,0) ..
(1.8,-2.6);

\draw[black,line width =1] (1.6,3.1).. controls +(1.5,0.01) and +(0,1) ..
(4,1);

\draw[black,line width =1] (2,1) .. controls +(0,-1) and +(0,1) ..
(3.5,-1.5);

;
\draw[black,line width =1] (2.6,-1.845) .. controls +(0,0) and +(0,-1.5) ..
(5.1,1)
;
\draw[white, line width =1](2.7,-1.85) -- (2.5,-1.886);
\draw[black,line width =1] (5.1,1) .. controls +(0,2) and +(1.7,0) ..
(1.5,3.9)
;

\draw[black,line width =1,] (-0.6,0) .. controls +(0,1.3) and +(-1.3,0) ..
(1.5,3.9);
\draw[black,line width =1] (-0.6,0) .. controls +(0,-1.3) and +(-1.3,0) ..
(1.5,-3.5);

\draw[black , line width =1] (2.201,-0.999) arc (135:278:0.49);

\draw[black,line width =1] (1.5,-3.5) .. controls +(1.7,0) and +(0,-1.7) ..
(4.5,-1.5);
\draw[black,line width =1] (4.5,-1.5) .. controls +(0,1.3) and +(0,-0.7) ..
(3.1,1);

\draw[black,line width =1] (3.1,1) .. controls +(0,0.7) and +(0,0) ..
(5,2);

\draw[white,double=black,line width = 2.5pt,double distance=1pt] (4,1) .. controls +(0,-1) and +(0,0) ..
(2.2,-1);

\draw[line width =1, ] (5,2) arc (-90:90:0.55);

\draw[white,double=black,line width = 2.5pt,double distance=1pt] (3.5,-1.5) .. controls +(0,-1) and +(1,0) ..
(1.8,-2.6);
\draw[white,double=black,line width = 2.5pt,double distance=1pt] (5,3.1) .. controls +(-1.5,-0.01) and +(0,1) ..
(2,1);

\draw[black, line width =1](3.47,-1.29) circle (8pt);
\draw[black, line width =1](4.25,-0.62) circle (8pt);
\draw[black, line width =1](3.86,1.68) circle (8pt);
\draw[black, line width =1](4.91,1.97) circle (8pt);

   \end{scope}

\end{tikzpicture} \qquad \quad  
\begin{tikzpicture}[scale=0.8, line width=1pt, >=stealth, baseline=(current bounding box.center)]

\draw[<-] (-1,1) arc[start angle=90,end angle=450,radius=1cm]; 
\draw[white, line width=10pt] (0,1.3) -- (-1,0.5);
\draw[->] (0,1) arc[start angle=90,end angle=450,radius=1cm]; 
\draw[white, line width=10pt] (0,1.3-1.8) -- (-0.65,0.5-1.4);
\draw[<-] (-1,1) arc[start angle=90,end angle=360,radius=1cm]; 

\end{tikzpicture}\quad
\begin{tikzpicture}[scale=0.8, line width=1pt, >=stealth, baseline=(current bounding box.center)]

\draw[<-] (-1,1) arc[start angle=90,end angle=450,radius=1cm]; 
\draw[white, line width=10pt] (0,1.3) -- (-1,0.5);
\draw[->] (0,1) arc[start angle=90,end angle=450,radius=1cm]; 
\draw (-0.5,-0.85) circle (0.12);
\end{tikzpicture}
\caption{\label{fig:knot-examples} Two pairs of welded links with the same Wirtinger group but distinguished by their fundamental $\pi$-modules. These are the: \emph{trefoil knot}, the \emph{Shin Satoh's knot}, the \emph{Hopf link} and the \emph{welded Hopf link}.}
\end{figure}
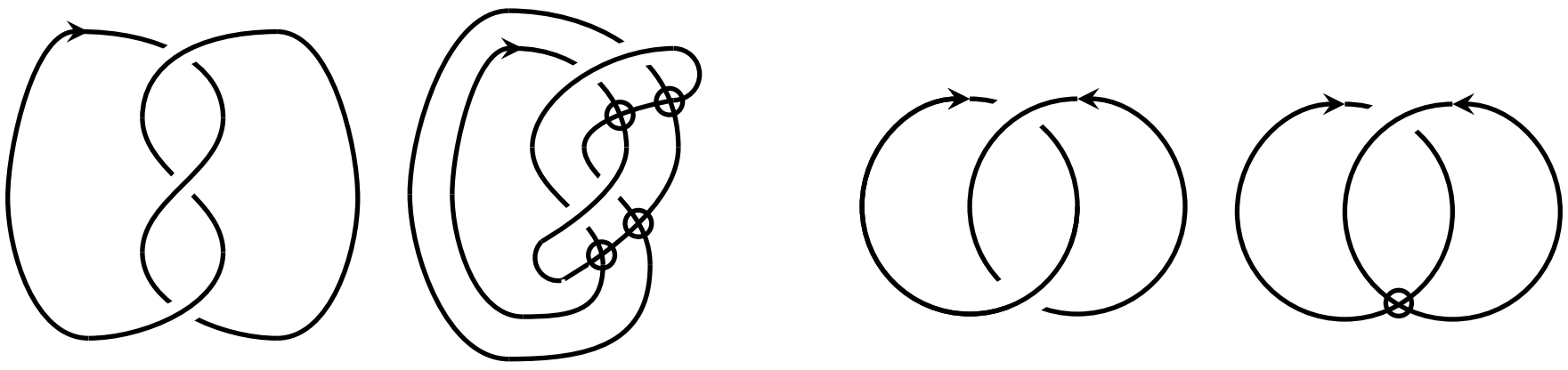

In Figure~\ref{fig:knot-examples}, we give diagrams for two pairs of welded links  with the same Wirtinger groups, but distinguished by their $\pi$-modules. (See Examples~\ref{ex: Shin Satoh's knot} and \ref{Example Hopflink}.)  
\noindent The first pair appears in \cite{satoh2000virtual}, as an example of a pair of non-equivalent welded knots with the same Wirtinger group. The Shin Satoh knot is obtained from the trefoil knot by adding a trivial one handle, \cite{satoh2000virtual,kauffman2008invariants}.

The $\pi$-module associated to the one-component unknot is $ (\langle t\rangle,\mathbb Z[t,t^{-1}],\rhd),$ with the obvious action by $\langle t\rangle$. Note that in this case the associated semidirect product is isomorphic to the wreath product \(\mathbb Z\wr\mathbb Z\), which is known not to be finitely presentable \cite{baumslag1961wreath,KROPHOLLER2016422}. This illustrates how  the $\pi$-modules arising here as invariants of welded links can be more computable than the corresponding semidirect products.

\subsection{Higher-order peripheral structures for welded links}
Having lifted the Wirtinger group of a welded link $D$ to a $\pi$-module, we now aim to lift the entire peripheral structure, $(\W(D),m_D,l_D)$.

Let $D$ be a welded knot diagram (i.e. with  a single component). We will enhance the classical peripheral system  with higher-order elements
\[ (m_D,M_D), (l_D,L_D) \in \W(D)\ltimes B(D). 
\] 
As the notation indicates, their  projections to \(\W(D)\) coincide with the usual meridian and longitude $m_D$ and $l_D$. To define the meridian and longitude, we must choose a `base arc' $a$ of \(D\), and the resulting pair is independent of  $a$, up to simultaneous conjugation in \(\W(D)\ltimes B(D)\). These elements will again be initially defined combinatorially from a welded knot diagram. The \emph{higher peripheral system} (Definition~\ref{higherperiphdef}) of a  welded knot diagram is then defined as the triple \(\big(\B(D), (m_D,M_D),(l_D,L_D) \big).\)
A higher peripheral system (for welded knots) consists of the data of a \(\pi\)-module \((G,A,\rhd)\), along with a pair of elements \((m,M),(l,L) \in G \ltimes_\rhd A\). 

We  define an equivalence between higher peripheral systems, $\big( (G,A,\rhd), (m,M),(l,L)\big )$ and \\$\big( (G',A',\rhd), (m',M'),(l',L')\big )$  as a \(\pi\)-module isomorphism \((\phi_1,\phi_2)\colon (G,A,\rhd) \to (G',A',\rhd')\), along with an element \(w \in G'\ltimes_{\rhd'} A'\) that simultaneously conjugates the images of \((m,M)\) to \((m',M')\) and \((l,L)\) to \((l',L')\) in the semidirect product.

 \begin{theorem}\label{thm: (introduction) higher peripheral system}
    The higher peripheral system, up to equivalence, is an invariant of welded links. 
\end{theorem}
\noindent We prove this using combinatorial techniques in Theorem~\ref{thm: higher periph is invariant}. Then we explain a geometric interpretation, in terms of the homotopy 2-type of the complement of the tube of a knot. 

 We can define peripheral structures for links with more than one component, with one pair, $(m_c,M_c),(l_c,L_c)$ for each component \(c\), each individually defined up to simultaneous conjugation in \(\W(D)\ltimes B(D)\).

\subsection{Topological interpretation of fundamental $\pi$-modules}\label{sec:top-realize} 
The main topological result identifies the Wirtinger group with the fundamental group of the tube complement, and embeds the balloon module into its second homotopy group, compatibly with the natural actions. 

\begin{theorem}\label{thm:(introduction) injectivity}
    There exists an injective \(\pi\)-module morphism \[\Psi^D\colon \B(D) \to \pi_{(1,2)}(\mathbb{R}^4\setminus \Tube(D)).\]
\end{theorem}

The proof of the theorem is given in Section~\ref{sec: toplogical interpretation} (Theorem~\ref{thm:main-top-int}) and Appendix~\ref{sec: proof of injectivity}. Locally, at an arc $a$, these maps have the form outlined in the figure below. The map from the Wirtinger group $\Psi_1^D\bigl([a]\bigl)$ is defined in the usual way to assign an element of $\pi_1\bigl(\R^4\setminus \Tube(D)\bigl)$ to $a \in \Arcs(D)$, providing an isomorphism, $\Psi_1^D\colon \W(D) \to  \pi_1\bigl(\R^4\setminus \Tube(D)\bigl)$.  On the other hand, $\Psi_2^D\bigl( [K_a]\bigl)$ parametrises a `balloon' containing the section $S^1\subset \Tube(D)$ corresponding to a point of $a$, away from the crossing, in its interior. (This \emph{balloons-and-hoops} construction is in \cite{bullivant2018representations,damiani2021canonical} and \cite{BarNatan}.)

 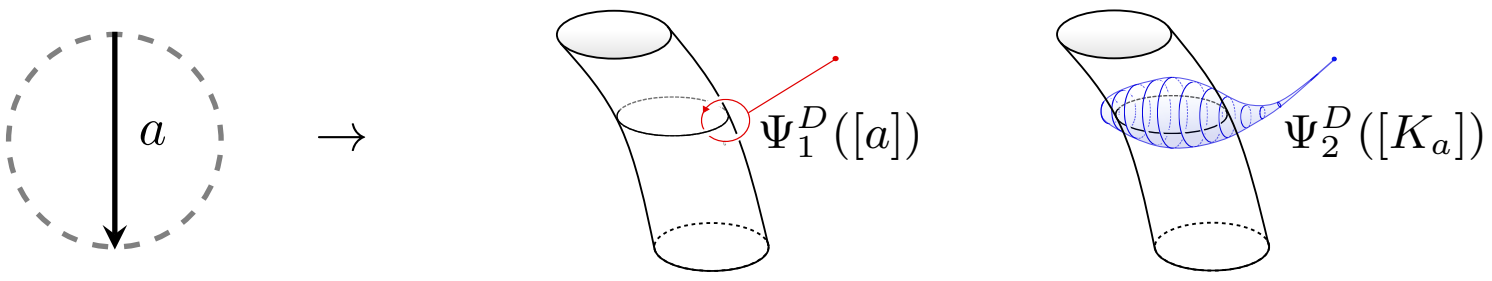
\begin{figure}[H]
    \centering

    \begin{tikzpicture}[scale=1, line width=1pt, >=stealth]

\draw[gray, dashed, line width =1](0,0.5) circle (20pt);
\draw [->](0,1.22) -- (0,-0.22); 

\node at (0.25,0.55){ $a$};
\node at (1.5,0.5){ $\to$};
\node at (4.8,0.55){\small $\Psi^D_1([a])$};
\node at (8.4,0.55){\small $\Psi^D_2([K_a])$};

\node at (5.5,0.5){\includegraphics[scale = 0.4]{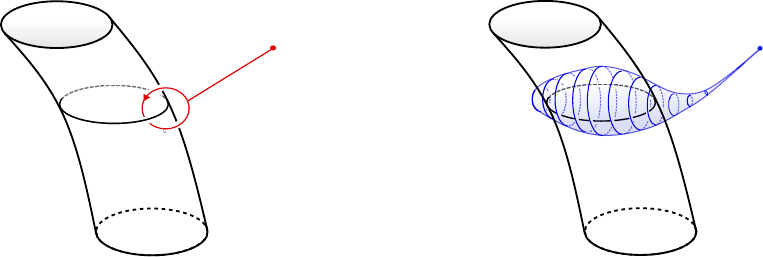}};

\end{tikzpicture}

    \caption{The images in \(\pi_1\big(\mathbb{R}^4\setminus \Tube(D)\big)\) and \(\pi_2\big(\mathbb{R}^4\setminus \Tube(D)\big)\) of the generators of \(\B(D)\).}
    \label{fig: sketch of top interp of pi module}
\end{figure}

 The $\Z[\W(D)]$-module relations defining \(B(D)\) then arise from the interaction of these balloons at the crossings of $D$. This immediately gives a morphism $\Psi^D\colon \B(D)\to \pi_{(1,2)}\big(\R^4\setminus \Tube(D)\big)$, of $\pi$-modules.
 That $\Psi_1^D\colon \W(D) \to \pi_{1}\big(\R^4\setminus \Tube(D)\big)$ is a group isomorphism follows from a simple application of the van Kampen theorem. The proof that $\Psi_2^D\colon B(D) \to \pi_{2}\big(\R^4\setminus \Tube(D)\big)$
 is injective  similarly uses the Brown--Higgins higher van Kampen Theorem for crossed modules, of groups,  \cite{BHS,Brown1999}.

 Unlike the fundamental group, the second homotopy group does not admit a simple van Kampen theorem allowing it to be reconstructed directly from local data. As a consequence, there can exist `global' elements of \(\pi_2(\R^4\setminus \Tube(D))\) that are not captured by this diagrammatic description. 
 However, the injection,   $\Psi_2^D\colon B(D)\to \pi_{2}\big(\R^4\setminus \Tube(D)\big)$ implies
 that every element of the combinatorially defined $\Z[\W(D)]$-module $B(D)$ can be interpreted as a genuine element of the second homotopy group of the complement of $\Tube(D)$.

\subsection{Topological model for the higher-order peripheral system}

\begin{wrapfigure}[11]{r}{0.2\textwidth} 
\setlength{\columnsep}{1pt}
\centering 
\vskip -5mm
\begin{tikzpicture}[scale=0.6]
    \node at (0,0) {\includegraphics[scale = 0.6]{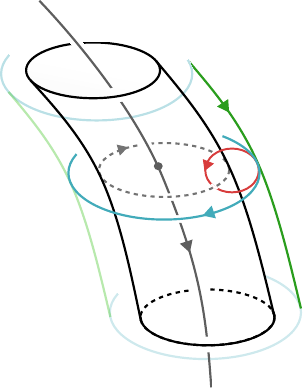}};
    \node at (-2.25,3.3) {\small \(D\)};
     \node at (-0.2,2.85) {\scriptsize \(\Tube(D)\)};
    \node at (-0.25,0.5) {\small \(x\)};
    \node at (0.575,0.5) {\scriptsize \textcolor{red}{\(m\)}};
     \node at (1.6,1.5) {\scriptsize \color{ForestGreen}{$l$}};
      \node at (-0.2,-0.75) {\scriptsize \color{SkyBlue}{$\gamma$}};
\end{tikzpicture}
    \end{wrapfigure}

Analogous to classical knots, given a welded knot diagram \(D\), following the lines of \cite{winter2009classification}, it is possible to define a map \(\mathcal{F}_D \colon S^1 \times S^1 \times S^1 \to \R^4 \setminus \Tube(D) \), which gives a parametrisation of the boundary of a tubular neighbourhood of \(\Tube(D)\). The local conventions for this parametrisation are as sketched in the figure on the right, where we identify the $S^1$-components of $S^1 \times S^1 \times S^1$ as $S^1_l \times S^1_\gamma \times S^1_m$, with orientations determined by the orientation of the diagram \(D\). Further conventions are discussed in Section \ref{sec: toplogical interpretation}. The homotopy class of this map is an invariant of the welded knot diagram.
The classical peripheral system (for welded knots) is extracted from \(\mathcal{F}_D\) by restricting to the three parametrised circles:
\begin{align*}
    \mathcal{F}_D \mapsto   [\mathcal{F}_D|_{S^1\times \{0\} \times \{0\}}] ,\ [\mathcal{F}_D|_{ \{0\} \times S^1\times \{0\}}],\ [\mathcal{F}_D|_{ \{0\} \times \{0\} \times S^1}] \in \pi_1\big(\R^4 \setminus \Tube(D)\big).
\end{align*} 
The second of these circles is always null-homotopic in the complement of $\Tube(D)$, while the first and third circles recover the usual longitude and meridian.

The null-homotopic direction allows us to reinterpret \(\mathcal{F}_D\) as a family of contractible loops in the complement. Specifically, the map
\[
\mathcal{F}_D \colon S^1 \times S^1 \times S^1 \to \R^4 \setminus \Tube(D)
\]
can be `curried' to a map $\mathcal{F}'_\gamma\colon S^1 \times S^1 \to \mathcal{L}(\R^4 \setminus \Tube(D))$, from the torus \(S^1 \times S^1\) into the path component of the constant loop in the free loop space $\L\big(\R^4 \setminus \Tube(D)\big)$. Explicitly,
\begin{align*}
\mathcal{F}'_\gamma\colon S^1 \times S^1 &\to \mathcal{L}\big(\R^4 \setminus \Tube(D)\big)\\
(s,t)&\mapsto \big(r \mapsto \mathcal{F}_D(s,r,t)\big).
\end{align*}
If we let $s_m$ and $s_l$ be the positive generators of $\pi_1(\{1\}\times S^1)$ and $\pi_1(S^1 \times \{1\})$, respectively, we can then define the higher meridian and longitude by
\[
\Mh_D=(\mathcal{F}'_\gamma)_*(s_m)
\qquad \textrm{and} \qquad
\Lh_D=(\mathcal{F}'_\gamma)_*(s_l).
\]
These are elements of the fundamental group of the free loop space,
\[
\pi_1\big(\mathcal{L}(\R^4\setminus\Tube(D)),\mathcal{F}'_\gamma(1,1)\big),
\]
where $\mathcal{F}'_\gamma(1,1)$ is homotopic to the constant loop, $c_*$. We show (Theorem~\ref{thm: topological interpretation of the higher meridian and longitude}) that $\Mh_D$ and $\Lh_D$ coincide with our combinatorially defined meridian and longitude in the following sense.

\begin{theorem}\label{thm: (introduction) loop space} 
   There exists an injective group homomorphism \(\hat\Psi^D \colon \W(D)\ltimes B(D) \to \pi_1(\L(\R^4 \setminus Tube(D),c_*) \), such that:
   \begin{align*}
\Mh_D=\hat\Psi^D(m_D,M_D) &&& \textrm{ and } & 
\Lh_D=\hat\Psi^D(l_D,L_D),
\end{align*} 
where \((m_D,M_D), (l_D,L_D) \in \W(D) \ltimes B(D) \) are the combinatorially defined higher meridian and longitude.
\end{theorem}

    \subsection{Higher peripheral systems retain more homotopical information than classical ones}
    \label{subsection: Higher structures are more powerfull than classical structures}

In this part we show that the free loop space construction retains information beyond the classical fundamental-group data, as illustrated by the discussions above. 
Using these high-order homotopical techniques we exhibit welded knots whose classical longitudes are trivial but whose higher longitudes are nontrivial.
    \begin{proposition}\label{prop: intro trivial longitude examples}
    There exist welded links (with any number of components i.e. including welded knots) that contain components with trivial classical longitude, but non-trivial higher longitude.
\end{proposition}
\subsubsection{Links with trivial longitude but non-trivial higher longitude}
We provide examples of such welded knots by `adding a trivial one-handle to a knotted arc' (\cite{satoh2000virtual,kauffman2008invariants}.

{\bf Example 1: Shin Satoh's knot} We explore this phenomenon in Example~\ref{ex: Shin Satoh's knot} for the second welded knot diagram depicted in Figure~\ref{fig:knot-examples}.  
The classical longitude of this knot diagram is trivial (this is a property shared by all welded knots obtained via attaching trivial one handles to classical knots \cite{winter2014virtual}).  We compute the higher longitude (Example~\ref{ex: Shin Satoh's knot}) associated to this Shin Satoh knot and show that it is non-trivial.

\begin{figure}[H]
    \centering

    \begin{tikzpicture}
        \node at (0,0) {\includegraphics[width=0.25\textwidth]{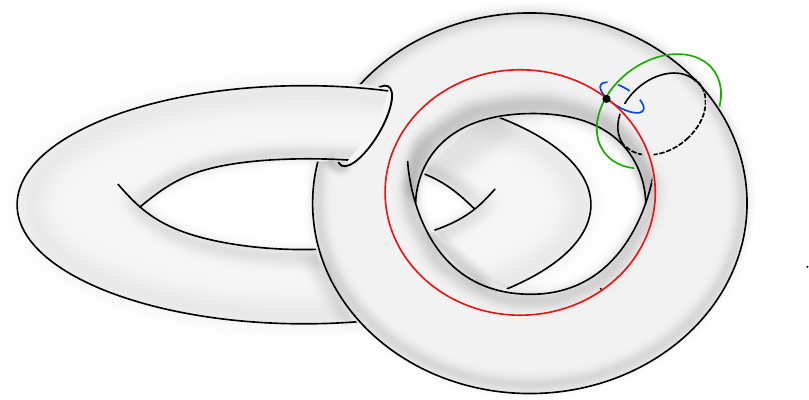}};
        \node at (5,0) {\includegraphics[width=0.15\textwidth]{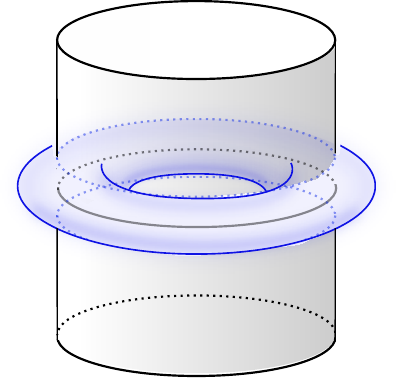}};
        \node at (1.6,0.8) {\scriptsize \textcolor{ForestGreen}{\(\gamma\)}} ;
        \node at (0.9,0.7) {\scriptsize \textcolor{blue}{\(m\)}} ;
        \node at (0.2,0.7) {\scriptsize \textcolor{red}{\(l\)}} ;
        \node at (3.6,-0.5) {\small \(\Mh\)} ;
        \node at (10.6,-0.5) {\small \(\Lh\)} ;
        \node at (8.5,0) {\includegraphics[width=0.25\textwidth]{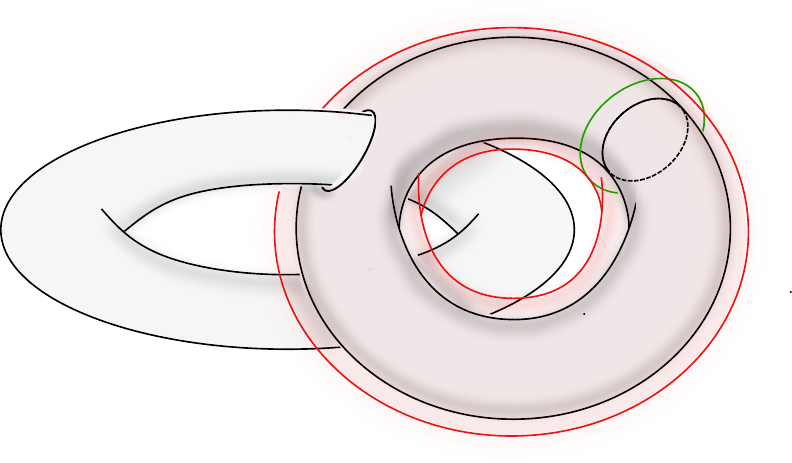}};
    \end{tikzpicture}
   
    \caption{(Left) The classical peripheral system. (Right) The images of the higher meridian and longitude in \(\pi_1(\L(\R^4 \setminus \Tube(D)),\gamma)\).}
    \label{fig:(Intro sketch) images of higher mer/long}
\end{figure}
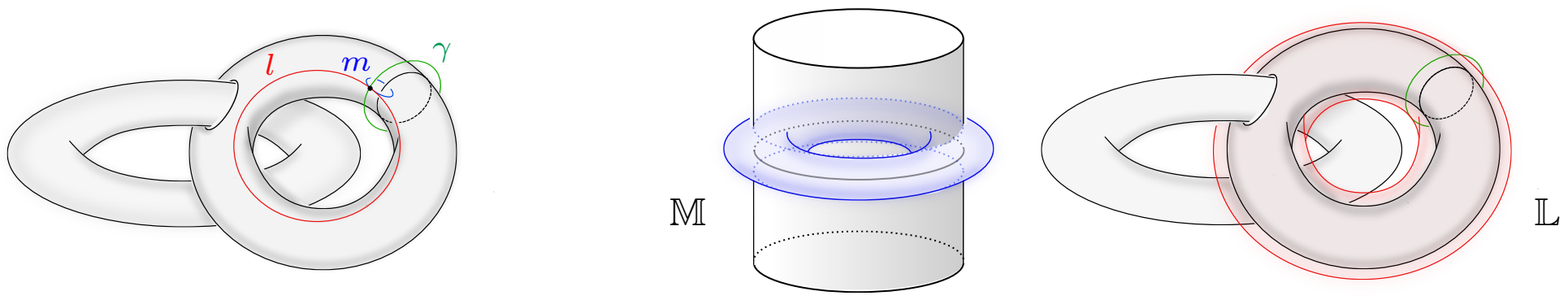

{\bf Example 2: Welded Hopf link} The right-hand component of the welded Hopf link in Figure~\ref{fig:knot-examples} has trivial classical longitude, which is true in general for link components that do not underpass any components (including themselves), but non-trivial higher longitude. The tube of this link is depicted in Figure~\ref{fig:(Intro sketch) images of higher mer/long}, below, and this difference is clear from the diagram, i.e. geometrically the (classical) longitude is contractible, while the higher longitude non-trivially links the other component. 

Whether there are examples of welded knots  distinguished by their higher peripheral systems but not by their classical peripheral systems seems to be a deep problem, which we refer to future investigation.

\subsection{Open problems}

We finish this introduction by mentioning some open problems that immediately arise from this paper.

\begin{enumerate}
\item 
Do there exist pairs of welded links which cannot be distinguished by their peripheral system, but can be distinguished by their higher peripheral systems? 
\item
Are there pairs of welded links with $\W(D)\ltimes B(D)\cong \W(D')\ltimes B(D')$, as groups, but with $\B(D)\not \cong \B(D')$, as $\pi$-modules? This appears to be a deep open problem that we refer to future investigation.
    \item 
Does the isomorphism class of the fundamental $\pi$-module of a welded knot diagram $D$ depend only on the isotopy class of $\Tube(D)$?
\item Finally, is the $k$-invariant of the complement of a tube a strong invariant of welded knots~\cite{Plotnick-Sociu,FM-CRs}? Can it be computed combinatorially as for $\B(D)$ as in \cite{Lomonaco1981}.
\end{enumerate}

\noindent \textbf{Acknowledgments} JFM would like to thank Alex Bullivant for discussions that initiated the topic of balloon-and-hoops invariants of welded knots and associated peripheral structures in 2017/18, and Celeste Damiani for discussions on the Artin presentation for loop braid groups. We all thank Benjamin Audoux and Jean-Baptiste Meilhan for email discussions on peripheral structures for welded knots, Shin Satoh for correspondence on the tube map, and   Paul Martin, Ilaria Colazzo and Martin Palmer for useful comments and discussions.

\noindent \textbf{Funding} This paper was funded by EPSRC, via the Programme Grant EP/W007509/1: \emph{Combinatorial Representation Theory: Discovering the Interfaces of Algebra with Geometry and Topology.}
George Altmann was funded by EPSRC Doctoral Training Partnership Studentship.
The second author gratefully acknowledges the support of the ANR grant ANR-24-CPJ1-0026-01 at Universit\'e Clermont Auvergne - LMBP. She also acknowledges partial support from grants provided by the Ministry of Research, Innovation and Digitisation, CNCS - UEFISCDI, project numbers  PN-IV-P2-2.1-TE-2023-2040 and PN-IV-P1-PCE-2023-2001, within PNCDI IV. 
\\
 \textbf{AI declaration}: AI was used solely to check grammar, improve language and check for typos. No AI-generated content was used in the development of the mathematical results, proofs, or arguments.

\tableofcontents

  \section{Preliminaries}

\subsection{Welded links and weld-equivalences}\label{sec:def-welded}

 An oriented welded link diagram \cite{KAUFFMAN1999663}, $D$, is defined as an immersion of a disjoint union of oriented copies of \(S^1\) in the plane \(\mathbb{R}^2\), where each crossing is assigned the data of either a (positive or negative) classical crossing, or a virtual crossing (as shown in Equation \eqref{eq:Wirtinger}, and throughout the literature). We let $\C(D)$ denote the set of components of $D$, each arising as the image of a copy of $S^1$.  We may sometimes drop the prefix `oriented', though our welded knot diagrams are always oriented.

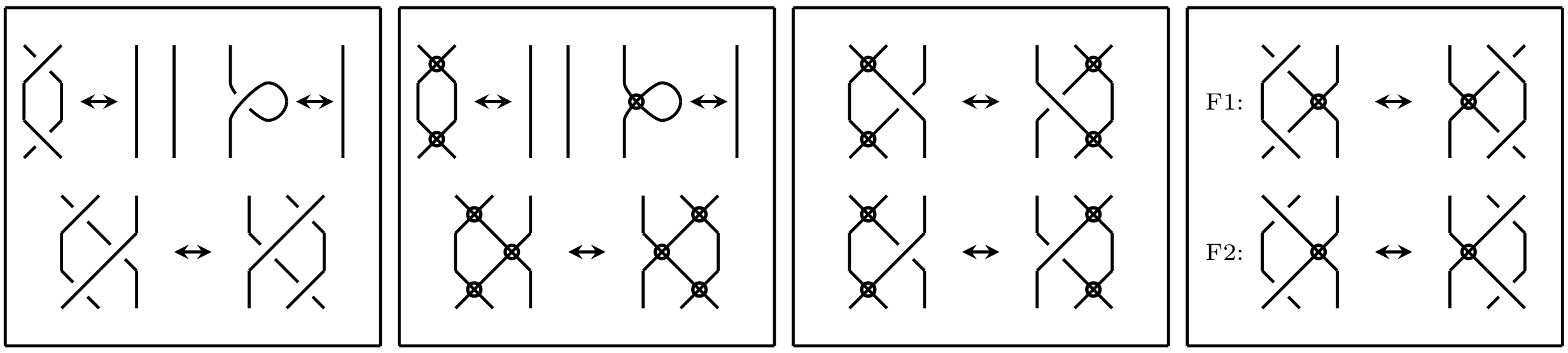
\begin{figure}[H]
    \centering
    \begin{tikzpicture}[scale=0.39, line width=0.9pt, >=stealth]

\begin{scope}

\draw (-0.5, 2) -- (-0.5, -7);
\draw (9.5, -7) -- (-0.5, -7);
\draw (-0.5, 2) -- (9.5, 2);
\draw (9.5, 2) -- (9.5, -7);

\begin{scope}

\begin{scope}[xshift=0cm]
 
  \draw (0,1) -- (1,0) ;
  \draw[white, line width=6pt] (0,0) -- (1,1);
  \draw (0,0) -- (1,1); 

  \draw (0,0) -- (0,-1);
  \draw (1,0) -- (1,-1);

  \draw [-](0,-2) -- (1,-1); 
  \draw[white, line width=6pt] (0,-1) -- (1,-2);
\draw [-](0,-1) -- (1,-2) ;

  \node at (-0.1,1.1) {\small };
  \node at (1.1,1.1) {\small };

  \draw [<->] (1.5,-0.5) -- (2.5,-0.5);

\end{scope}

\begin{scope}[xshift=3cm]
  
  \draw (0,1) -- (0,-2); 
  \draw (1,1) -- (1,-2) ;

\end{scope}

\end{scope}

\begin{scope}[xshift=6cm,yshift=-0.5cm]
 
  \draw (-0.5,1.5) -- (-0.5,0.5) ;
  \draw (-0.5,0.5) .. controls +(0,-0.25) and +(-0.25,0) .. (0.5, -0.5);
  \draw (0.5, -0.5) .. controls +(0.25,0) and +(0,-0.25) .. (1,0);
  \draw (1,0) .. controls +(0,0.25) and +(0.25,0) .. (0.5,0.5);
   \draw[white, line width=6pt] (0.5,0.5) .. controls +(-0.25,0) and +(0,0.25) .. (-0.5,-0.5);;
  \draw (0.5,0.5) .. controls +(-0.25,0) and +(0,0.25) .. (-0.5,-0.5);
  \draw (-0.5,-0.5) -- (-0.5,-1.5) ;

 \draw (2.5,1.5) -- (2.5,-1.5);

  \node at (-0.1,1.1) {\small };
  \node at (1.1,1.1) {\small };  

  \draw [<->] (1.25,0) -- (2.25,0);
  
\end{scope}

\begin{scope}[xshift=1cm, yshift=-4cm]

\begin{scope}[xshift=0cm]
 
  \draw (0,1) -- (1,0) ;
 
  \draw (2,1) -- (2,0) ;
  
 \draw[white, line width=6pt](0,0) -- (1,1); 

  \draw (0,0) -- (1,1); 

  \draw (0,0) -- (0,-1);
  
  \draw (1,0) -- (2,-1);
  \draw[white, line width=6pt](2, 0) -- (1, -1);
  \draw (2, 0) -- (1, -1);

  \draw [-] (2,-1) -- (2, -2);
 
\draw [-](0,-1) -- (1,-2) ;
 \draw[white, line width=6pt](0,-2) -- (1,-1); 
  \draw [-](0,-2) -- (1,-1); 

  \node at (-0.1,1.1) {\small };
  \node at (1.1,1.1) {\small };  

   \draw [<->] (3,-0.5) -- (4,-0.5);

\end{scope}

\begin{scope}[xshift=5cm]
 
  \draw (0,1) -- (0,0) ;

  \draw (2, 0) -- (2, -1);

  \draw (2,0) -- (1,1); 
  \draw[white, line width=6pt] (2,1) -- (1,0) ;
  \draw (2,1) -- (1,0) ;

  \draw (0,0) -- (1,-1);
  \draw[white, line width=6pt] (1,0) -- (0,-1);
  \draw (1,0) -- (0,-1);

  \draw [-](2,-2) -- (1,-1); 

\draw [-](0,-1) -- (0,-2) ;
\draw[white, line width=6pt] (2,-1) -- (1, -2);
\draw  (2,-1) -- (1, -2);

  \node at (-0.1,1.1) {\small };
  \node at (1.1,1.1) {\small };

\end{scope}

\end{scope}
\end{scope}

\begin{scope}[xshift=10.5cm]

\draw (-0.5, 2) -- (-0.5, -7);
\draw (9.5, -7) -- (-0.5, -7);
\draw (-0.5, 2) -- (9.5, 2);
\draw (9.5, 2) -- (9.5, -7);

\begin{scope}

\begin{scope}[xshift=0cm]
 
  \draw (0,1) -- (1,0) ;
  
  \draw (0,0) -- (1,1); 

  \draw (0,0) -- (0,-1);
  \draw (1,0) -- (1,-1);

  \draw [-](0,-2) -- (1,-1); 
\draw [-](0,-1) -- (1,-2) ;

  \node at (-0.1,1.1) {\small };
  \node at (1.1,1.1) {\small };  

  \draw[black, line width =1](0.5,0.5) circle (5pt);
  \draw[black, line width =1](0.5,-1.5) circle (5pt);

  \draw [<->] (1.5,-0.5) -- (2.5,-0.5);

\end{scope}

\begin{scope}[xshift=3cm]
  
  \draw (0,1) -- (0,-2); 
  \draw (1,1) -- (1,-2) ;

\end{scope}

\end{scope}

\begin{scope}[xshift=6cm,yshift=-0.5cm]
 
  \draw (-0.5,1.5) -- (-0.5,0.5) ;
  \draw (-0.5,0.5) .. controls +(0,-0.25) and +(-0.25,0) .. (0.5, -0.5);
  \draw (0.5, -0.5) .. controls +(0.25,0) and +(0,-0.25) .. (1,0);
  \draw (1,0) .. controls +(0,0.25) and +(0.25,0) .. (0.5,0.5);
  \draw (0.5,0.5) .. controls +(-0.25,0) and +(0,0.25) .. (-0.5,-0.5);
  \draw (-0.5,-0.5) -- (-0.5,-1.5) ;
  
\draw[black, line width =1](-0.18,0) circle (5pt);
   
 \draw (2.5,1.5) -- (2.5,-1.5);

  \node at (-0.1,1.1) {\small };
  \node at (1.1,1.1) {\small };  

  \draw [<->] (1.25,0) -- (2.25,0);
  
\end{scope}

\begin{scope}[xshift=1cm, yshift=-4cm]

\begin{scope}[xshift=0cm]
 
  \draw (0,1) -- (1,0) ;
  \draw (2,1) -- (2,0) ;
  
  \draw (2, 0) -- (1, -1);

  \draw (0,0) -- (1,1); 

  \draw (0,0) -- (0,-1);
  
  \draw (1,0) -- (2,-1);

  \draw [-] (2,-1) -- (2, -2);
  
  \draw [-](0,-2) -- (1,-1); 
\draw [-](0,-1) -- (1,-2) ;

  \node at (-0.1,1.1) {\small };
  \node at (1.1,1.1) {\small };  

   \draw [<->] (3,-0.5) -- (4,-0.5);

   \draw[black, line width =1](0.5,0.5) circle (5pt);
   \draw[black, line width =1](1.5,-0.5) circle (5pt);
   \draw[black, line width =1](0.5,-1.5) circle (5pt);

\end{scope}

\begin{scope}[xshift=5cm]
 
  \draw (0,1) -- (0,0) ;
  \draw (2,1) -- (1,0) ;
  
  \draw (2, 0) -- (2, -1);

  \draw (2,0) -- (1,1); 

  \draw (0,0) -- (1,-1);
  
  \draw (1,0) -- (0,-1);

  \draw [-](2,-2) -- (1,-1); 

\draw [-](0,-1) -- (0,-2) ;
\draw  (2,-1) -- (1, -2);

  \node at (-0.1,1.1) {\small };
  \node at (1.1,1.1) {\small };  

  \draw[black, line width =1](1.5,0.5) circle (5pt);
   \draw[black, line width =1](0.5,-0.5) circle (5pt);
   \draw[black, line width =1](1.5,-1.5) circle (5pt);

\end{scope}

\end{scope}
\end{scope}

\begin{scope}[xshift=21cm]

\draw (-0.5, 2) -- (-0.5, -7);
\draw (9.5, -7) -- (-0.5, -7);
\draw (-0.5, 2) -- (9.5, 2);
\draw (9.5, 2) -- (9.5, -7);

\begin{scope}[xshift=1cm, yshift=0cm]

\begin{scope}[xshift=0cm]
 
  \draw (0,1) -- (1,0) ;
  \draw (2,1) -- (2,0) ;
  
  \draw (2, 0) -- (1, -1);

  \draw (0,0) -- (1,1); 

  \draw (0,0) -- (0,-1);

 \draw[white, line width=6pt] (1,0) -- (2,-1);
  
  \draw (1,0) -- (2,-1);

  \draw [-] (2,-1) -- (2, -2);
  
  \draw [-](0,-2) -- (1,-1); 
\draw [-](0,-1) -- (1,-2) ;

  \node at (-0.1,1.1) {\small };
  \node at (1.1,1.1) {\small };  

   \draw [<->] (3,-0.5) -- (4,-0.5);

   \draw[black, line width =1](0.5,0.5) circle (5pt);
   
   \draw[black, line width =1](0.5,-1.5) circle (5pt);

\end{scope}

\begin{scope}[xshift=5cm]
 
  \draw (0,1) -- (0,0) ;
  \draw (2,1) -- (1,0) ;
  
  \draw (2, 0) -- (2, -1);
  \draw (1,0) -- (0,-1);
  \draw (2,0) -- (1,1); 
 \draw[white, line width=6pt] (0,0) -- (1,-1);

  \draw (0,0) -- (1,-1);

  \draw [-](2,-2) -- (1,-1); 

\draw [-](0,-1) -- (0,-2) ;
\draw  (2,-1) -- (1, -2);

  \node at (-0.1,1.1) {\small };
  \node at (1.1,1.1) {\small };  

  \draw[black, line width =1](1.5,0.5) circle (5pt);
   
   \draw[black, line width =1](1.5,-1.5) circle (5pt);

\end{scope}

\end{scope}

\begin{scope}[xshift=1cm, yshift=-4cm]

\begin{scope}[xshift=0cm]
 
  \draw (0,1) -- (1,0) ;
  \draw (2,1) -- (2,0) ;

\draw (1,0) -- (2,-1);
  \draw (0,0) -- (1,1); 
\draw[white, line width=6pt] (2,0) -- (1,-1);
\draw (2, 0) -- (1, -1);

  \draw (0,0) -- (0,-1);

  \draw [-] (2,-1) -- (2, -2);
  
  \draw [-](0,-2) -- (1,-1); 
\draw [-](0,-1) -- (1,-2) ;

  \node at (-0.1,1.1) {\small };
  \node at (1.1,1.1) {\small };  

   \draw [<->] (3,-0.5) -- (4,-0.5);

   \draw[black, line width =1](0.5,0.5) circle (5pt);
  
   \draw[black, line width =1](0.5,-1.5) circle (5pt);

\end{scope}

\begin{scope}[xshift=5cm]
 
  \draw (0,1) -- (0,0) ;
  \draw (2,1) -- (1,0) ;
  
  \draw (2, 0) -- (2, -1);

  \draw (2,0) -- (1,1); 

  \draw (0,0) -- (1,-1);
  \draw[white, line width=6pt] (1,0) -- (0,-1);
  \draw (1,0) -- (0,-1);

  \draw [-](2,-2) -- (1,-1); 

\draw [-](0,-1) -- (0,-2) ;
\draw  (2,-1) -- (1, -2);

  \node at (-0.1,1.1) {\small };
  \node at (1.1,1.1) {\small };  

  \draw[black, line width =1](1.5,0.5) circle (5pt);
   
   \draw[black, line width =1](1.5,-1.5) circle (5pt);

\end{scope}

\end{scope}

\end{scope}   

\begin{scope}[xshift=31.5cm]

\draw (-0.5, 2) -- (-0.5, -7);
\draw (9.5, -7) -- (-0.5, -7);
\draw (-0.5, 2) -- (9.5, 2);
\draw (9.5, 2) -- (9.5, -7);

\node at (0.5,-0.5) {\scriptsize F1: };
\node at (0.5,-4.5) {\scriptsize F2: };

\begin{scope}[xshift=1.5cm, yshift=0cm]

\begin{scope}[xshift=0cm]
 
  \draw (0,1) -- (1,0) ;
  \draw[white, line width=6pt] (1,1) -- (0,0);
  \draw (2,1) -- (2,0) ;
  
  \draw (2, 0) -- (1, -1);

  \draw (0,0) -- (1,1); 

  \draw (0,0) -- (0,-1);
  
  \draw (1,0) -- (2,-1);

  \draw [-] (2,-1) -- (2, -2);
  
  \draw [-](0,-2) -- (1,-1); 
  \draw[white, line width=6pt] (0,-1) -- (1,-2);
\draw [-](0,-1) -- (1,-2) ;

  \node at (-0.1,1.1) {\small };
  \node at (1.1,1.1) {\small };  

   \draw [<->] (3,-0.5) -- (4,-0.5);

   \draw[black, line width =1](1.5,-0.5) circle (5pt);

\end{scope}

\begin{scope}[xshift=5cm]
 
  \draw (0,1) -- (0,0) ;
  \draw (2,1) -- (1,0) ;
  
  \draw (2, 0) -- (2, -1);

  \draw[white, line width=6pt] (1,1) -- (2,0);

  \draw (2,0) -- (1,1); 

  \draw (0,0) -- (1,-1);
  
  \draw (1,0) -- (0,-1);

  \draw [-](2,-2) -- (1,-1); 
  \draw[white, line width=6pt] (2,-1) -- (1,-2);

\draw [-](0,-1) -- (0,-2) ;
\draw  (2,-1) -- (1, -2);

  \node at (-0.1,1.1) {\small };
  \node at (1.1,1.1) {\small };

   \draw[black, line width =1](0.5,-0.5) circle (5pt);

\end{scope}

\end{scope}

\begin{scope}[xshift=1.5cm, yshift=-4cm]

\begin{scope}[xshift=0cm]

  \draw (2,1) -- (2,0) ;
\draw (0,0) -- (1,1);
    \draw[white, line width=6pt] (0,1) -- (1,0); 
    \draw (0,1) -- (1,0) ;
  \draw (2, 0) -- (1, -1);

  \draw (0,0) -- (0,-1);
  
  \draw (1,0) -- (2,-1);

  \draw [-] (2,-1) -- (2, -2);

\draw [-](0,-1) -- (1,-2) ;
\draw[white, line width=6pt] (1,-1) -- (0,-2);
 \draw [-](0,-2) -- (1,-1); 
  \node at (-0.1,1.1) {\small };
  \node at (1.1,1.1) {\small };  

   \draw [<->] (3,-0.5) -- (4,-0.5);

   \draw[black, line width =1](1.5,-0.5) circle (5pt);

\end{scope}

\begin{scope}[xshift=5cm]
 
  \draw (0,1) -- (0,0) ;
   \draw (2,0) -- (1,1); 
  \draw[white, line width=6pt] (2,1) -- (1,0);
  \draw (2,1) -- (1,0) ;
  \draw (2, 0) -- (2, -1);

  \draw (0,0) -- (1,-1);
  
  \draw (1,0) -- (0,-1);
\draw  (2,-1) -- (1, -2);
\draw[white, line width=6pt] (2,-2) -- (1,-1);
  \draw [-](2,-2) -- (1,-1); 

\draw [-](0,-1) -- (0,-2) ;

  \node at (-0.1,1.1) {\small };
  \node at (1.1,1.1) {\small };

   \draw[black, line width =1](0.5,-0.5) circle (5pt);

\end{scope}

\end{scope}

\end{scope}

\end{tikzpicture}
    \caption{From left to right: Classical, Virtual, Mixed and Forbidden Reidemeister Moves.}
    \label{fig:weldedmoves}
\end{figure}

A \emph{welded link} is then defined as an equivalence class of welded link diagrams, considered up to planar isotopy, together with the \emph{welded Reidemeister moves}. These consist of the  \emph{classical Reidemeister moves},  the
 \emph{virtual Reidemeister moves}, the \emph{mixed moves}, and the \emph{overpassing forbidden move (F1)}, all shown in Figure~\ref{fig:weldedmoves}. All these moves should be considered with all possible choices of orientations on the strands. 
NB: although we have drawn it, the move $F_2$ is not allowed in welded knot theory.

\begin{define}[Weld-equivalence] Given two equivalent welded link diagrams $D$ and $D'$, a \emph{weld-equivalence}, $r=(\mu_1,\dots,\mu_n)$, is a sequence of planar isotopies and  welded Reidemeister moves, transforming $D$ into $D'$.
\end{define}

Note that if a weld-equivalence, $r=(\mu)$, from $D$ to $D'$, consists  of a single welded Reidemeister move, or a planar isotopy, then we have an obvious specific bijection,  $f_\mu\colon \C(D) \to \C(D')$. It follows that each weld-equivalence, $r=(\mu_1,\dots,\mu_n)$, from $D$ to $D'$, gives a bijection,  denoted $f_r\colon \C(D) \to \C(D')$, between the sets of components. In particular equivalent diagrams have the same number of components.

 \textbf{Caveat:} Note that, in general, if $D$ and $D'$ are equivalent, there is no canonical bijection between the sets of components of $D$ and of $D'$.  

Fix an oriented welded knot diagram \(D\). Let \(\Arcs(D)\) denote the set of connected components of $D$ minus the set of all (classical and virtual) crossings. Each of these connected components is called an \emph{arc (of the diagram)}. Note that this differs from the usual convention, since here both over-passing and under-passing segments are separated into arcs at classical crossings. 

Consider the free group, $F\big( \Arcs(D) \big)$, with generating set given by \( \Arcs(D)\); we denote $\lb a\rb $ the free generator associated to an arc \(a\). Let \(\Rels(D)\) be the set of well-known \emph{welded Wirtinger relations},  as recalled in Equation \eqref{eq:Wirtinger}, one for each crossing of $D$,
\begin{equation}\label{eq:Wirtinger}\begin{gathered}
    \begin{tikzpicture}[scale=1, line width=1pt, >=stealth]
\begin{scope}[xshift=0cm]
 
  \draw (0,1) -- (0.4,0.6) ;
  \draw [->](0.6,0.4) -- (1,0); 

  \draw[white, line width=4pt] (0,0) -- (1,1); 
  \draw [<-](0,0) -- (1,1);

  \node at (-0.1,1.1) {\small $x$};
  \node at (1.1,1.1) {\small $y$};  
  \node at (-0.1,-0.2) {\small $w$};
  \node at (1.1,-0.2) {\small $z$}; 

  \node at (0.5,-0.6) {\small Positive};
  \node at (3,0.5) {\small $\begin{cases} \lb w\rb \sim\lb y\rb ,\\
  \lb z\rb \sim\lb y\rb ^{-1}\lb x\rb \lb y\rb 
  \end{cases} $ };
\end{scope}
\begin{scope}[xshift=5cm]
  \draw [<-](0,0) -- (0.4,0.4);
  \draw (0.6,0.6) -- (1,1);

  \draw[white, line width=4pt] (0,1) -- (1,0);
  \draw[->] (0,1) -- (1,0);

  \node at (-0.1,1.1) {\small $x$}; 
  \node at (1.1,1.1) {\small $y$}; 
  \node at (-0.1,-0.2) {\small $w$}; 
  \node at (1.1,-0.2) {\small $z$};  
   \node at (3,0.5) {\small $\begin{cases} \lb w\rb \sim\lb x\rb \lb y\rb \lb x\rb ^{-1},\\
  \lb z\rb \sim\lb x\rb 
  \end{cases} $ };

  \node at (0.5,-0.6) {\small Negative};
\end{scope}

\begin{scope}[xshift=10cm]

  \draw [<-](0,0) -- (1,1); 
  \draw[->] (0,1) -- (1,0);
 \draw (0.5,0.5) circle (0.15);

  \node at (-0.1,1.1) {\small $x$}; 
  \node at (1.1,1.1) {\small $y$}; 
  \node at (-0.1,-0.2) {\small $w$}; 
  \node at (1.1,-0.2) {\small $z$};  

   \node at (2.7,0.5) {\small $\begin{cases} \lb w\rb \sim\lb y\rb ,\\
  \lb z\rb \sim\lb x\rb 
  \end{cases} $ };

  \node at (0.5,-0.6) {\small Welded};
\end{scope}
\end{tikzpicture}
\end{gathered}
\end{equation}

\subsection{Wirtinger groups of welded links}

Now fix a welded link diagram $D$. We recall:

\begin{define}
The \emph{Wirtinger group} $\W(D)$, of $D$ is the group formally presented as,
 \[\W(D):=\big \langle \Arcs(D) | \Rels(D) \big \rangle.\] 
 \end{define}

\begin{notation}Given an arc $a$ of $D$, the element of the  group $\W(D)$
{represented}
by $a$ is denoted $[a]$, or in some cases to avoid ambiguity $[a]^D$.
 \end{notation}

The isomorphism class of the Wirtinger group is a well-known invariant of welded knots \cite{satoh2000virtual,KAUFFMAN1999663,audoux2023welded}. Specifically, each welded Reidemeister move, or planar isotopy, $\mu$ 
{induces}
a 
particular isomorphism $\phi_\mu\colon \W(D) \to \W(D')$, which is of independent interest in the theory of  motion groups of knots. 

Recall that given a welded link diagram $D$, we can consider $\Tube(D)$, a disjoint union of knotted tori, in $\R^4$, as defined by Satoh \cite{satoh2000virtual}, and further developed in \cite{winter2009classification,audoux2016welded}. The isotopy class of $\Tube(D)$, inside $\R^4$, depends only on the equivalence class of $D$ as a welded link.
Topologically, $\W(D)$ is then isomorphic to the fundamental group of $\R^4 \setminus \Tube(D)$, as discussed in \cite{satoh2000virtual}. This follows easily from the construction of $\Tube(D)$  and van Kampen's theorem. We will give some details in Section~\ref{sec: toplogical interpretation}, when we also discuss the higher order case.

In the next subsection we discuss the construction of $\phi_\mu\colon \W(D) \to \W(D')$, for a Reidemeister move $\mu$, in preparation for the  fundamental $\pi$-module case later. As is standard in the literature, the maps are defined locally in the diagram, and then glued to globally defined group maps. We will use pushouts and maps between pushouts to build Wirtinger group maps associated to Reidemeister moves.

The ideas are simple, though the details require careful treatment. We will follow the same pushout approach for the case of the  fundamental $\pi$-module.

\subsection{Maps between Wirtinger groups associated to Reidemeister moves}\label{sec:mapsWirtinger}

Let $D$ be a welded knot diagram. Let $S$ be a closed disk embedded in $\mathbb{R}^2$, such that $\partial S$ has only transverse intersection with $D$, consisting of a finite set of points, all of which are away from crossings of $D$. Let \(T\) be the complement of the interior, $\mathring{S}$, of \(S\), so that \(\mathbb{R}^2 = T \cup S\) and \(T\cap S = \partial S\). Let $\Arcs(D,S)$ be the set of connected components of the set $\big(D \setminus\{\textrm{crossings of } D\}\big) \cap \mathring{S}$, and let $\Arcs(D, T)$ be the set of connected components of the set $\big(D \setminus\{\textrm{crossings of } D\}\big) \cap \mathring{T}$. 
We define the following groups: $$\W(D,S)=\big\langle  \Arcs(D,S) \mid \Rels(D,S)\big\rangle, \qquad \qquad \W(D,T)=\big \langle  \Arcs(D,T) \mid \Rels(D,T)\big \rangle,$$
where $\Rels(D,S)$ (respectively \(\Rels(D,T)\)) is the set of Wirtinger relations for crossings, virtual or classical, contained in $\mathring{S}$ (respectively $\mathring{T}$).

As for Wirtinger groups of welded knot diagrams $D$, given an arc $a \in \Arcs(D,S)$ the 
{corresponding}
element of the free group on $\Arcs(D,S)$ is denoted $\lb a \rb^S$, and its projection to an element of the group $\W(D,S)$ is denoted $[a]^S$. 
{We will use the same notation for elements of $\W(D,T)$, using the obvious modifications.}

Given an arc $a\in \Arcs(D,S)$, the unique arc in $D$ that intersects $a$ non trivially is denoted $a^D$. Note that the map $\Arcs(D,S) \to \Arcs(D)$ such that $a\mapsto a^D$ is not necessarily injective.

 There is a group homomorphism, $p_S\colon \W(D,S) \to \W(D)$, which, on generators, sends the group element \([a]^S \in \W(D,S)\) {corresponding to a connected component $a\in \Arcs(D,S)$} to the generator \([a^D]\in \W(D)\). 
 This {map} is well defined  since all relations used to define $\W(D,S)$ also (evidently) occur in $\W(D)$, even if different arcs in $\Arcs(D,S)$ may give rise to the same arc in $\Arcs(D)$. 
 
 A group homomorphism $p_T\colon \W(D,T) \to \W(D)$ is likewise defined, on generators sending the generator $[a]^T \in \W(D,T)$ associated to arc $a$ of $\Arcs(D,T)$ to $[a^D]$, where $a^D$ is the unique arc of $D$ that intersects $a$ non-trivially.

Note that by construction $\partial S \cap D$ is a finite set. We have an obvious map $\iota_S\colon \partial S \cap  D \to \Arcs(D,S)$ sending $x\in \partial S\cap D$ to the unique element of $\Arcs(D,S)$ whose closure intersects $x$. Analogously, define $\iota_T\colon \partial S \cap D \to \Arcs(D,T)$ sending
{$x\in \partial S\cap D$}
to the unique arc in $\Arcs(D,T)$ whose closure intersects $x$. 

We let $\W(D,\partial S) $ be the free group on  $D \cap \partial S$. If $x \in D\cap \partial S$ we let $|x|^\partial$ be the corresponding free generator of $\W(D,\partial S)$. We have group homomorphisms $\iota'_S\colon \W(D,\partial S) \to \W(D,S)$ sending each free generator $|x|^\partial$ to $[\iota_S(x)]^S$, and    $\iota'_T\colon \W(D,\partial S) \to W(D,T)$ sending $|x|^\partial$ to $[\iota_T(x)]^T$.

{Putting this all together, we then have the following commutative diagram of groups, which we intend to prove  is a pushout diagram, in the category $\mathbf{Grp}$,}
 $$\xymatrix{&\W(D,\partial S)\ar[dl]_{\iota'_S} \ar[dr]^{\iota'_T}  \\ \W(D,S) \ar[r]_{p_S} & \W(D) &  \W(D,T) \ar[l]^{p_T}.\ } $$
  (We shall later in this paper relate this pushout to the usual van Kampen theorem.)
  
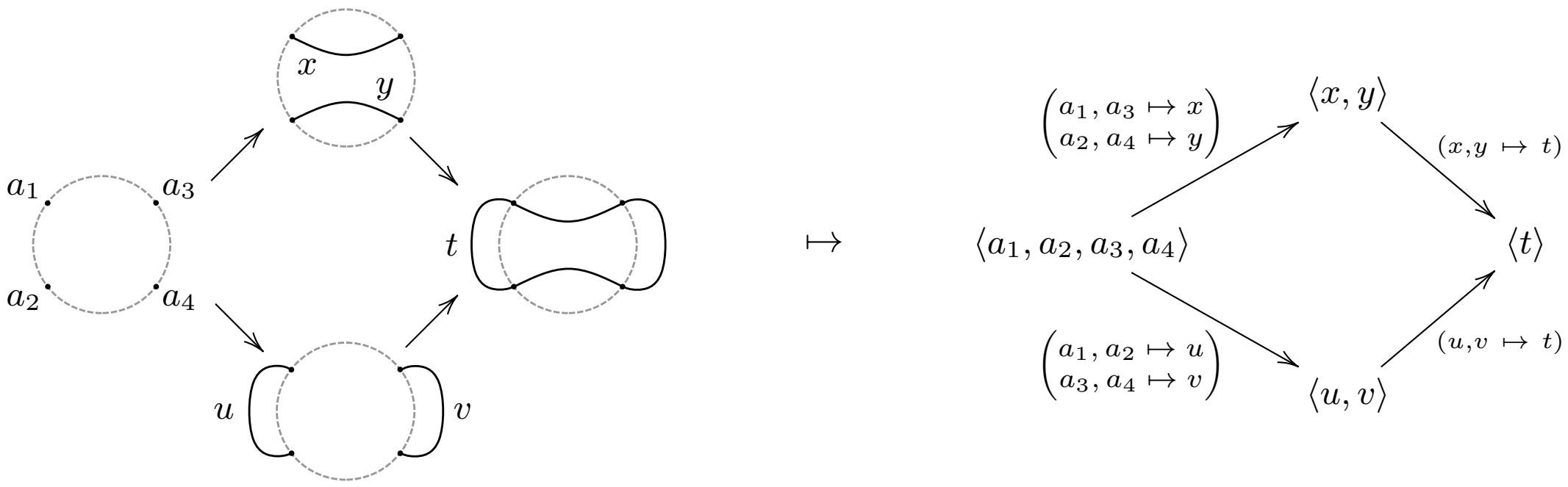
\begin{figure}[H]
    \centering
    \begin{tikzpicture}[scale = 1]
 \node at (0,0) {\includegraphics[scale = 0.5]{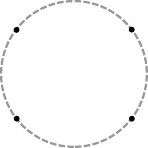}};
    \node at (2.2,1.5) {\includegraphics[scale = 0.5]{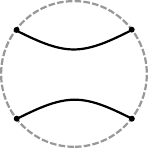}};
    \node at (2.2,-1.5) {\includegraphics[scale = 0.5]{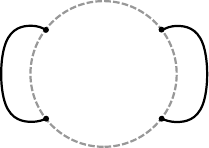}};
    \node at (4.2,0) {\includegraphics[scale = 0.5]{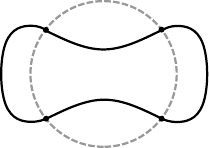}};

    \node at (1.45,1) {\small \(\xymatrix{& \\\ar[ur(0.5)] &}\)};
     \node at (1.45,-1) {\small \(\xymatrix{\ar[dr(0.5)] & \\ &}\)};
      \node at (3.2,0.5) {\small \(\xymatrix{\ar[dr(0.5)] & \\ &}\)};
      \node at (3.2,-0.5) {\small \(\xymatrix{& \\\ar[ur(0.5)] &}\)};

    \node at (-0.7,0.5) {\small \(a_1\)};
    \node at (-0.7,-0.5) {\small \(a_2\)};
    \node at (0.7,0.5) {\small \(a_3\)};
    \node at (0.7,-0.5) {\small \(a_4\)};

    \node at (1.1,-1.5) {\small \(u\)};
    \node at (3.25,-1.5) {\small \(v\)};

        \node at (1.85,1.6) {\small \(x\)};
    \node at (2.55,1.4) {\small \(y\)};

    \node at (3.15,0) {\small \(t\)};

\begin{scope}[xshift = 6.5cm]
    \node at (0,0) {\(\mapsto\)};
     \node at (4,0) {\small \(\xymatrix{&\langle x,y \rangle  \ar[dr]^{(x,y\ \mapsto\ t)} &\\ \langle a_1,a_2,a_3,a_4 \rangle \ar[ur]^{\scriptsize {\begin{pmatrix} a_1,a_3 \mapsto x \\ a_2,a_4 \mapsto y \end{pmatrix}}\quad}   \ar[dr]_{\scriptsize {\begin{pmatrix} a_1,a_2 \mapsto u \\ a_3,a_4 \mapsto v \end{pmatrix}} \quad }& & \langle t \rangle  \\ &\langle u,v\rangle \ar[ur]_{(u,v\ \mapsto\ t)} &}\)};
\end{scope}
      
\end{tikzpicture}
    \caption{The pushout diagram corresponding to a certain disk $S$ whose boundary is transverse to a diagram of the unknot, along with the associated diagram in \(\mathbf{Grp}\).}
    \label{fig: pushout diagram corresponding to a certain disk intersecting a diagram of the unknot}
\end{figure}

An example is shown in Figure~\ref{fig: pushout diagram corresponding to a certain disk intersecting a diagram of the unknot}.

\begin{lemma}\label{lem:pushout-Groups}
     The following diagram is a pushout diagram, in the category of groups
    \begin{equation}\label{eq:p-o-Wirtinger} \vcenter{\xymatrix{&\W(D,\partial S)\ar[dl]_{\iota'_S} \ar[dr]^{\iota'_T}  \\ \W(D,S) \ar[r]_{p_S} & \W(D) &  \W(D,T) .\ar[l]^{p_T}\ }} 
    \end{equation}
\end{lemma}
\begin{proof} Let $G$ be a group, 
consider a commutative diagram of solid arrows as shown below, and let us prove that there exists a unique group homomorphism $f\colon \W(D) \to G$ that makes the diagram commutative, \begin{equation}\label{eq:universalpropGroup} \vcenter{ \xymatrix{&\W(D,\partial S)\ar[dl]_{\iota'_S} \ar[dr]^{\iota'_T}  \\ \W(D,S) \ar[r]_{p_S} \ar[dr]_{\alpha_S}  & \W(D)\ar@{-->}[d]^{f} &  \W(D,T) \ar[l]^{p_T}\ar[dl]^{\alpha_T} \\ & G .}}
  \end{equation}
  
If such an $f\colon \W(D) \to G$ exists, it satisfies, by the commutativity of the diagram \eqref{eq:universalpropGroup} that for all \(a\in \Arcs(D,S)\), \(f([a^D])=f(p_S([a]^S))=\alpha_S \big([a]^S\big)\). Likewise for all \(b\in \Arcs(D,T)\), \(f([b^D])=\alpha_T ([b]^T)\). Since $\W(D)$ is generated by the image of $p_S$ and $p_T$, it follows that a group map, $f\colon \W(D) \to G$ making the diagram commute must be unique. 

Let us now define an $f$ making the diagram commute. 

Let $a \in \Arcs(D)$. Then there exists some $b_X$ either in $\Arcs(D,S)$, so $X=S$, or in $\Arcs(D,T)$, so $X=T$, intersecting $a$ non-trivially, so $a=b_X^D$. Note that $a\setminus \partial S$ can have several connected components, and each of them can be a subset of either $\mathring{S}$ or $\mathring{T}$. So the choice of $b_X$ is by no means unique in general.\\
\textbf{Claim:} Let $a \in \Arcs(D)$. All values $\alpha_X([b_X]^X) \in G$ for a path-component of $a\setminus \partial(S)$ are the same.
\begin{center}
\begin{tikzpicture}[scale=1]
    \node at (0,0) {\includegraphics[scale = 0.7]{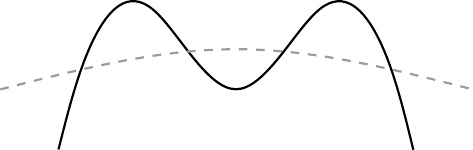}};
    \node at (-3.15,-0.2) {\small \(\partial S\)};
    
    \node at (-2.4,-0.6) {\small \(a_S^1\)};
    \node at (1.9,0.7) {\small \(a_T^4\)};
    \node at (-1.9,0.7) {\small \(a_T^2\)};
    \node at (0,-0.4) {\small \(a_S^3\)};
    \node at (2.4,-0.6) {\small \(a_S^5\)};

    \node[circle,fill=black!60, scale=0.4] at (-1.84,0.06) {};
    \node[circle,fill=black!60, scale=0.4] at (1.84,0.06) {};
    \node[circle,fill=black!60, scale=0.4] at (-0.57,0.27) {};
    \node[circle,fill=black!60, scale=0.4] at (0.57,0.27) {};

    \node at (-1.6,-0.2) {\small \textcolor{darkgray}{\(b_1\)}};
    \node at (-0.7,0) {\small \textcolor{darkgray}{\(b_2\)}};
    \node at (0.7,0) {\small \textcolor{darkgray}{\(b_3\)}};
    \node at (1.7,-0.2) {\small \textcolor{darkgray}{\(b_4\)}};

    \node at (8,0) {\small \(\begin{cases}
         b_i= \overline{a_X^i} \cap \overline{a_{X'}^{i+ 1}}\subset \partial S, \\
         \alpha_X([a_X^i])=\alpha_X(\iota_X(b_i))=\alpha_{X'}(\iota_{X'}(b_i))= \alpha_{X'}([a_{X'}^{i+1}]).
    \end{cases}\)};
\end{tikzpicture}
\end{center}
\noindent\textbf{Proof of the claim:} If $a$ is contained in $S$ or in $T$ then $a\setminus \partial S$ has only one connected component, and there is nothing to prove.

Otherwise, the arc $a$ will cross the boundary $\partial S$ at least once. If $a$ crosses $\partial S$ once only, then $a=(a\cap \mathring{S}) \cup (a \cap \mathring{T}) \cup( a \cap \partial S)$, where $a\cap \mathring{S}$ and $a\cap \mathring{T} $ each are connected, and $a\cap \partial S$ has a unique element.  In this case the commutative diagram in \eqref{eq:universalpropGroup} gives $\alpha_S( [a\cap \mathring{S}]^S)= \alpha_T( [a\cap \mathring{T}]^T)$.  

The same argument works if $a$ crosses the circle $\partial S$ several times. E.g. 

consider any distinct arcs \(a^1_S,a_S^n\in \Arcs(D,S)\) that both intersect \(a\) non-trivially. There must be a sequence of arcs \(a^1_S,a_T^2,...,a_T^{n-1},a^n_S\), alternating between \(\Arcs(D,S)\) and \(\Arcs(D,T)\), such that each \(a_S^i\) and \(a_T^j\) intersects \(a\) non-trivially, and the pairwise intersections \(\overline{a_S^i} \cap \overline{a_T^{i\pm 1}}\subset \partial S\), of closures, are all non-empty. It then follows, from the commutativity of the above diagram, that for all (even) \(i\), \(\alpha_S ([a_S^{i\pm 1}]^S) = \alpha_T([a_T^{i}]^T)\), hence, \(\alpha_S ([a^n_S]^S)=\alpha_S([a^1_S]^S)\).  \hfill$\blacksquare$

We can hence define a group homomorphism, $f'$, from the free group over $\Arcs(D)$ to $G$, sending the free generator $|a|$ to $\alpha_X([b_X]^X)$, where $b_X^D=a$.  By construction, every crossing of $D$ is contained either in $S$ or $T$. Therefore, each  Wirtinger relation defining $\W(D)$ is either the image of one in $\W(D,S)$, under $p_S$, or of one in  $\W(D,T)$ under $p_T$. Hence (again implicitly applying the claim), it follows that $f'$ descends to $f\colon \W(D) \to G$. 
 Finally the diagram in Equation \eqref{eq:universalpropGroup} commutes due to the claim.\qedhere 
\end{proof}

We can now easily specify the  isomorphism $\phi_\mu\colon \W(D) \to \W(D')$ between Wirtinger groups associated to a Reidemeister move $\mu$. Recall that given a commutative diagram in a category, $$\xymatrix{A\ar[d]_f \ar@{<-}[r] & X\ar[d]^h \ar[r] & B \ar[d]^g \\
A' \ar@{<-}[r] & Y \ar[r] & B'
}$$
then the functoriality of colimits, \cite[Proposition 3.6.1]{riehl2017category} gives that we have a canonical map, between pushouts, whenever they exist, denoted
$$\mathrm{colim}(f,h,g)\colon A \amalg_X B \to A' \amalg_{Y} B'.$$ For all cases considered in this paper, both $g$ and $h$ are the identity.

Suppose that we have a Reidemeister move $\mu$, from diagram $D$ to diagram $D'$. Let $S$ be the region where $\mu$ acts non-trivially. Going back to the pushout diagram \eqref{eq:p-o-Wirtinger}, in order to specify $\phi_\mu\colon \W(D) \to \W(D')$ it suffices to define a group homomorphism, $\phi_\mu^S\colon \W(D,S) \to \W(D',S)$ that makes the following diagram commute: 
$$\xymatrix{W(D,S)\ar[d]_{\phi_\mu^S} \ar@{<-}[r]^{i_S^D} & W(D,\partial S)\ar[d]^{id} \ar[r]^{i_T^D} & W(D,T) \ar[d]^{id} \\
W(D',S) \ar@{<-}[r]_{i^{D'}_S} & \W(D',\partial S) \ar[r]_{i^{D'}_T} & \W(D',T).
}$$

Such morphisms can easily be explicitly constructed for each Reidemeister move.
We give the examples for specific orientations of the Reidemeister 1 and 2 moves below. 
Furthermore, these morphisms making the diagram above commute are unique since in the case of Reidemeister moves, both maps $i_S^D\colon \W(D,\partial S) \to W(D,S)$ and  i$_S^{D'}\colon \W(D',\partial S) \to W(D',S)$ are surjective.

This discussion gives:

\begin{proposition}
    Let \(D\) and \(D'\) be welded link diagrams, which are related by planar isotopy outside a disc \(D^2 \cong S \subset \mathbb{R}^2\), and by a single (welded) Reidemeister move \(\mu\) inside \(S\). Then there is a canonically defined isomorphism  \(\phi_{\mu} \colon \W(D) \to \W(D')\).
\end{proposition}
\begin{equation*}
\centering
    \begin{gathered}
     \begin{tikzpicture}[scale=0.6, line width=1pt, >=stealth]
   \begin{scope}[xshift = -6cm]

    \node at (-2,-0.5) {\small $L:$ };

     \draw[gray, dashed, line width =1](0.5,-0.5) circle (45pt);

       \draw [->](0.4,1.1) -- (0.4,-2.1) ;

  \node at (-0.2,0) {\small $x$ };

  \node at (3.5,-0.5) {\small $\leftrightarrow$ };
   \end{scope}
\begin{scope}[xshift=1cm]

 \node at (-2,-0.5) {\small $R:$ };

 \draw[gray, dashed, line width =1](0.5,-0.5) circle (45pt);

 \begin{scope}[xshift=0.5cm, yshift=-0.5cm]
  \draw (-0.5,1.5) -- (-0.5,0.5) ;
  \draw (-0.5,0.5) .. controls +(0,-0.25) and +(-0.25,0) .. (0.5, -0.5);
  \draw (0.5, -0.5) .. controls +(0.25,0) and +(0,-0.25) .. (1,0);
  \draw[white, line width=10pt] (-0.5,-0.3) -- (0.5,0.6);
  \draw (1,0) .. controls +(0,0.25) and +(0.25,0) .. (0.5,0.5);
  \draw (0.5,0.5) .. controls +(-0.25,0) and +(0,0.25) .. (-0.5,-0.5);
  \draw (-0.5,-0.5) -- (-0.5,-1.5) ;
  \draw [->](-0.5,-0.5) -- (-0.5,-1.5) ;
   \end{scope}

  \node at (-0.25,1.3) {\small $a$ };
  \node at (1.75,-0.5) {\small $b$ };
  \node at (-0.25,-2.3) {\small $c$ };
  
\end{scope}
\begin{scope}[xshift=10cm]

\node at (0.25,-0.5){\small $\begin{cases}
    \W(L) := \langle [x] \rangle, \\
    \W(R)  := \langle [a],[b],[c] \mid [b]^{-1}[a][b] = [b] = [c] \rangle , \\
    \phi_{R1} \colon W(L) \to \W(R), \\
     [x] \to [a],
\end{cases}$};
    
\end{scope}
\begin{scope}[yshift= -5cm]

   \begin{scope}[xshift = -6cm]

    \node at (-2,-0.5) {\small $L:$ };

     \draw[gray, dashed, line width =1](0.5,-0.5) circle (45pt);

       \draw [->](0,1) -- (0,-2) ;
  \draw [->](1,1) -- (1,-2) ;

  \node at (-0.5,0) {\small $s$ };
  \node at (1.5,0) {\small $t$ };

  \node at (3.5,-0.5) {\small $\leftrightarrow$ };
   \end{scope}

\begin{scope}[xshift=1cm]

 \node at (-2,-0.5) {\small $R:$ };

 \draw[gray, dashed, line width =1](0.5,-0.5) circle (45pt);
 
  \draw (0,1) -- (1,0) ;

  \draw[white, line width=10pt] (0,0) -- (1,1); 
  \draw (0,0) -- (1,1); 

  \draw (0,0) -- (0,-1);
  \draw (1,0) -- (1,-1);

  \draw [<-](0,-2) -- (1,-1); 
  \draw[white, line width=10pt] (0,-1) -- (1,-2); 
\draw [->](0,-1) -- (1,-2) ;

  \node at (-0.25,1.25) {\small $a$ };
  \node at (1.25,1.25) {\small $x$ };
  \node at (-0.5,-0.5) {\small $y$ };
  \node at (1.5,-0.5) {\small $b$ };
  \node at (-0.25,-2.25) {\small $c$ };
  \node at (1.25,-2.25) {\small $z$ };

\end{scope}

\begin{scope}[xshift=10.6cm]

\node at (0.25,-0.5){\small $\begin{cases}
    \W(L) := \langle [s],[t]\rangle, \\
    \W(R) := \left\langle \begin{matrix}
        [a],[b],[c], \\ [x],[y],[z]
    \end{matrix}\ \left|\  \begin{matrix}[x]=[y]=[z],\\ [a]=[c]=[x][b][x]^{-1}\end{matrix} \right. \right\rangle ,\\
    \phi_{R2}\colon \W(L) \to \W(R),\\
    [s] \mapsto [a],\ [t] \mapsto [x]
\end{cases}$};
\end{scope}

\end{scope}
    \end{tikzpicture}\end{gathered}
    \label{eq: R1 induced homomorphism}
\end{equation*}

\subsection{Review of the classical peripheral system for welded knots}\label{sec:rev-classical-peripheral}
We now review the construction of the peripheral system of a welded knot. At this stage, we adopt a combinatorial approach. 

Let $D$ be a welded link diagram.
\begin{define}[Partial longitudes]
    Let \(a,a'\) be arcs on the same component of \(D\). The \emph{partial longitude}, \(p_D(a,a')\), is defined as the element in \(W(D)\) obtained in the following way, \cite{eisermann2007knot, audoux2024characterization},
    
     We travel along \(D\) with respect to the direction the component is oriented, starting  at the arc $a$ and ending at the arc $a'$ (if $a=a'$, one does a complete loop along the component). We start with the identity of $\W(D)$, and then, iteratively, when passing a crossing:
        \begin{enumerate}
                \item  left-multiply by the following elements when underpassing a classical crossing, 
            \begin{itemize}
            \item \([y]^{-1}[x]\) when arc   initially labelled $x$ underpasses an arc coloured $y$ at a positive crossing,
            \item \([x][y]^{-1}\)when arc initially coloured $y$ underpasses  the arc \(x\) at a negative crossing;
            \end{itemize}
            \item left-multiply by $1_{\W(D)}$ when passing an overcrossing;
            \item left-multiply by $1_{\W(D)}$, when passing a  welded crossing.
    \end{enumerate}

    These local rules for partial longitudes are summarised in the equation below 
\begin{equation}
    \begin{gathered}
        \begin{tikzpicture}[scale=1.2, line width=1pt, >=stealth]

\begin{scope}[xshift=0cm]

  \draw (0,1) -- (0.4,0.6) ;
  \draw [->](0.6,0.4) -- (1,0); 
 
  \draw[white, line width=4pt] (0,0) -- (1,1); 
  \draw [<-](0,0) -- (1,1);

  \node at (-0.1,1.1) {\small $x$}; 
  \node at (1.1,1.1) {\small $y$};

  \node at (-0.4,0.7) {\small $[y]^{-1}[x]$};
  \node at (1.2,0.6) {\small $1_{\W(D)}$};
  \node[circle,fill=blue!50, scale=0.5] at (0.3,0.7) {};
    \node[circle,fill=red!50, scale=0.5] at (0.7,0.7) {};

\end{scope}

\begin{scope}[xshift=3cm]

  \draw [<-](0,0) -- (0.4,0.4);
  \draw (0.6,0.6) -- (1,1);

  \draw[white, line width=4pt] (0,1) -- (1,0);
  \draw[->] (0,1) -- (1,0);

  \node at (-0.1,1.1) {\small $x$};
  \node at (1.1,1.1) {\small $y$};

 \node at (1.4,0.7) {\small $[x][y]^{-1}$};
 \node at (-0.15,0.6) {\small $1_{\W(D)}$};
 \node[circle,fill=blue!50, scale=0.5] at (0.7,0.7) {};
 \node[circle,fill=red!50, scale=0.5] at (0.3,0.7) {};

\end{scope}

\begin{scope}[xshift=6cm]

  \draw [<-](0,0) -- (1,1);

  \draw[->] (0,1) -- (1,0);

  \node at (-0.1,1.1) {\small $x$};
  \node at (1.1,1.1) {\small $y$};

  \node at (1.2,0.6) {\small $1_{\W(D)}$};
 \node at (-0.15,0.6) {\small $1_{\W(D)}$};
  \draw (0.5,0.5) circle (0.1);
 \node[circle,fill=red!50, scale=0.5] at (0.7,0.7) {};
 \node[circle,fill=red!50, scale=0.5] at (0.3,0.7) {};
\end{scope}
\end{tikzpicture}
    \end{gathered}
     \label{eq:calculating classical longitudes}
\end{equation}
    
For an arc $a$, we call $p_D(a,a)\in \W(D)$ the \emph{preferred longitude of $D$, starting at $a$.}
\end{define}

\noindent \textbf{Note:} The factor $[x]^{\pm 1}$  at the point when a strand `coloured' with $x$ passes under a strand coloured by $y$ arises from the fact that we are picking a preferred longitude which has linking number 0 with the respective component to build the corresponding element of the knot group; see \cite[2A. Peripheral system.]{eisermann2007knot}. These factors also make the peripheral system automatically invariant under the Reidemeister 1 moves, and dropping this $[x]^{\pm 1}$ factor instead gives a framed link invariant.
\begin{example}
Figure \ref{fig:example peripheralsystem for trefoil} demonstrates the calculation for the preferred longitude of the right-handed trefoil, with the arc \(a\) chosen as the initial arc.
\begin{figure}[hb]
    \centering

\begin{tikzpicture}[scale = 0.6, line width=1pt, >=stealth]
\draw[black,line width =1,-stealth] (0,0) .. controls +(0,1) and +(-1,0) ..
(1.5,3.1);
\draw[black,line width =1] (0,0) .. controls +(0,-1) and +(-1,0) ..
(1.5,-2.6);
\draw[black,line width =1] (6.5,0) .. controls +(0,1) and +(1,0) ..
(5,3.1);
\draw[black,line width =1] (6.5,0) .. controls +(0,-1) and +(1,0) ..
(5,-2.6);
\draw[black,line width =1] (1.3,3.1).. controls +(1.5,0.01) and +(0,1) ..
(4,1.5);
\draw[white,double=black,line width = 2.5pt,double distance=1pt] (5,3.1) .. controls +(-1.5,-0.01) and +(0,1) ..
(2.5,1.5);
\draw[black,line width =1] (2.5,1.5) .. controls +(0,-1) and +(0,1) ..
(4,-1);
\draw[white,double=black,line width = 2.5pt,double distance=1pt] (4,1.5) .. controls +(0,-1) and +(0,1) ..
(2.5,-1);
\draw[black,line width =1] (2.5,-1) .. controls +(0,-1) and +(-1,0) ..
(5,-2.6)
;
\draw[white,double=black,line width = 2.5pt,double distance=1pt] (4,-1) .. controls +(0,-1) and +(1,0) ..
(1.5,-2.6);

\node at (1.2,3.5){\small $a$};
\node at (4.9,3.5){\small $b$};

\node at (2.1,1.7){\small $b'$};
\node at (4.4,1.7){\small $c $}; 

\node at (2.1,-0.6){\small \(c'\)}; 
\node at (4.4,-0.7){\small $a'$};

\filldraw [blue] (2.5,2.95) circle (2pt);
\node at (2.5,3.4){\footnotesize {$[b]^{-1}[a]$}};

\filldraw [blue] (2.8,0.75) circle (2pt);
\node at (1.6,0.8){\footnotesize {$[c]^{-1}[b']$}};

\filldraw [blue] (2.8,-1.74) circle (2pt);
\node at (1.6,-1.7){\footnotesize {$[a']^{-1}[c']$}};

\begin{scope}[xshift = 15cm]
\node at (0,1) {\small $\W(D)= \tikzlangle[6ex] \{a,a',b,b',c,c'\}  \left| \, \begin{matrix} 
   \lb c\rb =\lb b'\rb ^{-1}\lb a\rb \lb b\rb     \\
   \lb a'\rb =\lb c'\rb ^{-1}\lb b'\rb \lb c\rb \\
    \lb b\rb  =\lb a\rb ^{-1}\lb c'\rb \lb a'\rb \\
     \ \lb a\rb =\lb a'\rb ,\ \lb b\rb =\lb b'\rb ,\ \lb c\rb =\lb c'\rb \ \ 
   \end{matrix} \right. \tikzrangle[6ex] $  
   } ;
 \node at (0.5,-1) {$\cong \big\langle  \{a, b\} \mid \lb a\rb \lb b\rb \lb a\rb =\lb b\rb \lb a\rb \lb b\rb  \big\rangle $}  
    ;
    
\end{scope}

\begin{scope}[xshift = 9cm]
\node at (2,-4) {\small
   $p_{D}(a,c)=[b]^{-1}[a] $, \quad \quad $p_{D}(a,b)=[a']^{-1}[c'][b]^{-1}[a]$, \quad \quad $p_{D}(a,a)=[c]^{-1}[b'][a']^{-1}[c'][b]^{-1}[a]$ };
\end{scope}

\end{tikzpicture}

    \caption{Computation of the Wirtinger group of the (right-handed) trefoil knot, along with some examples of partial longitudes.}
    \label{fig:example peripheralsystem for trefoil}
\end{figure}
\end{example}

\begin{define}
    A \emph{pointed welded link diagram}, $\big(D,(a_{c})_{c \in \C(D)}\big)$ consists of an (as usual oriented) welded link diagram \(D\), along with a choice of arc \(a_c\) from each component \(c\) in \(\C(D)\). The sequence $(a_c)_{c \in \C(D)}$  is called a \emph{pointing of $D$.}
\end{define}

Let $\big(D,(a_{c})_{c \in \C(D)}\big)$ be a pointed welded 
link diagram. 

\begin{define}\label{Classperiphedef}
     The \emph{peripheral system} of
     $\big(D,(a_{c})_{c \in \C(D)}\big)$  is the triple, \[\mathcal{P}\big(D,(a_{c})_{c \in \C(D)}\big)=\big(\W(D), (m_c, l_c)_{c \in \C(D)}\big),\] consisting of: \begin{enumerate}
        \item the Wirtinger group $\W(D)$ of $D$;
        \item and, 
        for each component $c\in \C(D)$,  
        \begin{enumerate}
            \item the element $m_c=[a_c]\in \W(D)$, which we call the \emph{preferred meridian} of $c$;
            \item the element $l_c=p_D(a_c,a_c)\in \W(D)$, called \emph{the preferred longitude of $c$}.
\end{enumerate}
\end{enumerate}
\end{define}

The peripheral system for welded knots and links has been studied in depth; see for example \cite{kim2000virtual,audoux2024characterization}. Crucially,  properly interpreted, the peripheral system provides a complete invariant of classical (one-component) knots; see \cite{BurdeZieschangHeusener+2013}(Theorem 3.15), following the work of Waldhausen \cite{waldhausen1968irreducible}. 

\subsection{The invariance of the peripheral system under chosen arcs and Reidemeister moves}\label{sub-class-welded-moves-invariances}

We let the unit circle $S^1$ be based at $1$.
In the case of classical knots, $K$, the following result is usually proven directly from the topological interpretation of meridian and longitude, where each arise from  the image of the obvious generators of $\pi_1(S^1\times S^1) \cong \Z\times \Z$ under a diffeomorphism $F\colon S^1 \times S^1 \to \partial(\eta(K))$, where $\eta(K)$ is  an open regular neighbourhood of $K$, and where $F(1\times S^1)$ has zero linking number with $K$. A similar topological interpretation is also available for the peripheral structure of welded knots, by considering the tube map; see \cite{winter2009classification}.

Although this topological argument is well understood (and possibly simpler), later on, we will construct a higher order peripheral structure for welded links, for which the topological interpretation is less well known. Hence we will use mainly a combinatorial framework for the construction.
The following combinatorial proof immediately lifts to the analogous result for the higher peripheral structure of welded links (Lemma~\ref{lem: higherpartiallongitudes commute with meridians}).

\begin{lemma}\label{partiallongitudes}
Let $D$ be a welded link diagram. For any arcs \(a,a'\), on the same component in \(D\), 
\[[a'] = p(a,a')[a]p(a,a')^{-1}.\]
In particular,
\[[a] = p(a,a)[a]p(a,a)^{-1}.\]
In particular, if $\big(D,(a_{c})_{c \in \C(D)}\big)$ is a pointed welded link diagram, and $c$ is a component of $D$, then  the preferred longitude of $c$ always commutes with the respective preferred meridian.
    
\end{lemma}

\begin{proof}
    First we see that this is true for any arcs 
    \(a,a'\) separated by a single crossing. At a positive crossing with underpassing arc labelled \(x\) and overpassing arc \(y\), as depicted in Equation~\eqref{eq:calculating classical longitudes}, we have that \(p(x,x')=y^{-1}x\), where \(x'\) denotes the arc after \(x\) with respect to the orientation. This crossing also gives the relation \(x' = y^{-1} x y\), so we have that 
    \[x' = y^{-1} x x x^{-1} y= p(x,x')xp(x,x')^{-1}\]
    as required.
    Similarly, at a negative crossing with underpassing arc \(y\) and overpassing arc \(x\), \(p(y,y')=xy^{-1}\), and \(y' = x y x^{-1}\), so
    \[y' = xy^{-1} y yx^{-1}= p(y,y')yp(y,y')^{-1}.\]
    Therefore, by induction, this is true for any arcs \(a,a'\) on the same component of \(D\).
\end{proof}

\begin{lemma}\label{lem: different pointing gives conjugation}
    Let \(D\) be a welded link diagram, \((a_c)_{c\in \C(D)}\) and \((a'_c)_{c\in \C(D)}\) be pointings of \(D\), and 
    \begin{align*}
    \EuScript{P}(D,(a_c)_{c\in \C(D)}) &= (\W(D) , (m_c, l_c)_{c\in \C(D)})\\
    \EuScript{P}(D,(a'_c)_{c\in \C(D)}) &= (\W(D) , (m'_c, l'_c)_{c\in \C(D)})\end{align*} be the associated peripheral systems. Then for each \(c \in \C(D)\), there exists some \(w_c \in \W(D)\) such that 
    \[m'_c = w_c m_c w_c^{-1}, \qquad l_c' = w_c l_c w_c^{-1}. \]
\end{lemma}
\begin{proof}
    The first relation follows immediately from Lemma~\ref{partiallongitudes}, by setting \(w_c = p(a_c,a_c')\). Furthermore, it is clear from the definition of the partial longitude, that the preferred longitude \(l=p(a,a)\) satisfies
    \[p(a',a')p(a,a')=p(a,a')p(a,a)\]
    Hence, we also have that
    \[l'_c=p(a'_c,a'_c)=p(a_c,a_c')\ l_c\ p(a_c,a'_c)^{-1}. \qedhere\]
\end{proof}

Recall that a weld-equivalence \(r\), between diagrams $D$ and $D'$, induces a bijection \(f_r\colon \C(D) \to \C(D')\),  and a specific  group isomorphism $\phi_r\colon \W(D)\to \W(D')$.

 The following result makes use of the previous Lemma.
\begin{proposition}\label{classical peripheral equivalence}
 Let \(D, D'\) be welded link diagrams, and suppose we have a weld-equivalence \(r\) from \(D\) to \(D'\).  Consider any two pointings \((a_c)_{c\in \C(D)}\) and \((b_c)_{c\in \C(D')}\), with ensuing  peripheral systems for $D$ and $D'$, as usual denoted 
 \[\EuScript{P}(D,(a_c)_{c\in\C(D)}) = (\W(D) , (m_c, l_c)_{c\in \C(D)}) \quad \textrm { and } \quad \EuScript{P}(D',(b_c)_{c\in \C(D')}) = (\W(D') , (m'_c, l'_c)_{c\in \C(D')}).\]
    Then for each component \(c\in \C(D)\), there exists an element \(w_c \in \W(D')\) satisfying that,
    \begin{align*}
 &   m_{f_r(c)}' = w_c \phi_r(m_c)w_c^{-1}, & l_{f_r(c)}' = w_c \phi_r(l_c)w_c^{-1}.
    \end{align*}
\end{proposition}

\begin{proof}[Proof (sketch)]

1.  Given a welded knot diagram $D$, a subset of the plane, the proof makes use of what we call a \emph{basing} of $D$. This is a map $b\colon \C(D) \to D \setminus \{\textrm{crossings}\}$, $c\mapsto b_c$, where for each $c$, $b_c$ is in $c$.
Choosing for each point  $x\in D \setminus \{\textrm{crossings}\}$ the arc $A^{D}(x)$, it belongs to, gives that any basing $b$ of $D$ gives rise to a pointing, $A^{D}(b_c)_{c\in \C(D)}$, of $D$. The peripheral structure $\EuScript{P}(D,b)$ is defined to be the one of $(D,A^{D}\circ b)$.

2. Let $\mu$ be a Reidemeister move from $D$ to $D'$. A pointing of $D$ does not give rise (automatically) to a pointing of $D'$; for instance it may happen that an arc in $D$ `disappears' completely when passing to $D'$, for example in a Reidemeister 2 move, and it can also happen, for example in a Reidemeister 1 move, that an arc is split into several. We use basings of knot diagrams to get around this issue. Note that any pointing \((a_c)_{c \in \C(D)}\), of $D$, can be lifted (not uniquely) to a basing \( (\widehat{a_c})_{c \in \C(D)}\), of $D$, such that \(A^D(\widehat{a_c})=a_c\).

3. Let $(D,(a_c)_{c\in\C(D)})$ and $(D',(a'_c)_{c'\in\C(D')})$ be pointed welded link diagrams. Suppose that we have a Reidemeister move $\mu$, from $D$ to $D'$, so $\mu$ happens inside a disk, which we can assume, does not contain the entirety of any component of $D$ or of $D'$. Choose a  basing $({b_c})$  of $D$ and $D'$, such that none of these chosen points of the components of $D$ are contained in the disk where $\mu$ happens. By Lemma~\ref{lem: different pointing gives conjugation} there exists, for each \(c \in \C(D)\), some \(w_c \in \W(D)\) such that 
 \[[A^D(b_c)] = w_c m_c w_c^{-1} \qquad \textrm{ and } \qquad p_D(A^D(b_c),A^D(b_c)) = w_c l_c w_c^{-1}. \]
Here recall that given an arc $a$, $[a]\in \W(D)$ denotes the associated element of the Wirtinger group. 

4. Since the Reidemeister move $\mu$, from $D$ to $D'$, happens in a disk which has empty intersection with  $\{ b_{c} \mid c \in \C(D)\}$, we then have an induced basing $b'$ of $D'$, with $b'_{f_\mu(c)}=b_c$ for each $c \in \C(D)$. Let \(
m_D\colon \Arcs(D) \to \W(D)\) denote the map \(a \mapsto [a]\), and analogously for $D'$. It follows immediately that the following diagram commutes, as the basing for $D$ and $D'$ are outside the disk where $\mu$ happens,
$$\vcenter{\xymatrix{\C(D)\ar[d]_{f_\mu} \ar[r]^-{b} & D \setminus\{\textrm{crossings}\}\ar[r]^-{A^{D}} & \Arcs(D) \ar[r]^{m_D} & \W(D) \ar[d]^{\phi_\mu }\\ \C(D') \ar[r]_-{b'}& D' \setminus \{\textrm{crossings}\} \ar[r]_-{A^{D'}} & \Arcs(D') \ar[r]_{m_{D'}} & \W(D'). }}
    $$

Likewise, let \(l_D\colon \Arcs(D) \to \W(D)\) denote the map \(a \mapsto p_D(a,a)\), and analogously for $D'$, we also have that the following diagram commutes,

$$\vcenter{\xymatrix{\C(D)\ar[d]_{f_\mu} \ar[r]^-{b} & D \setminus\{\textrm{crossings}\}\ar[r]^-{A^{D}} & \Arcs(D) \ar[r]^{l_D} & \W(D) \ar[d]^{\phi_\mu}\\ \C(D') \ar[r]_-{b'}& D' \setminus \{\textrm{crossings}\} \ar[r]_-{A^{D'}} & \Arcs(D') \ar[r]_{l_{D'}} & \W(D'). }}
    $$
This can be verified using a case-by-case analysis, for each Reidemeister move, we give an example below, and all cases in Appendix~\ref{appendix: calculations}.
\begin{equation*}
\centering
    \begin{gathered}
     \begin{tikzpicture}[scale=0.6, line width=1pt, >=stealth]

\begin{scope}[yshift= -6cm]

   \begin{scope}[xshift = -6cm]

    \node at (-2,-0.5) {\small $L:$ };

     \draw[gray, dashed, line width =1](0.5,-0.5) circle (45pt);

       \draw [->](0,1) -- (0,-2) ;
  \draw [->](1,1) -- (1,-2) ;

  \node at (-0.5,0) {\small $s$ };
  \node at (1.5,0) {\small $t$ };

  \node at (3.5,-0.5) {\small $\leftrightarrow$ };
   \end{scope}

\begin{scope}[xshift=1cm]

 \node at (-2,-0.5) {\small $R:$ };

 \draw[gray, dashed, line width =1](0.5,-0.5) circle (45pt);
 
  \draw (0,1) -- (1,0) ;

  \draw[white, line width=10pt] (0,0) -- (1,1); 
  \draw (0,0) -- (1,1); 

  \draw (0,0) -- (0,-1);
  \draw (1,0) -- (1,-1);

  \draw [<-](0,-2) -- (1,-1); 
  \draw[white, line width=10pt] (0,-1) -- (1,-2); 
\draw [->](0,-1) -- (1,-2) ;

  \node at (-0.25,1.25) {\small $a$ };
  \node at (1.25,1.25) {\small $x$ };
  \node at (-0.5,-0.5) {\small $y$ };
  \node at (1.5,-0.5) {\small $b$ };
  \node at (-0.25,-2.25) {\small $c$ };
  \node at (1.25,-2.25) {\small $z$ };

\end{scope}

\begin{scope}[xshift=10.6cm]

\node at (0.25,-0.5){\small $\begin{cases}
    \W(L) := \langle [s],[t]\rangle, \\
    \W(R) := \left\langle \begin{matrix}
        [a],[b],[c], \\ [x],[y],[z]
    \end{matrix}\ \left|\  \begin{matrix}[x]=[y]=[z],\\ [a]=[c]=[x][b][x]^{-1}\end{matrix} \right. \right\rangle ,\\
    P_D(x,z)=1_{\W(D)}\\
    P_D(a,c) = [x]^{-1}[a][y][b]^{-1}=[b][b]^{-1} = 1_{\W(D)}.
\end{cases}$};
\end{scope}

\end{scope}

    \end{tikzpicture}\end{gathered}
    \label{eq: R2 induced homomorphism}
\end{equation*}
    
 5. The result then follows by applying Lemma~\ref{lem: different pointing gives conjugation} again to move from the pointing of $D'$ induced by $b'$ to the original pointing of $D'$.
 
\end{proof}

\section{The fundamental  \(\pi \)-module of a welded link}

\subsection{$\pi$-modules and their morphisms}

The concept of a $\pi$-module, as a two-sorted  algebraic structure, was used in \cite{damiani2021canonical} as a higher order version of groups.

\begin{define}
    A \emph{\(\pi\)-module} is a triple \((G,A, \rhd)\), where \(G\) is a group, \(A\) is an abelian group, and \(\rhd \) is a left action by automorphisms of \(G\) on \(A\). We will call $G$ the \emph{base-group} of the $\pi$-module, and $A$ the \emph{module group}.
\end{define}

\begin{define}
    Let \((G, A, \rhd )\) and \((G', A', \rhd' )\) be \(\pi\)-modules, a morphism  $(\phi_1,\phi_2)\colon (G, A, \rhd ) \to (G', A', \rhd' )$, of \(\pi\)-modules is a pair of group homomorphisms \(\phi_1\colon G\rightarrow G'\)  and  \(\phi_2\colon A\rightarrow A'\) such that for all \(g\in G\), \(a\in A\), we have
    \[\phi_2(g\rhd a)=\phi_1(g)\rhd ' \phi_2(a).\]
Moreover, an isomorphism of \(\pi\)-modules is a morphism of \(\pi\)-modules \((\phi_1,\phi_2)\) such that  \(\phi_1\colon G\rightarrow G'\)  and \(\phi_2\colon A\rightarrow A'\) are group isomorphisms.
\end{define}
\noindent We denote the set of $\pi$-module  morphisms from $((G,A,\rhd)$ to  $(G',A',\rhd')$ by $\Hom_{\boldsymbol{\pi}}\big((G,A,\rhd),(G',A',\rhd')\big)$.

The $\pi$-modules and their morphisms define the \emph{category of \(\pi\)-modules} \cite{damiani2021canonical}, which we will denote \(\boldsymbol{\pi}\mathbf{Mod}\). Moreover, the isomorphisms in \(\boldsymbol{\pi}\mathbf{Mod}\) are exactly those already defined. 

The category \(\boldsymbol{\pi}\mathbf{Mod}\) is closed under all small colimits, hence including pushouts. We give explicit forms of coequalisers and coproducts in Appendix~\ref{sec: Colimits of pi-modules}.

Given a pointed space, $(X,x)$ the usual action of $\pi_1(X,x)$ on $\pi_2(X,x)$ gives a  $\pi$-module, $\pi_{(1,2)}(X,x)$. This gives a functor from the category of pointed spaces to the category of $\pi$-modules.

Note that, unlike the fundamental group functor, no simple van Kampen theorem is at hand to compute $\pi_{(1,2)}(X,x)$. This can be circumvented by using instead crossed modules, \cite{BHS,Brown1999}, as recalled in the Appendix.
\subsubsection{$\pi$-modules versus semidirect products}Although, in  the framework introduced in this paper it is more natural to work with \(\pi\)-modules, there is a close relation to the semidirect product of the relevant groups. This connection is provided by a functor \(\mathcal{F}_{\mathrm{sem}}\colon \boldsymbol{\pi}\mathbf{Mod} \to \mathbf{Grp}\), where $\mathbf{Grp}$ is the category of group and homomorphisms, such that, on objects,
$
    \mathcal{F}_{\mathrm{sem}} (G,A,\rhd ) = G\ltimes_\rhd A $
    and, on morphisms $(\phi_1,\phi_2)\colon
  (G,A,\rhd) \to  (G',A',\rhd')$ is sent to the group homomorphism $\mathcal{F}_{\mathrm{sem}}(\phi_1,\phi_2)\colon G \ltimes_\rhd  A \to  G' \ltimes_{\rhd'} A'$, where $ (g,a) \mapsto (\phi_1(g),\phi_2(a))$. Recall our convention for the semidirect product \(G \ltimes H\) is \((x,a)(y,b)= \big(xy,(y^{-1}\rhd a)b\big )\).

This functor is faithful, but importantly it is not full (Remark 3.10, \cite{damiani2021canonical}). Notably, inner automorphisms i.e. conjugations in the semidirect product, cannot always be realized by a \(\pi\)-module morphism. 

\subsubsection{Totally free $\pi$-modules}

Let $x$ and $\ell$ be abstract symbols. An important example of a $\pi$-module is the following one, appearing in  \cite{damiani2021canonical}.
\begin{define}\label{def: monster pi modules} We define the $\pi$-module $\M(x,\ell)$, where the bottom group is the free group $F_x$ on $\{x\}$. The module group, $A_{(x,\ell)}$ of $\M(x,\ell)$, is the underlying abelian group of the free $\Z[F_x]$-module, $\Z[F_x]\{\ell\}$,  on $\{\ell\}$,  where  $\Z[F_x]$ is the group ring of $F_x$. The action of $F_x$ on $A_{(x,\ell)}$ is the restriction of the scalar multiplication of the free module $\Z[F_x]\{\ell\}$ to the group $F_x$. 
\end{define}
So, $\M(x,\ell)$ is isomorphic to the $\pi$-module obtained from the obvious action (by multiplication) of $\langle t \rangle:=\{t^n\}_{n \in \mathbb{Z}}$, infinite multiplicative  cyclic group, on the underlying abelian group of the ring, $\Z[t,t^{-1}]$ of Laurent polynomials with coefficients in $\Z$.

The following result follows from elementary arguments; see \cite{damiani2021canonical}.
\begin{lemma}\label{lem: notation fga}
Let $(G,A,\rhd)$ be a $\pi$-module. Pick $g\in G$ and $a\in A$. There exists a unique map of $\pi$-modules, $f_{g,a}\colon \M(x,\ell) \to (G,A,\rhd)$, whose bottom group component, $f_{g,a}^1\colon F_x \to G$ sends $x$ to $g$, and whose module group component,  $f_{g,a}^2\colon A_{x,\ell} \to A$ sends $\ell$ to $a$.
\end{lemma}

\begin{lemma}
Given finite sets of symbols $x_1, \dots, x_n$ and $\ell_1, \dots, \ell_n$ then we have a canonical isomorphism of $\pi$-modules, $$\coprod_{i=1}^n \M(x_i,\ell_i)\cong \big(F(\{x_1,\dots, x_n\}), \mathbb{Z}[F(\{x_1,\dots, x_n\})]\{\ell_1\,\dots, \ell_n\}, \rhd \big)  $$
\end{lemma}
\begin{proof} This can be proven by checking the universal property.
\end{proof}
\noindent We will denote as shorthand \(\M_n\) for the \(\pi\)-module \(\coprod_{i=1}^n \M(x_i,\ell_i)\). Let $U$ denote the unknotted, unlinked circle embedded in \(D^3\). Let also $U_n$ be the $n$-component unlink. The following gives a topological interpretation of totally free $\pi$-modules.
\begin{lemma}\label{lem:ball-hoops}
We have an isomorphism  \(\M(x,\ell) \cong \pi_{(1,2)} (D^3 \setminus U),x\), where we pick a base-point in $\partial D^3$. On the free generators, we send $x$ and $\ell$ to the elements, $[g_x] \in \pi_1(D^3 \setminus U,c)$ and $[A_\ell] \in \pi_2(D^3 \setminus U,c)$ indicated in the figure below. (Hence the balloons and hoops nomenclature, \cite{BarNatan,bullivant2018representations,damiani2021canonical}.)
$$    \begin{tikzpicture}[scale=1, line width=1pt, >=stealth]

]
\begin{scope}[xshift = -0.2cm]

\node at (0,0){\includegraphics[scale = 0.8]{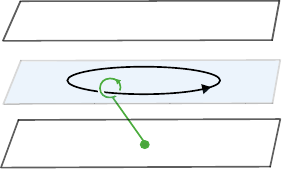}};
\node at (-0.05,0.2) {\scriptsize \color{ForestGreen}\(g_{\x}\)};

\end{scope}

\begin{scope}[xshift = 5.5cm]

\node at (0,0){\includegraphics[scale = 0.68]{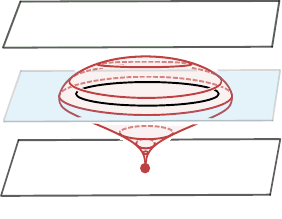}};
\node at (1.3,0.2) {\small \textcolor{BrickRed}{\(A_\ell\)}};

\end{scope}
\end{tikzpicture}$$

More generally, if $n$ is a positive integer, $\M_n \cong \pi_{(1,2)}(D^3\setminus U_n,* ).$
\end{lemma}
\begin{proof}
 Two arguments are given in   \cite[Subsection 4.1]{damiani2021canonical}; see also \cite{bullivant2018representations}. 
\end{proof}

\subsection{The fundamental $\pi$-module of a welded link}

Let \(D\) be an oriented welded link diagram. In addition to the Wirtinger group \(\W(D)\), we associate to \(D\) a \(\mathbb{Z}[\W(D)]\)-module \(B(D)\). We now define \(B(D)\) via a combinatorial construction. The relations introduced below are motivated by the \(\mathbb{Z}[\pi_1(\R^4 \setminus \Tube(D))]\)-module arising from the natural action of $ \pi_1(\R^4 \setminus \Tube(D)) $ on $ \pi_2(\R^4 \setminus \Tube(D))$, which will be discussed in Section~\ref{sec: toplogical interpretation}. 

We start by forming the group ring, $\mathbb{Z}[\W(D)]$, of $\W(D)$.
Let \(\mathbb{Z}[\W(D)]\{Arcs(D)\}\) denote the free \(\mathbb{Z}[\W(D)]\)-module with basis the set  $\Arcs(D)$. Given an arc $a$, the
{corresponding}
free basis element is denoted $K_a$. We can then associate, to each crossing of $D$, a relation (also appearing in \cite{bullivant2018representations,damiani2021canonical, kauffman2008invariants}) in  \(\mathbb{Z}[\W(D)]\{Arcs(D)\}\)
as shown in Equation \eqref{eq:higherrel}, below,
\begin{equation}\label{eq:higherrel}
\begin{gathered}
\begin{tikzpicture}[scale=1, line width=1pt, >=stealth]
\begin{scope}[xshift=0cm]
 
  \draw (0,1) -- (0.4,0.6) ;
  \draw [->](0.6,0.4) -- (1,0); 

  \draw[white, line width=4pt] (0,0) -- (1,1); 
  \draw [<-](0,0) -- (1,1);

  \node at (-0.1,1.3) {\small $K_x$};
  \node at (1.1,1.3) {\small $K_y$};  
  \node at (-0.1,-0.2) {\small $K_w$};
  \node at (1.1,-0.2) {\small $K_z$}; 

  \node at (0.7,-1) {\small $K_w\sim K_x + K_y - [y]^{-1} \rhd K_x$,};
   \node at (-0.12,-1.5) {\small$K_z\sim[y]^{-1}\rhd K_x $ };
\end{scope}

\begin{scope}[xshift=5cm]

  \draw [<-](0,0) -- (0.4,0.4);
  \draw (0.6,0.6) -- (1,1);

  \draw[white, line width=4pt] (0,1) -- (1,0);
  \draw[->] (0,1) -- (1,0);

  \node at (-0.1,1.3) {\small $K_x$}; 
  \node at (1.1,1.3) {\small $K_y$}; 
  \node at (-0.1,-0.2) {\small $K_w$}; 
  \node at (1.1,-0.2) {\small $K_z$};  

   \node at (-0.02,-1) {\small $ K_w\sim[x]\rhd K_y,
   $ };
     \node at (0.8,-1.5) {\small $
  K_z\sim K_x + K_y - [x] \rhd K_y
   $ };

\end{scope}

\begin{scope}[xshift=10cm]

  \draw [<-](0,0) -- (1,1); 
  \draw[->] (0,1) -- (1,0);
 \draw (0.5,0.5) circle (0.15);

  \node at (-0.1,1.3) {\small $K_x$}; 
  \node at (1.1,1.3) {\small $K_y$}; 
  \node at (-0.1,-0.2) {\small $K_w$}; 
  \node at (1.1,-0.2) {\small $K_z$};  

   \node at (0.5,-1) {\small $ K_w\sim K_y,
   $ };
   \node at (0.5,-1.5) {\small $
  K_z\sim K_x.
   $ };

\end{scope}
\end{tikzpicture}
\end{gathered}   
\end{equation}

Let \(R(D)\) denote the set of these relations, interpreted as $\mathbb{Z}[W(D)]$-module relations. Finally, we define the module \(B(D)\) as a quotient module of  \(\mathbb{Z}[\W(D)]\{Arcs(D)\}\), given by 
\[B(D)=\mathbb{Z}[\W(D)]\{Arcs(D)\}/\langle R(D)\rangle\]
where \(\langle R(D)\rangle\) denotes the sub $\mathbb{Z}[\W(D)]$-module generated by \(R(D)\).

\begin{define}\label{def: fundamental pi-module}
    The \emph{fundamental \(\pi\)-module} of the welded link diagram \(D\), is the triple \[\B(D):= (\W(D),B(D),\rhd ).\]
Here $\W(D)$ acts on the underlying abelian group of \(B(D)\) via the module action of $\Z[\W(D)]$. We call $\B(D)$ the \emph{balloons module} of $D$, following the nomenclature of \cite{bullivant2018representations,damiani2021canonical,BarNatan}.
\end{define}

\begin{notation}
 Given an arc $a$ of $D$, the corresponding element of $B(D)$ is denoted $[K_a]$ or $[K_a]^D$.   
\end{notation}

\begin{example}\label{Example Hopflink}

Let \(D\) and $D'$ denote the diagrams of the classical and the welded Hopf link, as shown below.

\begin{center}
\begin{tikzpicture}[scale=0.8, line width=1pt, >=stealth]

\draw[<-] (-1,1) arc[start angle=90,end angle=450,radius=1cm]; 
\draw[white, line width=10pt] (0,1.3) -- (-1,0.5);
\draw[->] (0,1) arc[start angle=90,end angle=450,radius=1cm]; 
\draw[white, line width=10pt] (0,1.3-1.8) -- (-1,0.5-1.7);
\draw[<-] (-1,1) arc[start angle=90,end angle=360,radius=1cm];

\draw[<-] (4,1) arc[start angle=90,end angle=450,radius=1cm]; 
\draw[white, line width=10pt] (0+5,1.3) -- (-1+5,0.5);
\draw[->] (5,1) arc[start angle=90,end angle=450,radius=1cm]; 
\draw (4.5,-0.85) circle (0.12);

\node at (-1.2,1.4) {\small $(a,K_a)$};
\node at (0.2,1.4) {\small $(b,K_b)$};
\node at (-0.5,-1.3) {\small Hopf link};

\node at (3.8,1.4) {\small $(a,K_a)$};
\node at (5.2,1.4) {\small  $(b,K_b)$};

\node at (4.5,-1.3) {\small Welded Hopf link};

\end{tikzpicture}
\end{center}

The Wirtinger groups of both diagrams (with arcs labelled as indicated) are given by
\[\W(D') \cong \W(D) \cong \big\langle [a] , [b]\mid [a] [b] = [b][a]\big\rangle \cong \Z \oplus \Z.\]
So, in both cases, the group ring of the Wirtinger group is isomorphic to the  ring $\Z[s,s^{-1},t,t^{-1}]$ of Laurent polynomials in two commuting variables.

Turning to the balloons modules,  the one for the  classical Hopf link is given by
\begin{align*}
B(D)&=\Z[\W(D)]\{[K_a],[K_b]\}\Big / [K_b] = [a]^{-1} \rhd ([K_a] + [K_b] - [b]^{-1} \rhd [K_a])\\
&\cong \Z[s,s^{-1},t,t^{-1}]\{K,J\} \Big / J=s^{-1} \rhd \big ( K+J-t^{-1}\rhd K\big).
\end{align*}
On the other hand the balloons module for the welded Hopf link is:
\begin{align*}
B(D')&=\Z[\W(D)]\{[K_a],[K_b]\}\Big/  [K_a] =   [b]^{-1} \rhd [K_a]
\\
&\cong \Z[s,s^{-1},t,t^{-1}]\{K,J\} \Big / K=t^{-1} \rhd K .
\end{align*}

The resulting $\pi$-modules, $\B(D)$ and $\B(D')$ are not isomorphic. This may be shown using the counting invariant, see Definition~\ref{higher counting}. A suitable $\pi$-module  $(G,A,\rhd)$ for which $I_{(G,A,\rhd)}(D)\neq I_{(G,A,\rhd)}(D')$ is the $\pi$-module obtained from the action of $\Z_2$ on $\Z_3$ where $1\rhd z=-z$.

\end{example}

\subsection{Fundamental $\pi$-modules are invariant under welded equivalences}
A planar isotopy, $\mu$, between $D$ and $D'$ gives an obvious isomorphism of $\pi$-modules, $\Phi_{(\mu)}\colon \B(D) \to \B(D')$. Less trivially, as we will show in the section, this is also the case for welded Reidemeister moves.  As standard in the literature, and as already shown in the Wirtinger group case, this will be done `locally' in the diagram, and we will use pushouts of $\pi$-modules, and their maps to build $\pi$-module maps between the entire diagrams. The ideas are simple, though the details require careful treatment. We will follow the same approach as in the construction of the classical peripheral system in Subsection \ref{sub-class-welded-moves-invariances}.

\subsubsection{Pushouts of \(\pi\)-modules induced by diagrams of welded knots}\label{sec:push - piMod}
We now address the $\pi$-module analogue of Lemma \ref{lem:pushout-Groups}. We  use the notation of Subsection \ref{sec:mapsWirtinger}, which we adapt to handle also the $\pi$-module case.

Again, we start with a welded knot diagram, $D$, and a disk $S$ that intersects $D$ transversally, and away from the crossings of $D$. Consider the  free $\Z[\W(D,S)]$-module over $\Arcs(D,S)$. Given an arc $a\in \Arcs(D,S)$ the associated free generator of the module $\Z[\W(D,S)] \Arcs(D,S)$ is denoted $K^S_{a}$.

Let $B(D,S)$ be the quotient of the free $\Z[\W(D,S)]$-module over $\Arcs(D,S)$, under the relations  shown below, where we only consider those crossings contained in $S$, and we recall that given an arc $a \in \Arcs(D,S)$, the corresponding element of $\W(D,S)$ is denoted $[a]^S$, and the projection of $K_a^S$ to $B(D,S)$ is similarly denoted $[K_a]^S$. 

\begin{equation}\label{fig:higherrel-loc}
\begin{gathered}
\begin{tikzpicture}[scale=1, line width=1pt, >=stealth]
\begin{scope}[xshift=0cm]
 
  \draw (0,1) -- (0.4,0.6) ;
  \draw [->](0.6,0.4) -- (1,0); 

  \draw[white, line width=4pt] (0,0) -- (1,1); 
  \draw [<-](0,0) -- (1,1);

  \node at (-0.1,1.2) {\small $x$};
  \node at (1.1,1.2) {\small $y$};  
  \node at (-0.1,-0.2) {\small $w$};
  \node at (1.1,-0.2) {\small $z$}; 

  \node at (0.7,-1) {\small $K^S_w \sim K^S_x + K^S_y - \big([y]^S\big)^{-1} \rhd K^S_x$,};
   \node at (-0.12,-1.5) {\small$K^S_z\sim\big([y]^S\big)^{-1}\rhd K^S_x $ };
\end{scope}

\begin{scope}[xshift=5cm]

  \draw [<-](0,0) -- (0.4,0.4);
  \draw (0.6,0.6) -- (1,1);

  \draw[white, line width=4pt] (0,1) -- (1,0);
  \draw[->] (0,1) -- (1,0);

   \node at (-0.1,1.2) {\small $x$};
  \node at (1.1,1.2) {\small $y$};  
  \node at (-0.1,-0.2) {\small $w$};
  \node at (1.1,-0.2) {\small $z$};  

   \node at (-0.02,-1) {\small $ K^S_w\sim[x]^S\rhd K^S_y,
   $ };
     \node at (0.8,-1.5) {\small $
  K^S_z\sim K^S_x + K^S_y - [x]^S \rhd K^S_y
   $ };

\end{scope}

\begin{scope}[xshift=10cm]

  \draw [<-](0,0) -- (1,1); 
  \draw[->] (0,1) -- (1,0);
 \draw (0.5,0.5) circle (0.15);

  \node at (-0.1,1.2) {\small $x$};
  \node at (1.1,1.2) {\small $y$};  
  \node at (-0.1,-0.2) {\small $w$};
  \node at (1.1,-0.2) {\small $z$};  

   \node at (0.5,-1) {\small $ K^S_w\sim K^S_y,
   $ };
   \node at (0.5,-1.5) {\small $
  K^S_z\sim K^S_x.
   $ };

\end{scope}
\end{tikzpicture}
\end{gathered}   
\end{equation}

\noindent 
These are the same relations as those of  \eqref{eq:higherrel}, except that we only pick those crossings contained in $\mathring{S}$, and furthermore the underlying ground-ring is now the group ring of $\W(D,S)$. 
Restricting the action from $\Z[\W(D,S)]$ to $\W(D,S)$,  gives a $\pi$-module $\B(D,S)=(\W(D,S), B(D,S),\rhd)$. 

Below, given $a \in \Arcs(D,S)$, the projection of $K_a^S$ to $B(D,S)$ is denoted $[K_a]^S$.

We have a group homomorphism $p_S\colon \W(D,S) \to \W(D)$, $[a]^S\mapsto [a^D]$, where recall $a^D$ is the unique arc of $D$ containing $a$. Therefore we have a homomorphism of abelian groups $$p''_S\colon \Z[\W(D,S)]\{ \Arcs(D,S)\} \to\Z[\W(D)]\{\Arcs(D)\},$$  sending $g \rhd K^S_{a}$ to $p_S(g) \rhd K_{a^D}$. This clearly descends to a homomorphism $p'_S\colon B(D,S) \to B(D)$, of abelian groups, and we have a $\pi$-module map $P_S=(p_S,p'_S)\colon \B(D,S) \to \B(D)$. A $\pi$-module map $P_T\colon \B(D,T) \to \B(D)$, for \(T=\mathbb{R}^2\setminus \mathring{S}\) is analogously defined.

We wish to write down $\B(D)$ as a pushout involving $\B(D,S)$ and $\B(D,T)$, similar to that in the diagram in \eqref{eq:p-o-Wirtinger}. We hence need to define a $\pi$-module $\B(D,\partial S)$ associated with the intersection of $D$ with $\partial S.$

\begin{define}
     Let $D$ be a knot diagram, $S$ a disk that intersects $D$ transversally, away from the crossings of $D$, then we define
     \[\B(D,\partial S) := \coprod_{a \in D\cap \partial S} \M(a,K_a).\]
     As before, we have inclusion maps \[\iota'_S \colon \B(D, \partial S) \to \B(D,S), \qquad K_a \mapsto K_{a^{s}}.\]
\end{define}

\begin{lemma}\label{Lem:Push-S-T} Let $D$ be a welded knot diagram, $S$ a disk that intersects $D$ transversally, away from the crossings of $D$, and \(T=\mathbb{R}^2\setminus \mathring{S}\).
     The following is a pushout diagram, in the category of \(\pi\)-modules
    \begin{equation}\label{eq:push-pi-mod}
        \xymatrix{&\B(D,\partial S)\ar[dl]_{\iota'_S} \ar[dr]^{\iota'_T}  \\ \B(D,S) \ar[r]_{P_S}  & \B(D) &  \B(D,T). \ar[l]^{P_T}}
        \end{equation}
\end{lemma}
\begin{proof} 
    Following the same process as the proof of the  Lemma \ref{lem:pushout-Groups}. We prove that given a diagram of solid arrows, there is a unique $f\colon \B(D) \to (G,A,\rhd)$ making the diagram below commute,
     \begin{equation}\label{eq:push-pimod}
\vcenter{     \xymatrix{&\B(D,\partial S)\ar[dl]_{\iota'_S} \ar[dr]^{\iota'_T}  \\ \B(D,S) \ar[r]_{P_S} \ar[dr]_{\alpha_S}  & \B(D)\ar@{-->}[d]^{f} &  \B(D,T) \ar[l]^{P_T}\ar[dl]^{\alpha_T} \\ & (G,A,\rhd ) .} }  \end{equation}
   
     We first claim that $f=(f_1,f_2)$, if it exists, it is unique.  Passing to the diagram of bottom group, a diagram in the category of groups, and using Lemma~\ref{lem:pushout-Groups} gives that $f_1\colon \W(D) \to G$ is uniquely defined. The module group $B(D)$ of $\B(D)$ is generated, as an abelian group, by elements of the form $g \rhd [K_{a}]$, where $a$ is an arc of $D$ and $g \in \W(D)$. The element $[K_a]\in B(D)$ is the image, under either $p_S$ or $p_T$, of  an element $[K_{b}]^X$, where $b$ is an arc in $\Arcs(D,S)$, in which case $X=S$, or with $b\in \Arcs(D,T)$, in which case $X=T$.  Therefore, the commutativity of the diagram in \eqref{eq:push-pimod} enforces that either \(f_2([K_a])=\alpha_S([K_{b}]^S) \) or \(f_2([K_a])=\alpha_T([K_{b}]^T) \), and so $f_2([K_a])$ is uniquely determined by the commutativity of \eqref{eq:push-pimod}. Hence $f_2(g \rhd [K_a])=f_1(g) \rhd f_2([K_a])$ is then uniquely determined, if it exists.

Let us see that $f\colon \B(D) \to (G,A,\rhd)$ always exists. Let $a$ be an arc of $D$. As in the proof of Lemma \ref{lem:pushout-Groups}, $a \setminus \partial S$ may have several connected components $b_X$ contained in either $\mathring{S}$, in which case we put $X=S$, or $\mathring{T}$, in which case $X=T$. The same argument as in the proof of Lemma~ \ref{lem:pushout-Groups}, which uses only the commutativity of the diagram \eqref{eq:push-pimod}, gives that the value of $\alpha_X([K_{b_X}])$ with $b_X^D=a$ depends on $a$ only.

An abelian group map $f_2'\colon \Z[W(D)]\{\Arcs(D)\} \to A$ can then be defined sending $g\rhd K_a$ to $f_1(g)\rhd \alpha_X([K_{b_X}])$ where $b_X^D=a$. \\
\textbf{Claim} $f'_2 \colon \Z[W(D)]\{\Arcs(D)\} \to A$ descends to an abelian group map $f_2\colon B(D)\to A. $\\
\textbf{Proof of  the claim.} To show this, we see that every relation in \(\B(D)\) arises from a crossing that lies in \(S\), or \(T\), and hence the commutativity of the diagram enforces that this relation is preserved by the map \(f_2'\). More specifically, consider the quotient map \(Q\colon \Z[W(D)]\{\Arcs(D)\} \to B(D)\) in the category of abelian groups. As an abelian group, the kernel of $Q$ is generated by elements of the form \(g \rhd R(a,b,c,d)\), where \(a,b,c,d\in \Arcs(D)\) and \(R(a, b,c,d)\) is  an element of $\Z[\W(D)]\Arcs (D)$ arising from a crossing of \(D\), as explained in \eqref{eq:higherrel}. Furthermore, $g \in \W(D)$. We need to prove that the value of $f'_2$ in each of these generators vanish.
Each crossing of $D$  must be entirely contained in either \(S\) or \(T\). Suppose that a crossing is contained in $S$. Then there exists elements \(a_0, b_0, c_0,d_0\in \Arcs(D,S)\), such that $a_0^D=a$, $b_0^D=b$, $c_0^D=c$ and $d_0^D=d$. If we consider the corresponding element $R_S(a_0,b_0,c_0,d_0)\in B(D,S)$, using now the relations in \eqref{fig:higherrel-loc} then $p_S\big(R_S(a_0,b_0,c_0,d_0)\big)=R(a,b,c,d)$ and $R_S(a_0,b_0,c_0,d_0)=0$. The fact that the diagram in \eqref{eq:push-pimod} commutes then gives that $f'_2(R(a,b,c,d))=0$. Hence $f_2'(g \rhd R(a,b,c,d))=f_1(g)\rhd f'_2(R(a,b,c,d))=0$. 
The same argument can be used if a relation to build $B(D)$ arises from a crossing contained in $T$. $\blacksquare$

 Then $f=(f_1,f_2)$ is a \(\pi\)-module map making the diagram commute. 
\end{proof}

\subsubsection{The maps between fundamental $\pi$-modules induced by weld-equivalences}\label{sec-maps-pi-modules-weld-equiv}
We can now use the same method as in Subsection \ref{sec:mapsWirtinger} to define the maps of $\pi$-modules arising from Reidemeister moves. Let $\mu$ be a Reidemeister move, from $D$ to $D'$, welded link diagrams. Let us build a $\pi$-module map $\Phi_\mu\colon \B(D) \to \B(D')$. Let $S$ be the disk where $\mu$ happens. To define  $\Phi_\mu$ we need to find an isomorphism $f_\mu$  making the diagram below commute, where we decorated the $\iota'_S$ and $\iota'_T$ with the diagram to which they pertain,\begin{equation}\label{eq: push Welded}
\xymatrix@C=35pt
        {\B(D,S) \ar[d]_{f_\mu} & \ar[l]_{\iota'_{(S,D)}} \B(D,\partial S) \ar[r]^{\iota_{(T,D})} \ar[d]^{id} & \B(D,T) \ar[d]^{id} \\
     \B(D',S)  & \ar[l]^{\iota'_{(S,D')}} \B(D',\partial S) \ar[r]_{\iota'_{(T,D')}} & \B(D',T) 
     }.
     \end{equation}
The functoriality of pushouts then gives a canonical  isomorphism of $\pi$-modules $$\amalg_{id}(f_\mu,id)\colon
\B(D) \to \B(D'),$$ which is our $\Phi_\mu\colon \B(D) \to \B(D')$. 

As for  Wirtinger groups, when $S$ arises from a Reidemeister move, $\iota'_{(S,D)}\colon \B(D,\partial S) \to \B(D,S)$  and  $\iota'_{(S,D')}\colon \B(D',\partial S) \to \B(D',S) $ are surjective. Therefore, if a map $f_\mu$  making the diagram commute exists, then it is uniquely defined. The construction of $f_\mu\colon \B(D,S) \to \B(D',S)$ can then be done in a case-by-case analysis, one for each different Reidemeister move. 

We illustrate this below for a certain Reidemeister 2 move, we indicate in the diagram the relations induced by the crossings on the right hand side
\begin{equation}
\centering
    \begin{gathered}
     \begin{tikzpicture}[scale=0.7, line width=1pt, >=stealth]

        \begin{scope}[xshift = -2.5cm, yshift = 0cm]

     \draw[gray, dashed, line width =1](0.5,-0.5) circle (45pt);

   \filldraw [black] (0,1) circle (2pt);
   \filldraw [black] (0,-2) circle (2pt);
   \filldraw [black] (1,1) circle (2pt);
   \filldraw [black] (1,-2) circle (2pt);

  \node at (-0.25,1.25) {\small $a$ };
  \node at (1.25,1.25) {\small $b$ };

  \node at (-0.25,-2.25) {\small $c$ };
  \node at (1.25,-2.25) {\small $d$ };

    \node at (0.5,-3) { $\partial S \cap D = \partial S \cap D' $ };

   \end{scope}

   \begin{scope}[xshift = -8cm]

     \draw[gray, dashed, line width =1](0.5,-0.5) circle (45pt);

      \filldraw [black] (0,1) circle (2pt);
   \filldraw [black] (0,-2) circle (2pt);
   \filldraw [black] (1,1) circle (2pt);
   \filldraw [black] (1,-2) circle (2pt);

       \draw [->](0,1) -- (0,-2) ;
  \draw [->](1,1) -- (1,-2) ;

  \node at (-0.25,0) {\small $s$ };
  \node at (1.25,0) {\small $t$ };

  \node at (-0.25,1.25) {\small $a$ };
  \node at (1.25,1.25) {\small $b$ };

  \node at (-0.25,-2.25) {\small $c$ };
  \node at (1.25,-2.25) {\small $d$ };

   \node at (0.5,-3) {$ S \cap D  $ };

    \end{scope}

\begin{scope}[xshift=3cm]

 \draw[gray, dashed, line width =1](0.5,-0.5) circle (45pt);

  \draw (0,1) -- (1,0) ;

  \draw[white, line width=6pt] (0,0) -- (1,1); 
  \draw (0,0) -- (1,1); 

  \draw (0,0) -- (0,-1);
  \draw (1,0) -- (1,-1);

  \draw [<-](0,-2) -- (1,-1); 
  \draw[white, line width=6pt] (0,-1) -- (1,-2); 
\draw [->](0,-1) -- (1,-2) ;

    \node at (-0.1,0.65) {\small $x$ };
  \node at (1,0.65) {\small $y$ };
  \node at (-0.25,-0.5) {\small $u$ };
  \node at (1.25,-0.5) {\small $v$ };
  \node at (-0.1,-1.6) {\small $z$ };
  \node at (1,-1.6) {\small $w$ };

  \node at (-0.25,1.25) {\small $a$ };
  \node at (1.25,1.25) {\small $b$ };

  \node at (-0.25,-2.25) {\small $c$ };
  \node at (1.25,-2.25) {\small $d$ };

 \filldraw [black] (0,1) circle (2pt);
   \filldraw [black] (0,-2) circle (2pt);
   \filldraw [black] (1,1) circle (2pt);
   \filldraw [black] (1,-2) circle (2pt);

    \node at (0.5,-3) { $ S \cap D'  $ };
  
\end{scope}

    \end{tikzpicture}\end{gathered}
    \label{eq: Detail example for proof of pi-module invariance in text}
\end{equation}
We have, for $\B(D,S)$, that 
\begin{align*}
\W(D,S)&=\big \langle s,t |\emptyset\big \rangle=F(\{s,t\}), \textrm{ the free group on } \{s,t\}\\
 \B(D,S)&=\mathbb{Z} F\big(\W(D,S)\big) \{K_a,K_b\}
 \end{align*}
 So, $\B(D,S)\cong \M(s,K_s) \sqcup \M(t,K_t)$. We have for  $\B(D',S)$ that:
 \begin{align*}
   \W(D',S)&=\left \langle
   \{x,y,u,v,z,w\}| \begin{matrix} u=y,  u=w, v=y^{-1}xy, z = uvu^{-1}\end{matrix}\right  \rangle,\\
   B(D',S)&= \Z \W\big (D',S\big)\{K_x,K_y,K_u,K_v,K_z,K_w\}\Bigg / \begin{matrix} 
   K_x+K_y=K_u+K_v &  K_v=\big([y]^S\big)^{-1}  \rhd K_x\\ 
   K_u+K_v=K_z+K_w &
   K_z=[y]^S  \rhd K_v.
   \end{matrix}
 \end{align*}
It follows that $x=z$, $y=w$, $K_x=K_z$, and $K_y=K_w$. Finally,
\begin{align*}
    W(D,\partial S)&=F(\{a,b,c,d\}),\\
    B(D,\partial S)&=\Z W(D,\partial S)\{K_a,K_b,K_c,K_d\}.
\end{align*}
In this case the maps in \eqref{eq: push Welded} are uniquely specified by
\begin{align*}
\iota'_{(S,D)}\colon \B(D, \partial S)  \to \B(D,S), &\quad  \begin{matrix}a\mapsto s, & b \mapsto t, &c \mapsto s, &d\mapsto   t\\
K_a \mapsto K_s, & K_b \mapsto K_t, & K_c \mapsto K_s, & K_d \mapsto K_t,
\end{matrix}
\end{align*}
\begin{align*}
\iota'_{(S,D')}\colon \B(D', \partial S)  \to \B(D',S), &\quad  \begin{matrix}a\mapsto x, & b \mapsto y, &c \mapsto z, &d\mapsto   w\\
K_a \mapsto K_x, & K_b \mapsto K_y, & K_c \mapsto K_z, & K_d \mapsto K_w
\end{matrix}
\end{align*}
$$f_\mu\colon \B(D,S) \to \B(D',S), \begin{matrix}
s\mapsto x & t \mapsto y\\K_s \mapsto K_x, &K_t \mapsto K_y \end{matrix}.
$$
It is a straightforward computation that all maps are well defined and, crucially, that the diagram \eqref{eq: push Welded} commutes. The previous discussion gives:

\begin{theorem}\label{thm:pi-module-is-invariant}
    Let \(D\), \(D'\) be welded link diagrams. Any weld-equivalence \(r\), transforming \(D\) into \(D'\), gives a \(\pi\)-module isomorphism \(\Phi_r\) from \(\B(D)\) to \(\B(D')\). In particular, the isomorphism class of the fundamental \(\pi\)-module of $D$ is an invariant of welded links. 
\end{theorem}

\subsection{The fundamental $\pi$-module from welded braids}
Whereas up to now we have been considering diagrammatic presentations of welded knots, we can also consider their presentation as welded braids, as explained in \cite{ojm/1183667989}.  To do this, we recall the lifted Artin presentation \cite{damiani2021canonical,bullivant2018representations}.

\subsubsection{Lifted Artin presentation}\label{seq:lift-artin}
A formal definition of the welded braid group, $\WB_n$, on $n$ strands appears in \cite{ojm/1183667989,FENN1997123}. We will consider $\WB_n$ to be defined from the notion of welded braid diagrams, up to the moves already defined between welded knot diagrams, but only considering planar isotopies which have welded braid diagrams at each stage, and the remaining moves must connect only welded braid diagrams. 

This welded braid group is generated by the welded braid diagrams written down below,
\begin{equation*}
\centering
    \begin{tikzpicture}[scale=0.7, line width=1pt, >=stealth]

    \node at (-2,0.5) {\(\sigma_i \colon \)};

\draw [->] (-1,1) -- (-1,0);
\node at (-0.5,0.5) {\(\hdots\)};
\node at (1.5,0.5) {\(\hdots\)};
\draw [->] (2,1) -- (2,0);
     \draw (0,1) -- (0.4,0.6) ;
  \draw [->](0.6,0.4) -- (1,0); 

  \draw[white, line width=4pt] (0,0) -- (1,1); 
  \draw [<-](0,0) -- (1,1); 

  \node at (-1,1.25) {\tiny \(1\)};
    \node at (0,1.25) {\tiny \(i\)};
      \node at (1,1.25) {\tiny \(i+1\)};
        \node at (2,1.25) {\tiny \(n\)};

    \begin{scope}[xshift=7cm]
            \node at (-2,0.5) {\(\sigma_i^{-1} \colon \)};

\draw [->] (-1,1) -- (-1,0);
\node at (-0.5,0.5) {\(\hdots\)};
\node at (1.5,0.5) {\(\hdots\)};
\draw [->] (2,1) -- (2,0);
  \draw [<-](0,0) -- (0.4,0.4);
  \draw (0.6,0.6) -- (1,1);

  \draw[white, line width=4pt] (0,1) -- (1,0);
  \draw[->] (0,1) -- (1,0);

  \node at (-1,1.25) {\tiny \(1\)};
    \node at (0,1.25) {\tiny \(i\)};
      \node at (1,1.25) {\tiny \(i+1\)};
        \node at (2,1.25) {\tiny \(n\)};
    \end{scope}

  \begin{scope}[xshift=14cm]
  \draw [->] (-1,1) -- (-1,0);
\node at (-0.5,0.5) {\(\hdots\)};
\node at (1.5,0.5) {\(\hdots\)};
\draw [->] (2,1) -- (2,0);
  \draw [<-](0,0) -- (1,1);

  \draw[->] (0,1) -- (1,0);
  \draw (0.5,0.5) circle (0.12);

  \node at (-1,1.25) {\tiny \(1\)};
    \node at (0,1.25) {\tiny \(i\)};
      \node at (1,1.25) {\tiny \(i+1\)};
        \node at (2,1.25) {\tiny \(n\)};
            \node at (-2,0.5) {\(\rho_i \colon \)};
\end{scope}

    \end{tikzpicture}
\end{equation*}

Importantly, the welded braid group \(\WB_n\) is canonically isomorphic to the loop braid group \(LB_n\). The images of the generators \(\sigma\) (left), and \(\rho\) (right) in \(LB_2\) as motions of the 2-component unlink are sketched below, and given formally in e.g. \cite{damiani2021canonical,palmer2022burau}.
   \begin{center}
       \begin{tikzpicture}[scale=0.3]
        \node at (0,0) {\includegraphics[width=0.3\textwidth]{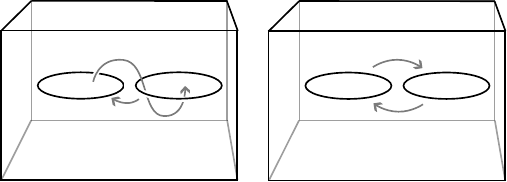}};
    \end{tikzpicture}\end{center}

Welded braids give rise to welded knots by taking its usual closure; see \cite{ojm/1183667989}.

The following result is in \cite{damiani2021canonical} following the ideas of \cite{bullivant2018representations}. Given  a $\pi$-module, $(G,A,\rhd)$,  the group of isomorphisms $(G,A,\rhd) \to (G,A,\rhd)$ is denoted $\Aut_{\mathbf{\pi Mod}}\big( (G,A,\rhd)\big)$. Also,  \(\M_n=\coprod_{i=1}^n \M(x_i,X_i)\), for symbols $x_i,X_i$, $i=1,\dots,n$.

\begin{lemma}[\cite{damiani2021canonical}]\label{def: lifted artin presentation}
    There exists an injection \(\mathbf{A}\colon \WB_n \to \Aut_{\mathbf{\pi Mod}}(\M_n)\), sending the generators of \(\WB_n\) to the following automorphisms:
    \begin{align*}
        \sigma_i \mapsto \begin{cases}
            x_i \mapsto x_{i+1}, \\
            x_{i+1} \mapsto x_{i+1}^{-1} x_i x_{i+1}, \\
            X_i \mapsto X_i + X_{i+1} - x_{i+1}^{-1} \rhd X_i, \\
            X_{i+1} \mapsto x_{i+1}^{-1} \rhd X_i, \\
            x_j \mapsto x_j,\quad \ \ j \notin \{i,i+1\},\\
            X_j \mapsto X_j,\quad j \notin \{i,i+1\},
        \end{cases}\quad
         \rho_i \mapsto \begin{cases}
            x_i \mapsto x_{i+1}, \\
            x_{i+1} \mapsto x_i, \\
            X_i \mapsto X_{i+1}, \\
            X_{i+1} \mapsto X_i, \\
             x_j \mapsto x_j,\quad \ \ j \notin \{i,i+1\},\\
            X_j \mapsto X_j,\quad j \notin \{i,i+1\}.
        \end{cases}
    \end{align*}
\end{lemma}

One can determine the fundamental $\pi$-module of the closure $\hat{\beta}$ of $\beta$ from the lifted Artin representation applied to $\beta$, as we explain now.
 
 Let \(\beta \in \WB_n\) be a welded braid on \(n\) strands, and \(\hat{\beta}\) denote its closure as a welded link.  Consider  a 2-disk \(S\) such that \(\hat{\beta}\subset S\), and where $\beta$ intersects $\partial S$ at the end points of $\beta$, transversally. Again, let \(T\) denote the closure of the complement of \(S\).

 \begin{center}
\begin{tikzpicture}[scale=0.8, line width=1pt, >=stealth, baseline=3]
    \begin{scope}[yshift=-0.25cm]
         \draw [-] (-0.5,1) .. controls +(0,-0.5) and +(0,-0.5) .. (0.5, 1);
     \draw [-] (-1.25,1) .. controls +(0,-1.25) and +(0,-1.25) .. (1.25, 1);
    \end{scope}
    \begin{scope}[yshift=0.25cm]
      \draw [-] (-0.5,1.5) .. controls +(0,0.5) and +(0,0.5) .. (0.5, 1.5);
     \draw [-] (-1.25,1.5) .. controls +(0,1.25) and +(0,1.25) .. (1.25, 1.5);
    \end{scope}
    \draw[-] (-1.35,1) -- (-0.4,1);
        \draw[-] (-1.35,1.5) -- (-0.4,1.5);
            \draw[-] (-1.35,1) -- (-1.35,1.5);
                \draw[-] (-0.4,1) -- (-0.4,1.5);
     \draw[-] (1.25,1.75) -- (1.25,0.75);
     \draw[-] (0.5,1.75) -- (0.5,0.75);
     \draw[-] (-1.25,1.75) -- (-1.25,1.5);
     \draw[-] (-0.5,1.75) -- (-0.5,1.5);
     \draw[-] (-1.25,0.75) -- (-1.25,1);
     \draw[-] (-0.5,0.75) -- (-0.5,1);
     \draw[gray, dashed] (-0.1,1.9) -- (-0.1,0.6);
     \draw[gray, dashed] (-1.65,1.9) -- (-1.65,0.6);
     \draw[gray, dashed] (-1.65,0.6) -- (-0.1,0.6);
     \draw[gray, dashed] (-1.65,1.9) -- (-0.1,1.9);
     \node at (-0.875,1.25) {\small \(\beta\)};
     \node at (-0.875,0.85) {\scriptsize \(\hdots\)};
          \node at (-0.875,1.65) {\scriptsize \(\hdots\)};
                 \node at (0.875,1.25) {\scriptsize \(\hdots\)};
         \node[circle,fill=black!, scale=0.3] at (-0.47,1.9) {};
         \node[circle,fill=black!, scale=0.3] at (-1.24,1.9) {};
                  \node[circle,fill=black!, scale=0.3] at (-0.47,0.6) {};
         \node[circle,fill=black!, scale=0.3] at (-1.24,0.6) {};
      
        \node at (-2,1.25) {\small \(S\)};
         \node at (1.9,2) {\small \(T\)};
   \end{tikzpicture}\end{center}

 We wish to write down explicitly the components of the pushout diagram \eqref{eq:push-pi-mod}, for the case $D=\hat{\beta}$.

\begin{lemma}\label{lem: pimod of a braid}
   We have canonical isomorphisms of $\pi$-modules,
    \begin{align*}
        \B(\hat{\beta},S) \cong \M_n,\qquad \B(\hat{\beta},T) \cong \M_n,\qquad \B(\hat{\beta}, \partial S) \cong \M_{n} \sqcup \M_n.
        \end{align*}
Furthermore, the following diagrams commute,
$$\vcenter{\xymatrix@C=50pt{\M_n\sqcup \M_n \ar[r]^{\big\langle id_{\M_n},\mathbf{A}(\beta)\big \rangle}\ar[d]_{\cong}&  \M_n \ar[d]^{\cong}\\
             \B(\hat{\beta},\partial S)\ar[r]_{P_S} &\B(\hat{\beta},S)   }} \qquad \textrm{ and }\qquad  \vcenter{\xymatrix@C=50pt{\M_n\sqcup \M_n \ar[r]^{\big\langle id_{\M_n}, id_{\M_n}\big \rangle}\ar[d]_{\cong}&  \M_n \ar[d]^{\cong}\\
             \B(\hat{\beta},\partial T)\ar[r]_{P_T} &\B(\hat{\beta},T)   }}  $$
where the top horizontal arrows are defined from the universal property of coproducts.
        
    In particular, we have a pushout diagram:
        \begin{equation}\label{Markov-beta}
         \xymatrix{& \M_n \sqcup \M_n \ar[dl]_{\langle id ,  \mathbf{A}_\beta \rangle } \ar[dr]^{\langle id, id \rangle }  \\ \M_n \ar[r]  & \B(\hat\beta) &  \M_n. \ar[l] }
    \end{equation}
\end{lemma}
\begin{proof}

The isomorphisms \(\B(D_X,T) \cong M_n\), and \( \B(D_X, \partial S ) \cong M_{2n}\) are by definition. The isomorphism \(\B(D_X,S)\), can be checked easily by an inductive argument on the length of the braid. Specifically, fix a presentation of \(\beta\) by a word of length \(k\) (in the standard generators of \(\WB_n\), and denote by \(\beta(r)\) the braid word of length \(r\leq k\) that appears at the start of \(\beta=\beta(k)\). Then, simply by checking relations at crossings, it is clear that if we label the generators of the module group in \(\B(\hat\beta, S)\) at the top of the braid by \(\{X_1,...,X_n\}\), the elements assigned to the strands at height \(r\) are given by \(\mathcal{A}_{\beta(r)}(X_1,...,X_n)\). Moreover, it is clear that no relations are induced between elements of the set \(\{X_1,...,X_n\}\), so this gives a free basis of the module group of \(\B(\hat\beta, S)\). The exact form of the inclusion maps, and the corresponding pushout diagram, then follows immediately from the diagram, and Lemma~\ref{Lem:Push-S-T}. 
 \begin{center}
\begin{tikzpicture}[scale=0.8, line width=1pt, >=stealth, baseline=3]
    \begin{scope}[yshift=-0.25cm]
         \draw [-] (-0.5,1) .. controls +(0,-0.5) and +(0,-0.5) .. (0.5, 1);
     \draw [-] (-1.25,1) .. controls +(0,-1.25) and +(0,-1.25) .. (1.25, 1);
    \end{scope}
    \begin{scope}[yshift=0.25cm]
      \draw [-] (-0.5,1.5) .. controls +(0,0.5) and +(0,0.5) .. (0.5, 1.5);
     \draw [-] (-1.25,1.5) .. controls +(0,1.25) and +(0,1.25) .. (1.25, 1.5);
    \end{scope}
    \draw[-] (-1.35,1) -- (-0.4,1);
        \draw[-] (-1.35,1.5) -- (-0.4,1.5);
            \draw[-] (-1.35,1) -- (-1.35,1.5);
                \draw[-] (-0.4,1) -- (-0.4,1.5);
     \draw[-] (1.25,1.75) -- (1.25,0.75);
     \draw[-] (0.5,1.75) -- (0.5,0.75);
     \draw[-] (-1.25,1.75) -- (-1.25,1.5);
     \draw[-] (-0.5,1.75) -- (-0.5,1.5);
     \draw[-] (-1.25,0.75) -- (-1.25,1);
     \draw[-] (-0.5,0.75) -- (-0.5,1);
     \draw[gray, dashed] (-0.1,1.9) -- (-0.1,0.6);
     \draw[gray, dashed] (-1.65,1.9) -- (-1.65,0.6);
     \draw[gray, dashed] (-1.65,0.6) -- (-0.1,0.6);
     \draw[gray, dashed] (-1.65,1.9) -- (-0.1,1.9);
     \node at (-0.875,1.25) {\small \(\beta\)};
     \node at (-0.875,0.85) {\scriptsize \(\hdots\)};
          \node at (-0.875,1.65) {\scriptsize \(\hdots\)};
                 \node at (0.875,1.25) {\scriptsize \(\hdots\)};
         \node[circle,fill=black!, scale=0.3] at (-0.47,1.9) {};
         \node[circle,fill=black!, scale=0.3] at (-1.24,1.9) {};
                  \node[circle,fill=black!, scale=0.3] at (-0.47,0.6) {};
         \node[circle,fill=black!, scale=0.3] at (-1.24,0.6) {};
      
        \node at (-2,1.25) {\small \(S\)};
         \node at (1.9,2) {\small \(T\)};
                 \node at (-1.4,0.35) {\scriptsize \(B_1\)};
        \node at (-0.6,0.35) {\scriptsize \(B_n\)};
            \node at (-1.5,2.1) {\scriptsize \(A_1\)};
        \node at (-0.75,2.1) {\scriptsize \(A_n\)};

         \node at (7,1.25) {\small \(\begin{cases}
         \iota'_S(A_1,...,A_n)=X_1,...,X_n, \\
         \iota'_S(B_1,...,B_n)=\mathcal{A}_\beta(X_1,X_2,...,X_n), \\
         \iota'_T(A_1,...,A_n) = \iota'_T(B_1,...,B_n).
         \end{cases}\)};
   \end{tikzpicture}\end{center}

Explicitly, the form of the inclusion maps is then read off directly from the diagram. So, \(\iota'_S(A_i)=X_i\) and \(\iota'_S(B_i)=\mathcal{A}_\beta(X_1,\dots,X_n)_i\). On the other side, the generators \(Z_1,\dots,Z_n\) of \(\mathcal{B}(\hat{\beta},T)\) are identified with the corresponding boundary elements along the trivial braid, i.e. \(\iota'_T(A_i)=Z_i\) and \(\iota'_T(B_i)=Z_i\). It immediately follows then \(\B(\hat\beta)\) is given by the described pushout.
\end{proof}

\begin{remark}
    The pushout diagram \eqref{Markov-beta} defines a $\pi$-module $\B(\hat{\beta})$ up to isomorphism. Though this follows from the rest of the paper, it can be explicitly proven that with this definition $\B(\hat{\beta})$ satisfies the Markov moves between welded braid diagrams, as in \cite[Theorem 7.2]{ojm/1183667989}
\end{remark}

\subsection{Group and biquandle counting invariants}
Let $G$ be a finite group.
\begin{define}
The \emph{counting invariant} of welded knots is given by \[I_G(D):=\#\Hom_{\mathbf{Grp}}(W(D),G).\]
Here $D$ is a welded knot diagram, and $\#$ denotes cardinality.
\end{define}

\begin{define}\label{higher counting}
    For a given finite \(\pi\)-module \((G, A,\rhd )\), the \emph{higher counting invariant} for a welded link diagram \(D\) is given by \[I^{(2)}_{(G, A, \rhd)} (D):= \#\Hom_{\boldsymbol{\pi}}\big( \B(D) ,(G, A,\rhd )\big).\]
\end{define}

Note that since $\W(D)$ is finitely generated as a group, and $B(D)$ is finitely generated as a $\Z[\W(D)]$-module, it follows that the higher counting invariant is finite,  therefore well defined. 
Finally, as a consequence of Theorem~\ref{thm:pi-module-is-invariant}, it indeed is an invariant of welded knots.
The fact that $\B(D)$ is presented as a $\pi$-module, by generators and relations allows an expression for  $I^{(2)}_{(G, A, \rhd)} (D)$ in terms of biquandle invariants of welded knots \cite{book, FENN2004157}. The following example is explored in detail in \cite{kauffman2008invariants}.

\begin{example}\label{Example Hopflink2}

Let \(D\) denote the diagram of the classical Hopf link, and \(D'\) the welded Hopf link, as shown earlier, and whose fundamental \(\pi\)-modules are given in Example~\ref{Example Hopflink}. To show that these $\pi$-modules are not isomorphic, choose for example the finite \(\pi\)-module \((\Z_2,\Z_3,\rhd)\) where \(\Z_n\) denotes the cyclic group of order \(n\), and \(\rhd\) denotes the non-trivial action in this case, we see that
\[I^{(2)}_{(\Z_2,\Z_3,\rhd)} (D)= 18 \qquad \textrm{ and } \qquad
I^{(2)}_{(\Z_2,\Z_3,\rhd)} (D')= 24.\]
\end{example}

The fundamental \(\pi\)-module of a welded link is a strictly stronger invariant than the fundamental group, clearly if the fundamental groups of two links are non-isomorphic then it follows that their fundamental \(\pi\)-modules are non-isomorphic, and the above example shows that the converse is not always the case. 

Note however that in the example above, the peripheral systems of the links are able to distinguish them. So although the fundamental \(\pi\)-module sees more than the knot group, it is not clear if there are cases where it sees more than the peripheral system.

Therefore, it is natural to ask whether we can lift the peripheral system to the \(\pi\)-module in a way that incorporates both sets of data.

Recall that if $G$ is a group acting on an abelian group $A$, we have a biquandle, $\Biq(G,A, \rhd)$. \cite{kauffman2008invariants,bullivant2018representations, Vendramin_2024}, whose underlying set is given by $G\times A$, and the respective solution of the set theoretical Yang-Baxter equation is
$$\big( (g,a), (h,b) \big) \mapsto \big ((h,a + b - h^{-1} \rhd a) ,(h^{-1}gh,h^{-1} \rhd a) \big).$$
We hence have an invariant of virtual knots, $I_{\Biq(G,A,\rhd)}$, which to a diagram $D$ associates the number of maps $\Arcs(D) \to G\times A$ such that, at each crossing the following relations are satisfied,  
\begin{equation}\label{eq:Wirtinger-grp}\begin{gathered}
    \begin{tikzpicture}[scale=1, line width=1pt, >=stealth]
\begin{scope}[xshift=0cm]
 
  \draw (0,1) -- (0.4,0.6) ;
  \draw [->](0.6,0.4) -- (1,0); 

  \draw[white, line width=4pt] (0,0) -- (1,1); 
  \draw [<-](0,0) -- (1,1);

  \node at (-0.1,1.2) {\small $(g,a)$};
  \node at (1.1,1.2) {\small $(h,b)$};  
  \node at (-1,-0.2) {\small $(h,a + b - h^{-1} \rhd a)$};
  \node at (1.8,-0.2) {\small $(h^{-1}gh,h^{-1} \rhd a)$};

\end{scope}
\begin{scope}[xshift=5.5cm]
  \draw [<-](0,0) -- (0.4,0.4);
  \draw (0.6,0.6) -- (1,1);

  \draw[white, line width=4pt] (0,1) -- (1,0);
  \draw[->] (0,1) -- (1,0);

 \node at (-0.1,1.2) {\small $(g,a)$};
  \node at (1.1,1.2) {\small $(h,b)$};  
  \node at (-0.6,-0.2) {\small $(ghg^{-1},g \rhd b)$};
  \node at (1.8,-0.2) {\small $(g,a + b - g \rhd b)$}; 
\end{scope}

\begin{scope}[xshift=10cm]

  \draw [<-](0,0) -- (1,1); 
  \draw[->] (0,1) -- (1,0);
 \draw (0.5,0.5) circle (0.15);

  \node at (-0.1,1.2) {\small $(g,a)$};
  \node at (1.1,1.2) {\small $(h,b)$};  
  \node at (-0.1,-0.2) {\small $(h,b)$};
  \node at (1.2,-0.2) {\small $(g,a)$}; 

\end{scope}
\end{tikzpicture}
\end{gathered}
\end{equation}
 
As observed in \cite{kauffman2008invariants,bullivant2018representations}, this particular biquandle virtual knot invariant descends to a welded  knot invariant. This is because the number of colourings is invariant under the forbidden move.

\begin{proposition} Let $(G,A,\rhd)$ be a finite $\pi$-module. If $D$ is a welded knot diagram, then 
$$I_{\Biq(G,A,\rhd)}=  I^{(2)}_{(G, A, \rhd)} (D).$$
\end{proposition}
\begin{proof}
 This follows immediately from the construction of the fundamental $\pi$-module of a welded knot, by generators and relations.
\end{proof}

Henceforth, a quandle is written as a pair $Q=(X,\blacktriangleright)$, where $X$ is a set and  $x\blacktriangleright y$ is self-distributive operation on $X$ (e.g. \cite{ishikawa2020quandlecoloringsvsbiquandle}).  
Recall that if $B=(X,R)$, where $R\colon X \times X \to X\times X$ is a biquandle, then we can build its derived quandle $B'$, with underlying set $X$, and where:
$$b\blacktriangleright a=\lambda_b\big(\rho_{\lambda_a^{-1}(b)}(a)\big), \qquad  \textrm{ for } R(x,y)=\big(\lambda_x(y), \rho_y(x) \big).$$

Given a positive integer $n$, each biquandle $B=(X,R)$ and quandle $(Q, \blacktriangleright)$ give representations, $\rho_B$ and $\rho_Q$ of the braid group, in $n$ strands, on the vector space $\mathbb{C}X^n$ \cite{bullivant2018representations}. These representations extend to the virtual braid group (but not necessarily to the welded braid group), by sending each virtual crossing to the obvious symmetric exchange $X^n \to X^n$. Non-trivially, the \emph{guitar map} \cite[Definition 6.1]{LV_2017}, of Lebed-Vendramin, gives an isomorphism of representations between $\rho_B$ and $\rho_{B'}$, of the braid group.

Note that the guitar map does not give an isomorphism between the corresponding representations of virtual braid group, as it does not intertwine representations at virtual crossings.

\begin{lemma}
The derived quandle of $\Biq(G,A, \rhd)$ is the same as the conjugation quandle of the  group $G \ltimes_\rhd A$.\end{lemma}
\begin{proof}
This can be seen trivially by comparing the two quandle operations.
\end{proof}

\begin{theorem} Suppose that $D$ is a classical link diagram. Let $(G,A,\rhd)$ be a finite $\pi$-module. Then:
$$I^{(2)}_{(G,A,\rhd)}(D)=I_{G\ltimes A}(D).$$
\end{theorem}
\begin{proof}
Pick a braid, $\beta$, whose Markov closure is  weld-equivalent to $D$. Then $I^{(2)}_{G,A,\rhd}(D)=I_{\Biq(G,\rhd)}(D)=Tr_{\rho_B}(\beta)$. Since $\beta$ is a classical braid, (crucially!) then the guitar map gives, 
$$I^{(2)}_{G,A,\rhd}(D)=Tr_{\rho_{B'}}(\beta)=I_{G\ltimes_\rhd A}(D).$$
\end{proof}

Note that the previous result only holds for classical links. We see in Example~\ref{Example Hopflink} that indeed for welded links the above equality does not hold, and the higher counting invariant is stronger than the classical counting invariant.

\subsection{The associated semidirect product of the fundamental $\pi$-module}\label{sec: semidirect product discussion}

We emphasise that the primary object we defined here is the $\pi$-module $\B(D)=(\W(D),B(D),\rhd)$. By construction this $\pi$-module is finitely presented, in the sense that $\W(D)$ is a finitely presented group  and $B(D)$ a finitely presented $\pi$-module. For this reason the counting invariant $I^{(2)}_{(G,A,\rhd)}$ can be finitely computed.

We can also consider the semidirect product, \(W(D) \ltimes B(D)\), considered as a group. This is a different, though closely related, object.  For instance, even if \(\W(D) \ltimes B(D)\) is a finitely generated group, as shown in Lemma~\ref{lem: Grp is fin gen} below,  it is not necessarily a finitely presented group, as we will see in the example below.

\begin{lemma}\label{lem: Grp is fin gen}
    The group \(\W(D) \ltimes B(D)\) is finitely generated. More specifically, the group is generated by the union \[\big \{([a],0)\mid a \in \Arcs(D)\}\cup\{(1,K_a)\mid a \in \Arcs(D)\big\}.\]
\end{lemma}
\begin{proof}
    First we see that any element \((x,X)\in \W(D) \ltimes B(D)\) can be written as \((x,0)(1,X)\). Then it is immediately clear that any element \((x,0)\) can be generated by the set \(\{([a],0)\mid a \in \Arcs(D)\}\). Moreover, it is clear that for any \(X \in B(D)\), \((1,X)\) can be realised by a product of conjugates of elements of the form \((1,K_a)\) by those of the form \((x,0)\). \qedhere
\end{proof}

\begin{example}\label{ex: unknot pi-module}
Let $U$ denote the unknot, then $\W(U)\cong \langle t \rangle$, the infinite cyclic group, written multiplicatively, and $\B(D)\cong \Z[t,t^{-1}]$, the underlying abelian group of the ring of Laurent polynomials with coefficients in $\Z$.  The group $\langle t \rangle$ has an obvious action on $(\Z[t,t^{-1}],+)$ by automorphisms, where \(t^n \rhd p(t) = t^np(t)\).  Hence, the counting invariant is $I^{(2)}_{(G,A,\rhd)}(U)=|G| | A|$.

However, the semidirect product \(\langle t \rangle \ltimes  \Z[t,t^{-1}]\), over the previously defined action, is isomorphic to the wreath product \(\Z \wr \Z\), via the map
\[(t^n, \sum _{i \in \Z} a_i t^i ) \mapsto \big(n, (...,a_{0},a_1,a_2,...)\big),\]
which is known to be a group which is not finitely  presentable \cite{baumslag1961wreath, KROPHOLLER2016422}. 
\end{example}

Let $D$ be a welded knot diagram. Each arc $a \in \Arcs(D)$ gives rise to the element $[a]=[a]^D\in \W(D)$ and $[K_a]=[K_a]^D\in \B(D)$, hence to the element $\big ([a],[K_a]\big) \in \W(D)\ltimes B(D)$.

The following will be used later.
\begin{lemma}\label{lem:rels-semidirect}The relations below hold in $\W(D)\ltimes B(D)$, at each classical crossing, where \(\rhd_{ad}\) here denotes the action by conjugation in the semidirect product, \(y \rhd_{ad} x = y^{-1}xy\).

    \begin{equation*}
 \begin{gathered} 
 \centering
\begin{tikzpicture}[scale=1.3, line width=1pt, >=stealth]

\begin{scope}
\draw (0,1) -- (0.4,0.6) ;
  \draw [->](0.6,0.4) -- (1,0); 
 
  \draw[white, line width=4pt] (0,0) -- (1,1); 
  \draw [<-](0,0) -- (1,1);

  \node at (-0.2,1.2) {\scriptsize \(([x],[K_x])\)}; 
  \node at (1.2,1.2) {\scriptsize \(([y],[K_y])\)};  
 \node at (-0.8,-0.2){\scriptsize\((1, [K_x]) \rhd_{ad}([y],[K_y])\)};
 \node at (1.8,-0.2){\scriptsize\(([y],0)\rhd_{ad}([x],[K_x])\)} ;
 
\end{scope}

\begin{scope}[xshift = 5cm]
 \draw [<-](0,0) -- (0.4,0.4);
  \draw (0.6,0.6) -- (1,1);

  \draw[white, line width=4pt] (0,1) -- (1,0);
  \draw[->] (0,1) -- (1,0);

  \node at (-0.2,1.2) {\scriptsize \(([x],[K_x])\)}; 
  \node at (1.2,1.2) {\scriptsize \(([y],[K_y])\)};  
  \node at (-0.6,-0.2){\scriptsize\(([x], 0)^{-1} \rhd_{ad} ([y],[K_y])\)};
 \node at (2.5,-0.2){\scriptsize\((1,[x] \rhd [K_y])^{-1} \rhd_{ad}([x],[K_x])\)} ;
 
\end{scope}
\end{tikzpicture}
 \end{gathered}
 \label{eq: semirels}
\end{equation*}   
\end{lemma}
Note that the relations above do not suffice to present the semidirect product.

\subsection{The higher peripheral system for welded links}\label{sec: he higher peripheral system for welded knots}

In this subsection we lift the classical peripheral system for the setting of the fundamental $\pi$-module of a welded link.
We will start by using a combinatorial formulation, as in Subsection~\ref{sec:rev-classical-peripheral}. In the following section we then move to address its geometric interpretation in terms of the homotopy type of loop space of the complement of the tube of a welded knot.

Our starting point is Lemma~\ref{lem:rels-semidirect}, which provides a natural lift of the calculation for the classical longitude. Recall that, for any arc \(a\) in a welded link diagram \(D\), as well as the associated element \([a]\) in \(\W(D)\), we now also have an associated basis element in \(B(D)\), which we denote \(K_a\). 
\begin{define}\label{def: higherpartial long}
    Let $D$ be a welded link diagram, and let $a$ and $a'$ be arcs on the same component in \(D\). The \emph{higher partial longitude} \(P_D(a,a')\), is defined as the element in \(W(D)\ltimes B(D)\) obtained by travelling along \(D\) with respect to the direction the knot is oriented, starting at the arc \(a\) and ending at \(a'\), applying the following process. Starting from the identity of the semidirect product, we then left multiply by the following elements as we overpass or underpass each crossing:

    \begin{minipage}{0.565\textwidth}
    Positive crossing (as shown in figure):
    \begin{itemize}[leftmargin=0.3cm]
            \item \((1,[K_{x}])^{-1}\) when an arc labelled $y$ `overpasses' $x$,           
            \item \(([y],0)^{-1}([x],[K_x])\) when an arc $x$ `underpasses' \(y\).
    \end{itemize}
    \end{minipage}%
     \begin{minipage}{0.3\textwidth} 
     \begin{tikzpicture}[scale=1.2, line width=1pt, >=stealth]
\begin{scope}
\draw (0,1) -- (0.4,0.6) ;
  \draw [->](0.6,0.4) -- (1,0); 
 
  \draw[white, line width=4pt] (0,0) -- (1,1); 
  \draw [<-](0,0) -- (1,1);

  \node at (-0.1,1.1) {\small \(x\)}; 
  \node at (1.1,1.1) {\small \(y\)};

  \node at (-0.9,0.6) {\small \(([y],0)^{-1}([x],[K_x])\)};
  \node at (1.45,0.6) {\small \((1,[K_x])^{-1}\)};
  \node[circle,fill=blue!50, scale=0.5] at (0.3,0.7) {};
    \node[circle,fill=red!50, scale=0.5] at (0.7,0.7) {};
\end{scope}
\end{tikzpicture}
 \end{minipage}  
 
 \begin{minipage}{0.61\textwidth}
 Negative crossing (as shown in the figure):
    \begin{itemize}[leftmargin=0.3cm]
            \item \((1,[x]\rhd [K_y])\) when an arc labelled $x$ `overpasses' \(y\),
            \item \(([x],0)([y],[K_y])^{-1}\) when an arc $y$ `underpasses'  \(x\).
        \end{itemize}
\end{minipage}
\begin{minipage}{0.30\textwidth}
\begin{tikzpicture}[scale=1.2, line width=1pt, >=stealth]
\begin{scope}[xshift = 5cm, yshift = -0.2cm]
 \draw [<-](0,0) -- (0.4,0.4);
  \draw (0.6,0.6) -- (1,1);

  \draw[white, line width=4pt] (0,1) -- (1,0);
  \draw[->] (0,1) -- (1,0);

  \node at (-0.1,1.1) {\small \(x\)}; 
  \node at (1.1,1.1) {\small \(y\)};

  \node at (-0.6,0.6) {\small \((1,[x] \rhd [K_y])\)};
  \node at (1.85,0.6) {\small \(([x],0)([y],[K_y])^{-1}\)};
  \node[circle,fill=blue!50, scale=0.5] at (0.3,0.7) {};
    \node[circle,fill=red!50, scale=0.5] at (0.7,0.7) {};
\end{scope}
\end{tikzpicture}
\end{minipage}

 \begin{minipage}{0.65\textwidth}
 \vspace{0.1cm}
  \begin{itemize}[leftmargin=0.3cm]
   \item Left multiply by the identity at welded crossing.
   \end{itemize}
   \end{minipage}
\end{define}
Note here that if we project to the $\W(D)$ component we are recovering the classical partial longitude. We then have immediately the following result, analogous to  Lemma~\ref{partiallongitudes}.

\begin{define}\label{higherperiphdef}
    For a pointed welded link diagram $\big(D,(a_{c})_{c \in \C(D)}\big)$, the \emph{higher peripheral system} of $\big(D,(a_{c})_{c \in \C(D)}\big)$ is given by the triple,
    \[\mathcal{HP}\big(D,(a_{c})_{c \in \C(D)}\big) := \big(\B(D),(m_c,M_c)_{c \in \C(D)},\ (l_c,L_c)_{c \in \C(D)} \big),\]
consisting of the $\pi$-module $\B(D)=(\W(D),B(D),\rhd)$, along with, for each component \(c \in \C(D)\)
    \begin{enumerate}
        \item the element \((m_c,M_c):=([a_c],[K_{a_c}]) \in \W(D) \ltimes B(D)\), which we will call the \emph{higher preferred meridian} for the component \(c\),
        \item the element \((l_c,L_c) := P_D(a_c,a_c)\in\W(D)\ltimes B(D)\), which we call the \emph{higher preferred longitude} for the component \(c\). 
    \end{enumerate}
\end{define}

\begin{lemma}\label{lem: higherpartiallongitudes commute with meridians}
Let $D$ be a welded link diagram, for any arcs \(a,a'\) (on the same component \(c\)) of \(D\), 
\[([a'],[K_{a'}]) = P_D(a,a')([a],[K_{a}])P_D(a,a')^{-1}.\]
In particular, we see that the higher preferred longitude commutes with the preferred meridian, in the semidirect product.
\end{lemma}

\begin{lemma}
    Let \((D,(a_c)_{c\in \C(D)})\) and \((D,(a'_c)_{c\in \C(D)})\) be pointings on a welded link diagram \(D\). The respective higher peripheral systems,
    \begin{align*}
        \mathcal{HP}\big(D,(a_c)_{c\in\C(D)}\big) &= \big(\W(D),B(D),((m_c,M_c),\ (l_c,L_c))_{c\in\C(D)} \big),\\
     \mathcal{HP}\big(D,(a'_c)_{c\in\C(D)}\big) &= \big(\W(D),B(D),((m'_c,M'_c),\ (l'_c,L'_c))_{c\in\C(D)} \big)
      \end{align*}
     satisfy 
     \begin{align*}
         (m'_c,M'_c)=P_D(a_c,a_c')(m_c,M_c)P_D(a_c,a_c')^{-1}\ , \qquad
         (l'_c,L'_c)=P_D(a_c,a_c')(l_c,L_c)P_D(a_c,a_c')^{-1} .
     \end{align*}
    
\end{lemma}
\begin{proof}
    This follows from the previous lemma, along the same lines  of Lemma~\ref{lem: different pointing gives conjugation}.
\end{proof}

It is important to note here that as a consequence of this result, it is unavoidable to work with the semidirect product \(\W(D)\ltimes B(D)\), rather than the fundamental \(\pi\)-module.

Recall now the functor \(\mathcal{F}_{\mathrm{sem}}\colon \boldsymbol{\pi}\mathbf{Mod} \to \mathbf{Grp}\), where for any \(\phi\colon (G,A,\rhd) \to (G',A',\rhd') \),
\begin{align*}
\mathcal{F}_{\mathrm{sem}}(\phi_1,\phi_2)\colon G \ltimes_\rhd  A &\to G' \ltimes_{\rhd'} A' \\ 
 (g,a) &\mapsto (\phi_1(g),\phi_2(a)).
\end{align*}
\begin{theorem}\label{thm: higher periph is invariant}

    Let \((D,(a_c)_{c\in \C(D)})\) and \((D', (b_{c})_{c\in \C(D')})\) be pointed welded link diagrams, inducing higher meridian-longitude pairs \(\big((m_c,M_c),(l_c,L_c)\big)_{c\in \C(D)}\) and \(\big((m'_c,M'_c),(l'_c,L'_c)\big)_{c\in \C(D')}\) respectively. For any, weld-equivalence \(r\) from \(D\) to \(D'\), the induced map of \(\pi\)-modules \(\phi_r: \B(D) \to B(D')\), is such that for each component \(c\in\C(D)\), there exists an element \(w_c \in\W(D') \ltimes \B(D')\) satisfying
    \begin{align*}
        (m'_{f_r(c)},M_{f_r(c)}')&=w_c\mathcal{F}_{\mathrm{sem}}(\phi_r)\big((m_c,M_c)\big)w_c^{-1}\\
        (l_{f_r(c)}',L_{f_r(c)}')&=w_c\mathcal{F}_{\mathrm{sem}}(\phi_r)\big((l_c,L_c)\big)w_c^{-1}
    \end{align*}
\end{theorem}
\begin{proof}
Following the same argument as the proof of Proposition~\ref{classical peripheral equivalence}, it is an immediate consequence of Lemma~\ref{lem: higherpartiallongitudes commute with meridians} that we can always change to an appropriate pointing (more specifically a basing) outside a move diagram, which acts on the peripheral system by conjugating both the meridian and longitude by a certain element. Hence, we need only check that for each welded Reidemeister move \(\mu\), the \(\pi\)-module isomorphisms described in Theorem~\ref{thm:pi-module-is-invariant}, fixes the preferred meridian and longitude when based outside the move diagram (in the same sense as the previous argument laid out in Proposition~\ref{classical peripheral equivalence}). The explicit calculations for each move are included in Appendix~\ref{appendix: calculations}.
\end{proof}

\begin{example}\label{ex: hopf longitudes}

The example of the welded Hopf link, below, is explored further in Example~\ref{Example Hopflink}. Notably, this link has the same fundamental group as the classical Hopf link, but can be distinguished by its fundamental \(\pi\)-module. For the welded Hopf link, with fundamental \(\pi\)-module as calculated in Example~\ref{Example Hopflink}, we see below that the higher longitudes are given by \((b^{-1}a, K_a)\) and \((1,-K_a)\) for the two components. Note that one of these components has trivial classical longitude, but nontrivial higher longitude. 

  \begin{minipage}{0.4\textwidth}
\begin{center}
\begin{tikzpicture}[scale=0.7, line width=1pt, >=stealth]

\draw[<-] (4,1) arc[start angle=90,end angle=450,radius=1cm]; 
\draw[white, line width=10pt] (0+5,1.3) -- (-1+5,0.5);
\draw[->] (5,1) arc[start angle=90,end angle=450,radius=1cm]; 
\draw (4.5,-0.85) circle (0.12);

\node at (3.1,1.4) {\scriptsize $(b,0)^{-1}(a,K_a)$};
\node at (5.6,1.4) {\scriptsize  $(1,K_a)^{-1}$};

  \node[circle,fill=blue!50, scale=0.5] at (4.2,0.975) {};
    \node[circle,fill=red!50, scale=0.5] at (4.8,0.975) {};

\node at (2.2,0) {\scriptsize $(a,K_a)$};
\node at (6.8,0) {\scriptsize  $(b,K_b)$};

\end{tikzpicture}
\end{center}
    \end{minipage}
     \begin{minipage}{0.35\textwidth} 
     \begin{align*}
        \W(D) &\cong \langle [a] , [b]\mid [a] [b] = [b][a]\rangle\\ 
    B(D)&\cong \Z[W(D)]\{[K_a],[K_b]\}/\langle [K_a] =   [b]^{-1} \rhd [K_a]\rangle.
     \end{align*}

 \end{minipage}

\end{example}

\begin{example}\label{ex: Shin Satoh's knot}
Consider the welded link diagram \(D\) shown in the figure below.

\begin{figure}[!h]
    \centering

    \begin{tikzpicture}

\node at (3.5,0) {\small$ \begin{cases}
    ([a],K_a)=([c]^{-1} [h] [c], [c]^{-1} \rhd K_h), \\
([b],K_b)=([g]^{-1}[a][g],[g]^{-1} \rhd K_a), \\
([c],K_c)=([b], K_b + K_e - K_f), \\
([d],K_d)=([c], K_c + K_h - K_a), \\
([e],K_e)=([f][d][f]^{-1}, [f] \rhd K_d), \\
([f],K_f)=([b][e][b]^{-1}, [b] \rhd K_e), \\
([g],K_g)=([f], K_f + K_d - K_e), \\
([h],K_h)=([g], K_g + K_a - K_b). \\

\end{cases} $ };

\begin{scope}[scale=0.5, xshift=-8cm]
\draw[black,line width =1,-stealth] (0.3,0) .. controls +(0,1) and +(-1,0) ..
(1.8,3.1);
\draw[black,line width =1] (0.3,0) .. controls +(0,-1) and +(-1,0) ..
(1.8,-2.6);

\draw[black,line width =1] (1.6,3.1).. controls +(1.5,0.01) and +(0,1) ..
(4,1);

\draw[black,line width =1] (2,1) .. controls +(0,-1) and +(0,1) ..
(3.5,-1.5);

;
\draw[black,line width =1] (2.6,-1.845) .. controls +(0,0) and +(0,-1.5) ..
(5.1,1)
;
\draw[white, line width =1](2.7,-1.85) -- (2.5,-1.886);
\draw[black,line width =1] (5.1,1) .. controls +(0,2) and +(1.7,0) ..
(1.5,3.9)
;

\draw[black,line width =1,] (-0.6,0) .. controls +(0,1.3) and +(-1.3,0) ..
(1.5,3.9);
\draw[black,line width =1] (-0.6,0) .. controls +(0,-1.3) and +(-1.3,0) ..
(1.5,-3.5);

\draw[black , line width =1] (2.201,-0.999) arc (135:278:0.49);

\draw[black,line width =1] (1.5,-3.5) .. controls +(1.7,0) and +(0,-1.7) ..
(4.5,-1.5);
\draw[black,line width =1] (4.5,-1.5) .. controls +(0,1.3) and +(0,-0.7) ..
(3.1,1);

\draw[black,line width =1] (3.1,1) .. controls +(0,0.7) and +(0,0) ..
(5,2);

\draw[white,double=black,line width = 2.5pt,double distance=1pt] (4,1) .. controls +(0,-1) and +(0,0) ..
(2.2,-1);

\draw[black, line width =1](3.47,-1.29) circle (4pt);
\draw[black, line width =1](4.25,-0.62) circle (4pt);
\draw[black, line width =1](3.86,1.68) circle (4pt);
\draw[black, line width =1](4.91,1.97) circle (4pt);

\draw[line width =1, ] (5,2) arc (-90:90:0.55);

\draw[white,double=black,line width = 2.5pt,double distance=1pt] (3.5,-1.5) .. controls +(0,-1) and +(1,0) ..
(1.8,-2.6);
\draw[white,double=black,line width = 2.5pt,double distance=1pt] (5,3.1) .. controls +(-1.5,-0.01) and +(0,1) ..
(2,1);

\node at (1.7,2.7) {\scriptsize	 $a$};
\node at (4.3,1) {\scriptsize	 $b$};
\node at (3.1,0.1) {\scriptsize	 $c$};
\node at (5.4,0.7) {\scriptsize	 $d$};
\node at (-0.3,2.7) {\scriptsize $e$};
\node at (1.6,1.3) {\scriptsize	 $h$};
\node at (3.3,3) {\scriptsize	 $g$};
\node at (5.8,2.7) {\scriptsize	 $f$};
   \end{scope}

\end{tikzpicture}

    \caption{The welded knot diagram obtained by adding a trivial 1-handle to the trefoil}
    \label{fig:1handletrefoil}
\end{figure}

The higher relations obtained from each crossing in the diagram are shown in Figure \ref{fig:1handletrefoil}, and as noted in \cite{satoh2000virtual,kauffman2008invariants}, this diagram has knot group isomorphic to the classical trefoil, i.e. 
\[\W(D)\cong \langle x, y \mid xyx= yxy\rangle. \]

On the other hand, the \(\pi\)-module \(\B(D)\) is not isomorphic to that of the trefoil, which can be verified via counting invariants, for example with the finite \(\pi\)-module \(\big(\GL(2,3), \Z_3^2, \rhd \big)\), where \(\GL(n,p)\) denotes the general linear group of \(n \times n\) matrices over the finite field of size \(p\), \(\Z_p\) the cyclic group of order \(p\), and the action given by matrix multiplication.

We can choose the arc $a$, labelled $(a,A)$ in the diagram, and calculate the higher longitude. We have, (written in shorthand here for simplicity, i.e. \(b\) denotes \([b]\) and \(B\) denotes \(K_b\)):
\begin{align*}
(l,L)_a &= (c,0)^{-1}(h,H)(1,A)^{-1}(1,E)(b,0)(e,E)^{-1}(f,0)(d,D)^{-1}(1,H)^{-1}(1,F)(g,0)^{-1}(a,A) \\
&= (1,\ a^{-1}gdf^{-1}eb^{-1}\rhd (H-A+E)-a^{-1}gdf^{-1}e\rhd E+a^{-1}g\rhd (F-d\rhd D-H)+A).
\end{align*}

It turns out that the \(B(D)\) component is not equal to the zero element, which can be verified again using the finite \(\pi\)-module \(\big(\GL(2,3), \Z_3^2, \rhd \big)\), as there exist homomorphisms from \(\B(D)\) to \(\big(\GL(2,3), \Z_3^2, \rhd \big)\) such that the image of the above expression is non-zero. For example, the following assignment satisfies the crossing relations and sends the higher longitude to a nonzero element:
\begin{align*}    
[a]=[e]=
\begin{pmatrix}
1&0\\
1&1
\end{pmatrix}, \qquad [b]=[c]=[d]=
\begin{pmatrix}
0&2\\
1&2
\end{pmatrix}, 
\qquad [f]=[g]=[h]=
\begin{pmatrix}
2&2\\
1&0
\end{pmatrix}.
\end{align*}

\begin{align*}
     K_a=K_b=K_g=K_h=\begin{pmatrix}0\\0\end{pmatrix}, \quad K_c=K_d =\begin{pmatrix}1\\2\end{pmatrix},\quad 
K_e
=\begin{pmatrix}0\\1\end{pmatrix},\quad K_f
=\begin{pmatrix}2\\2\end{pmatrix}, \quad (l,L)_a = \left(id,\begin{pmatrix}0\\2\end{pmatrix} \right).
\end{align*}   
\end{example}

\begin{open problem}Are there pairs of welded knots with the same peripheral system,  but distinguished by their higher longitude or by their fundamental $\pi$-module?
\end{open problem}

\begin{remark} For the peripheral system of one-component links, the conjugation in the above equality is usually omitted, as it can be realised by a group isomorphism. However, in the case of the higher system, a change of base point gives a conjugation in the semidirect product \(\W(D)\ltimes B(D)\), which cannot always be realised by a $\pi$-module morphism.
\end{remark}

\begin{define}[Higher Partial longitude for framed links]\label{def: Higher Partial longitude for framed links}
    The frame-dependent partial longitude can be calculated as before, now without accounting for framing at each crossing, i.e. multiply by \(([y],0)^{-1}\) instead of \(([y],0)^{-1}([x],K_x)\) when under-passing an arc \(y\) at a positive crossing (in the sense of Definition~\ref{def: higherpartial long}).
\end{define}

It follows from the proof of Theorem~\ref{thm: higher periph is invariant}, that using this definition for the partial longitudes in Definitions~\ref{higherperiphdef} yields an invariant of framed links, as the additional factor is only required in the invariance under R1 moves.

\begin{remark}\label{rem: framing components}
    In our definition of the partial longitude (both higher and classical), we choose to account for framing locally at each crossing, however there is an equivalent way to calculate the longitude, see for example \cite{audoux2024characterization}. Let \(D\) be a welded link diagram, for a component \(c\), let the algebraic crossing number \[u(c) = \#\{\text{positive crossings with \(c\) underpassing}\} - \#\{\text{negative crossings with \(c\) underpassing}\}.\] For the preferred longitude at a meridian \(m\), we can also define the longitude as \(P_D^F(m,m)([m],K_m)^{u(c)}\), where \(P_D^F(m,m)\) denotes the frame dependent partial longitude then. It follows from Lemma~\ref{lem: higherpartiallongitudes commute with meridians} that these calculations are in fact equivalent.
\end{remark}

\section{A Topological Interpretation of Fundamental $\pi$-modules of welded links}\label{sec: toplogical interpretation}

We now formalise the topological interpretation of this paper's constructions. Specifically, most of this section will be dedicated to defining and proving the injectivity of the map sketched in Theorem~\ref{thm:(introduction) injectivity}. 

\subsection{A closer look at the tube map}

\subsubsection{Conventions for $\Tube(D)$}\label{sec:tube-conventions}

For the fine details of our topological interpretation of the fundamental $\pi$-module of a welded link we will need to fix a more concrete description of $\Tube(D)$, which we will now explain.  We will focus on the case where our welded links have only one component (i.e. they are welded knots). The discussion generalises immediately if $D$ has more than one component. 

\begin{remark}
The tube of a welded link is a ribbon knotted surface, but this fact will not be used in the discussion. Restricting to ribbon knotted tori, the tube map is surjective \cite{satoh2000virtual}, meaning that given a ribbon knotted torus \(T\), there exists a welded link diagram \(D\) such that \(T\) is isotopic to \(\Tube(D)\). The tube map is however not injective, in the sense that non-equivalent welded knot diagrams may have ambient isotopic tubes. Explicit examples appear in \cite{winter2009classification,audoux2024characterization}.
\end{remark}

We let $S^1$ be the unit circle in $\mathbb{C}$, where we consider $1\in S^1$ as the base-point. A knot diagram, with a single component, is the image of an immersion $F\colon  S^1 \to \R^2 \times \{z=0\}$. Fix a `small' radius $\epsilon.$ We can then construct a map $\hat{F}_0\colon S^1 \times S^1 \to \R^2\times \R$ where given $\alpha \in S^1$, $\hat{F}_0(\alpha \times S^1)$ is a circle, of radius $\epsilon >0$, centered in $\x:=F(\alpha)\in \R^2 \times \{0\}$, and contained in the two-dimensional plane $H_\x\subset \R^3$ that is orthogonal to the derivative of $F$ at $\alpha$. In order to avoid framing ambiguities, we furthermore impose that $\hat{F}_0(\alpha,1)=F(\alpha)-(0,0,\epsilon)$.

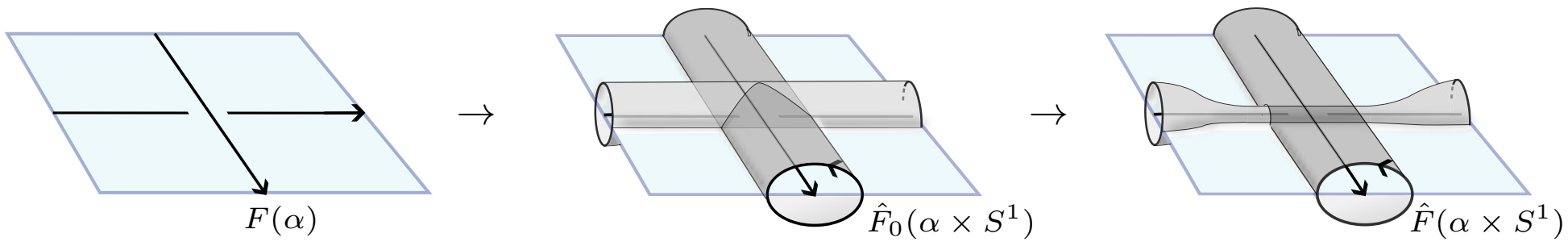
\begin{figure}[H]
    \centering

       \begin{tikzpicture}[scale=1, line width=1pt, >=stealth]

\node at (0,0) {\includegraphics[scale = 1.5]{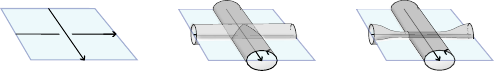}};

\node at (-4,-0.85) {\scriptsize \(F(\alpha)\)};
\node at (1.5,-0.85) {\scriptsize \(\hat{F}_0(\alpha \times S^1)\)};
\node at (5.9,-0.85) {\scriptsize \(\hat{F}(\alpha \times S^1)\)};

\node at (-2.4,0) {\small \(\to\)};
\node at (2.3,0) {\small \(\to\)};
    
\end{tikzpicture}
    \caption{(From left to right) The images of the maps \(F, \hat{F}_0\) and \(\hat{F}\), at a classical crossing. }
    \label{fig: F, F hat zero, F hat}
\end{figure}

We then adjust $\hat{F}_0\colon S^1 \times S^1 \to \R^3$ slightly, and allow the radii of the circles  at each \(\alpha\) to vary, close to the classical crossings. Explicitly, as hinted in the right most image in Figure \ref{fig: F, F hat zero, F hat},   we will let the radii of the circles corresponding to the undercrossing become slightly smaller than the initial $\epsilon$ as we approach a classical crossing, while keeping their centres fixed and keeping each circle inside $H_{F(\alpha)}$. We let $\hat{F}\colon S^1 \times S^1 \to \R^3$ be the resulting map.

Given $\alpha\in S^1$, and with $\x=F(\alpha)$, define the circle below, embedded in $\R^3$, $$L_\x:=\tilde{F}(\alpha \times S^1).$$   We orient $L_\x$ using the right-hand with respect to $\frac{d}{d \alpha} F(\alpha)$, where $\x=F(\alpha)$, as shown in Figure~\ref{fig: orthogonal plane}. 

The map $\hat{F}\colon S^1 \times S^1 \to \R^3$, whose image from now on we denote $\hat{D}$, has `self-intersection' singularities close to the crossings of $D$. These self-intersections can then be   desingularised by making use of another direction, $w$,
according to the crossing (positive, negative or welded) information (We will explain this a bit more later, in Figure~\ref{fig: subspace at classical crossings}). At the end we have an embedding, $\tilde{F}\colon S^1 \times S^1 \to \R^2 \times \{z: z \ \in \R\} \times \{w: w \ \in \R\}$;
of the form:
\begin{align*}
\tilde{F}\colon S^1 \times S^1 &\to \R^4, \qquad
               (t,s) \mapsto \big(\hat{F}(t,s),d(t)\big),
\end{align*}
where $d(t)$ is zero, except when we approach the crossings of $D$. When $d(t)$ is zero, by abuse of language, we say that we are `far away from crossings'. 

The image of $\tilde{F}$  is what we take to be the tube of $D$. The fourth direction $w$ is exactly the direction along which we project to obtain the broken surface diagram for the tube of $D$, whose local form we sketched in \eqref{eq:tubemap}. We will furthermore impose that the absolute value of $d(t)$ is strictly smaller than 1, and hence that $\Tube(D)\subset \R^3 \times (-1,1)$.

Let $D$ be a welded link diagram.
The following simple observation will play a crucial role later.  

\begin{lemma}\label{lem:tube is symmetric}
With our conventions for the tube map, $r\big ( \Tube(D)\big) = \Tube(D)$. 
\end{lemma}
\noindent The proof explains in a bit more detail the desingularisation procedure at crossings we used when defining the tube of a welded knot diagram. (Recall our coordinates in $\R^4$ are $(x,y,z,w)$.)  
\begin{proof}
 We have that $\Tube(D)$ is the image of the map $\tilde{F}\colon S^1 \times S^1 \to \R^3\times \R $, where $\tilde{F}(t,s)=\big(\hat{F}(t,s),d(t)\big)$, and where $\hat{F}(S^1\times S^1)$ is already symmetric with respect to the $z$ direction.
It is clear that $d\colon S^1 \to \R$ exists making $\tilde{F}$ an embedding, as shown in Figure~\ref{fig: subspace at classical crossings}.

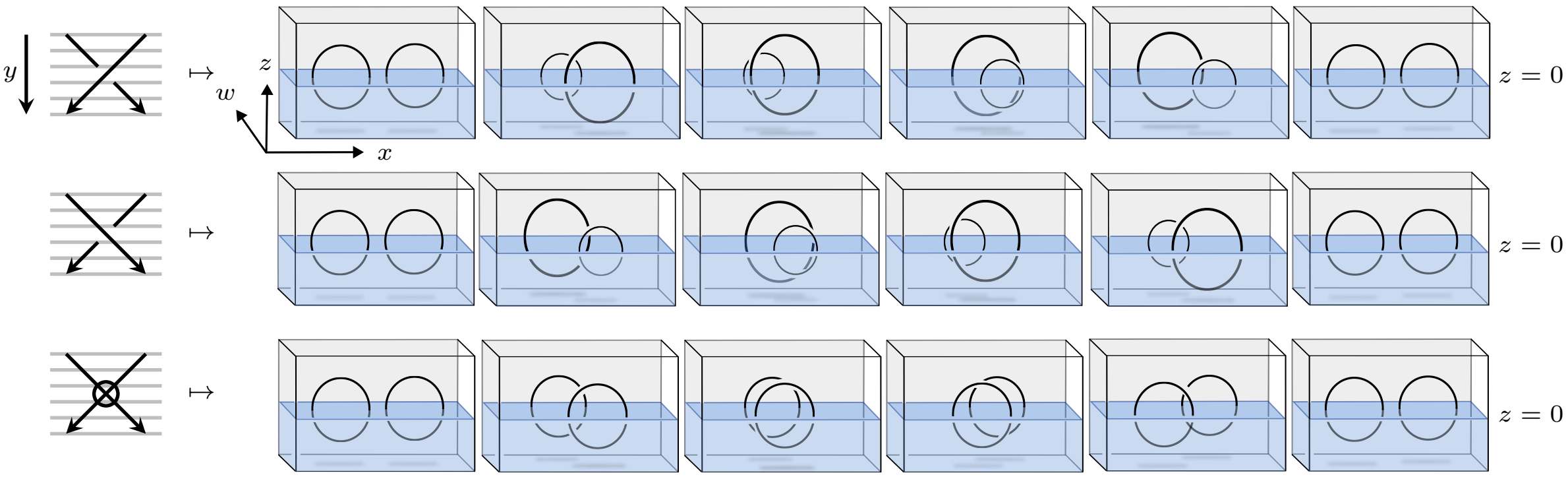
\begin{figure}[H]
    \centering
    \begin{tikzpicture}[scale=1, line width=1pt, >=stealth]

\begin{scope}[scale=0.8, xshift = -10cm, yshift = 0.5cm]
    \draw[lightgray] (-0.2,1) -- (1.2,1);
    \draw[lightgray] (-0.2,0.8) -- (1.2,0.8);
    \draw[lightgray] (-0.2,0.6) -- (1.2,0.6);
    \draw[lightgray] (-0.2,0.4) -- (1.2,0.4);
    \draw[lightgray] (-0.2,0.2) -- (1.2,0.2);
    \draw[lightgray] (-0.2,0) -- (1.2,0);

    \draw (0,1) -- (0.4,0.6) ;
  \draw [->](0.6,0.4) -- (1,0); 

  \draw[->] (-0.5,1) -- (-0.5,0);

  \node at (-0.7,0.5) {\scriptsize \(y\)};

  \node at (1.7,0.5) {\scriptsize \(\mapsto\)};

  \draw [<-](0,0) -- (1,1);

\end{scope}

 \begin{scope}[scale=0.8, xshift = -10cm, yshift = -3.5cm]

     \draw[lightgray] (-0.2,1) -- (1.2,1);
    \draw[lightgray] (-0.2,0.8) -- (1.2,0.8);
    \draw[lightgray] (-0.2,0.6) -- (1.2,0.6);
    \draw[lightgray] (-0.2,0.4) -- (1.2,0.4);
    \draw[lightgray] (-0.2,0.2) -- (1.2,0.2);
    \draw[lightgray] (-0.2,0) -- (1.2,0);

       \draw [<-](0,0) -- (1,1); 
  \draw[->] (0,1) -- (1,0);
 \draw (0.5,0.5) circle (0.15);

   \node at (1.7,0.5) {\scriptsize \(\mapsto\)};

 \end{scope}

 \begin{scope}[scale=0.8, xshift = -10cm, yshift = -1.5cm]
    \draw[lightgray] (-0.2,1) -- (1.2,1);
    \draw[lightgray] (-0.2,0.8) -- (1.2,0.8);
    \draw[lightgray] (-0.2,0.6) -- (1.2,0.6);
    \draw[lightgray] (-0.2,0.4) -- (1.2,0.4);
    \draw[lightgray] (-0.2,0.2) -- (1.2,0.2);
    \draw[lightgray] (-0.2,0) -- (1.2,0);

    \draw (1,1) -- (0.6,0.6) ;
  \draw [->](0.4,0.4) -- (0,0);

  \node at (1.7,0.5) {\scriptsize \(\mapsto\)};

  \draw [->](0,1) -- (1,0);

\end{scope}

        \node at (0,0.7) {\includegraphics[scale=0.8]{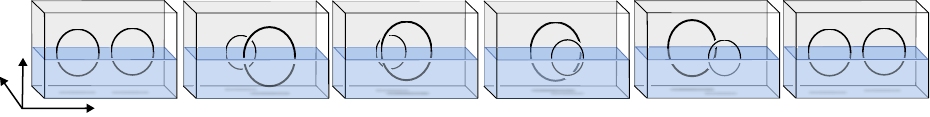}};
        \node at (0.2,-0.85) {\includegraphics[scale=0.8]{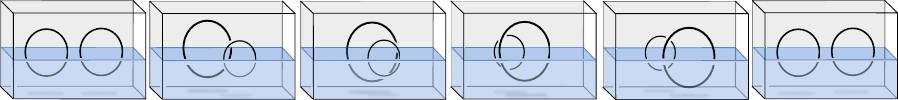}};
         \node at (0,-2.5) {\includegraphics[scale=0.8]{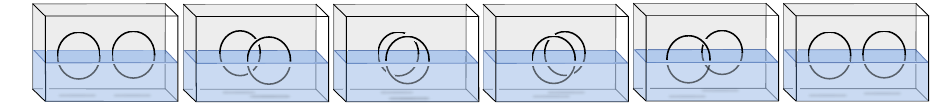}};
        \node at (-4.8,0) {\scriptsize \(x\)};
        \node at (-6,0.9) {\scriptsize \(z\)};
        \node at (-6.4,0.6) {\scriptsize \(w\)};
         \node at (6.7,0.8) {\scriptsize \(z=0\)};
          \node at (6.7,-0.9) {\scriptsize \(z=0\)};        \node at (6.7,-2.6) {\scriptsize \(z=0\)};
         
    \end{tikzpicture}
    \caption{The form of the embedding $\tilde{F}\colon S^1 \times S^1$ close to virtual and classical crossings, showing it is symmetric with respect to the $z=0$ plane. }
    \label{fig: subspace at classical crossings}
\end{figure}
\end{proof}

Let $D$ be a welded link diagram. Later on (section \ref{sec: proof of injectivity}) we will make strong usage of the following:
\begin{define}[Fish tank subspace]\label{def:fish-tank-space}
The subspace of $\R^4 \setminus \Tube(D)$ consisting of those points $(x,y,z,w)$ whose $z$ coordinate satisfies $z\leq 0$ will be called the \emph{fish tank subspace} of $\R^4\setminus \Tube(D)$.    
\end{define}

\subsection{Elements of $\pi_1$ and $\pi_2$ of the complement of $\Tube(D)$}
Fix a welded knot diagram $D$.
We continue to use our conventions $\Tube(D)$ of section \ref{sec:tube-conventions}, and in particular that $\Tube(D)\subset \R^3 \times (-1,1)$.

\begin{notation}\label{not-base-point}
Fix a base-point, $*$ for $\R^4\setminus Tube(D)$, belonging to {$\{(x,y,z,w)\mid  z<-1,w<-1\}$.}  
\end{notation}

Recall \cite{satoh2000virtual} that we have an isomorphism of groups \(\W(D) \cong \pi_1\big(\mathbb{R}^4 \setminus \Tube(D),*\big )\). In the remainder of this section we will prove a related result for the case of fundamental $\pi$-module of $D$. 

Given $\x$, a point in $D$, far away from the crossings, we build  elements $g_\x \in \pi_1\big(\R^4\setminus \Tube(D),*\big)$ and $A_\x \in \pi_2\big(\R^4\setminus \Tube(D),*\big)$, as follows.

First, we can choose a small enough `box' \(B_\x  \times [-1,1] \subset \mathbb{R}^4\), with $D^2 \cong B_\x \subset H_x$, containing all of \(L_\x\), but no other components of \(H_\x \times 
\{w\mid w \in \R\}\cap \Tube(D)\).

\begin{figure}[H]
    \centering

    \begin{tikzpicture}[scale=1, line width=1pt, >=stealth]

\begin{scope}[xshift = -5cm]

\node at (0,0){\includegraphics[scale = 0.4]{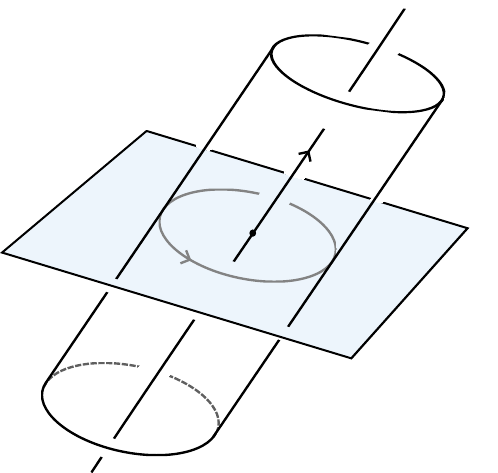}};
\node at (0.2,0) {\small \(\x\)};
\node at (-0.5,-0.25) {\scriptsize \(L_\x\)};
\node at (1.1,0) {\scriptsize \(H_{\x}\)};
\node at (1.2,1.5) {\scriptsize \(D\)};

\end{scope}

\begin{scope}[xshift = -0.2cm]

\node at (0,0){\includegraphics[scale = 0.95]{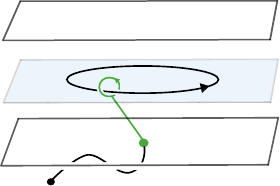}};
\node at (0.7,-0.8) {\small \(({\x},-1)\)};
\node at (-1.2,0) {\scriptsize \(L_{\x}\)};
 \node at (-0.7,-0.8) {\small \(\gamma_{\x}\)};
\node at (-1.62,-1.35) {\scriptsize \(*\)};
\node at (2.4,0.1) {\scriptsize \(B_{\x}\)};
\node at (-0.05,0.2) {\scriptsize \color{ForestGreen}\(g'_{\x}\)};

\end{scope}

\begin{scope}[xshift = 4.5cm]

\node at (0,0){\includegraphics[scale = 0.8]{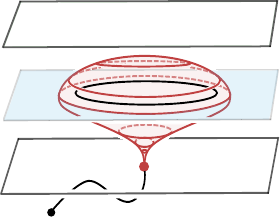}};
\node at (2.5,0.8) {\scriptsize \(H_{\x} \times \{1\}\)};
\node at (2.5,0) {\scriptsize \(H_{\x} \times \{0\}\)};
\node at (2.6,-0.8) {\scriptsize \(H_{\x} \times \{-1\}\)};
 \node at (-0.7,-0.8) {\small \(\gamma_{\x}\)};
\node at (-1.4,-1.35) {\scriptsize \(*\)};
\node at (1.5,0.2) {\small \textcolor{BrickRed}{\(A'_\x\)}};

\end{scope}

\end{tikzpicture}

    \caption{(Left) The plane \(H_\x \subset \mathbb{R}^3 \times \{w=0\}\), at a point \(x\) in the image of the diagram \(D\). (Right) The local subspace \(H_\x \times \{w \mid w \in[-1,1]\}\), along with the canonical generators of \(\pi_1\) and \(\pi_2\) of this subspace.}
  
    \label{fig: orthogonal plane}
\end{figure}
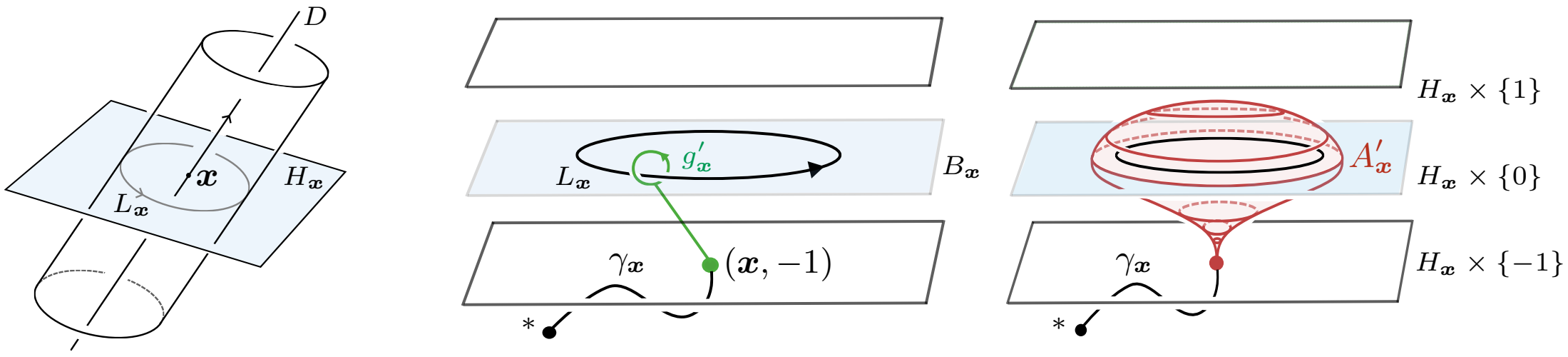

Specifically, referring to  Figure~\ref{fig: orthogonal plane}, consider the intersection $\big (H_\x\times \{w=0\} \big)\cap \Tube(D)$. This may have several components, and one of them is certainly $L_\x\times \{w=0\}$.
We can then define the elements
\begin{align*}
    g'_\x&\in \pi_1\big(H_\x\times [-1,1]\setminus \Tube(D),(\x,-1)\big)\\ A'_\x &\in \pi_2\big(H_\x\times [-1,1]\setminus \Tube(D),(\x,-1)\big).\end{align*} 
as, for $g'_\x$, the (unique up to homotopy) path that travels from $(\x,-1)$ to itself, with linking number \(+1\) with \(L_\x\times \{0\}\),  and let $A'_\x$ parametrise a `balloon' with $L_\x\times \{0\}$ in its interior. For details on the constructions of these homotopy classes see \cite{bullivant2018representations,damiani2021canonical}. Finally, we consider a path $\gamma_x$ from $(\x,-1)$ to $*$, whose $w$-coordinate is always $\leq -1$. The elements:
    \begin{align*}
    g_\x\in \pi_1\big(\R^4\setminus \Tube(D),*\big),\qquad  A_\x \in \pi_2\big(\R^4 \setminus \Tube(D),*\big)\end{align*} are obtained by including $H_\x \times [-1,1]$ in $\R^4$ and concatenating with $\gamma_\x$. It is easy to see that each arc $a$ of   $ D$ (i.e any component of $D\setminus \{\textrm{crossings of } D\}$) likewise gives rise to elements $g_a \in \pi_1\big(\R^4\setminus \Tube(D),*)\big)$ and $A_a\in \pi_2\big(\R^4\setminus \Tube(D),*\big)$ by considering $g_\x$ and $A_\x$ for an arbitrary point $\x$ on the arc $a$.

\begin{lemma}\label{mapintopimodule} Let $D$ be a welded knot diagram. 
    There exists a homomorphism of  \(\pi\)-modules, 
    $$ \Psi^D\colon \B(D) \to \pi_{(1,2)}\big(\mathbb{R}^4 \setminus \Tube(D),*\big),$$
whose components are denoted $\psi^D_1\colon \W(D) \to \pi_1\big(\mathbb{R}^4 \setminus \Tube(D),*\big)$ and  $\psi^D_2\colon B(D) \to \pi_2\big(\mathbb{R}^4 \setminus \Tube(D),*\big)$.
    It is such that,
    on generators, given an arc $a$, we send $[a]\in \W(D)$ to $g_a\in \pi_1\big(\R^4\setminus \Tube(D),*\big)$ and we send $[K_a]\in B(D)$ to $A_a\in \pi_2(\mathbb{R}^4 \setminus \Tube(D),*)$.
\end{lemma}
\begin{proof}  We only need to check that the relations of $\B(D)$ are satisfied by $g_a$ and $A_a$. This is well known in the case of $\pi_1$ \cite{satoh2000virtual}: we start from the free group on the arcs of $D$, and consider the homomorphism sending a free generator $|a|$ to $g_a$. Looking at the diagram in Figure~\ref{fig: Action of a classical crossing on the topological pi mod}, the elements satisfy the Wirtinger relations. This defines the group morphism $\psi_1\colon \W(D) \to \pi_1\big((\R^4 \setminus \Tube(D),*\big) $.

\begin{figure}
    \centering

\begin{tikzpicture}

\node at (0,0) {\includegraphics[scale = 0.5]{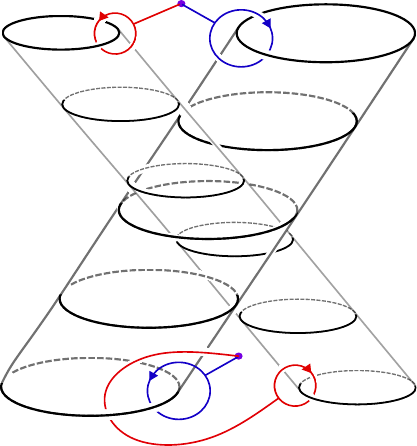}};

\node at (6,0) {\includegraphics[scale = 0.5]{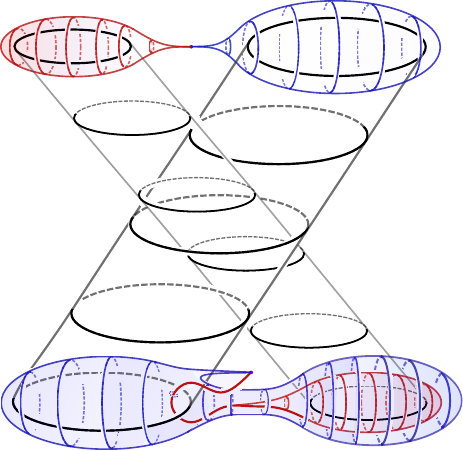}};
    
\end{tikzpicture}
    
    \caption{Action of a classical crossing on the elements \(g_a\) and \(A_a\).}
    \label{fig: Action of a classical crossing on the topological pi mod}
\end{figure}

At the level of module groups, consider the underlying abelian group, of the free module $\Z[\W(D)]\{\Arcs(D)\}$ over the ring $\Z[\W(D)]$. There is an abelian group map $\psi_2'\colon\Z[\W(D)]\{\Arcs(D)\} \to \pi_2(\R^4 \setminus \Tube(D),*)$ sending $g \rhd K_a$ to $\psi^D_1(g)\rhd A_a$, using the canonical action of $\pi_1$ on $\pi_2$.

Now the relations in \eqref{fig: topological - higherrel} are satisfied at each crossing, in the sense that the relations below, interpreted now in $\pi_{(1,2)}\big(\R^4 \setminus \Tube(D),*\big)$ hold at each crossing, as  motivated by Figure \ref{fig: Action of a classical crossing on the topological pi mod}, and follows from  the discussion in \cite[Section 4.5.1]{bullivant2018representations} \cite[Section 4.2.]{damiani2021canonical}). 
\begin{equation}\label{fig: topological - higherrel}
\begin{gathered}
\begin{tikzpicture}[scale=1, line width=1pt, >=stealth]
\begin{scope}[xshift=0cm]
 
  \draw (0,1) -- (0.4,0.6) ;
  \draw [->](0.6,0.4) -- (1,0); 

  \draw[white, line width=4pt] (0,0) -- (1,1); 
  \draw [<-](0,0) -- (1,1);

  \node at (-0.25,1) {\small $x$};
  \node at (1.25,1) {\small $y$};  
  \node at (-0.25,0) {\small $w$};
  \node at (1.25,0) {\small $z$}; 

  \node at (0.7,-0.75) {\small $A_w=A_x + A_y - g_y^{-1} \rhd A_x$,};
   \node at (-0.12,-1.25) {\small$A_z=g_y^{-1}\rhd A_x $ };
\end{scope}

\begin{scope}[xshift=5cm]

  \draw [<-](0,0) -- (0.4,0.4);
  \draw (0.6,0.6) -- (1,1);

  \draw[white, line width=4pt] (0,1) -- (1,0);
  \draw[->] (0,1) -- (1,0);

\node at (-0.25,1) {\small $x$};
  \node at (1.25,1) {\small $y$};  
  \node at (-0.25,0) {\small $w$};
  \node at (1.25,0) {\small $z$}; 
   \node at (-0.02,-0.75) {\small $ A_w=g_x\rhd A_y,
   $ };
     \node at (0.8,-1.25) {\small $
  A_z=A_x + A_y - g_x \rhd A_y
   $ };

\end{scope}

\begin{scope}[xshift=10cm]

  \draw [<-](0,0) -- (1,1); 
  \draw[->] (0,1) -- (1,0);
 \draw (0.5,0.5) circle (0.15);

\node at (-0.25,1) {\small $x$};
  \node at (1.25,1) {\small $y$};  
  \node at (-0.25,0) {\small $w$};
  \node at (1.25,0) {\small $z$}; 

   \node at (0.5,-0.75) {\small $ A_w=A_y,
   $ };
   \node at (0.5,-1.25) {\small $
  A_z=A_x.
   $ };

\end{scope}
\end{tikzpicture}
\end{gathered}   
\end{equation}

This then gives that $\psi_2'$ descends to an abelian group map $\psi^D_2\colon B(D) \to \pi_2( \mathbb{R}^4 \setminus \Tube(D),*)$. This gives our $\pi$-module map $(\psi_1,\psi_2)\colon \B(D) \to \pi_{(1,2)}( \mathbb{R}^4 \setminus \Tube(D),*)$. \qedhere

    That $\psi_1^D\colon \W(D) \to \pi_1(\R^4 \setminus \Tube(D)\big)$ is an isomorphism follows from an easy application of the van Kampen theorem, whose details can be checked for instance in \cite{satoh2000virtual,ojm/1353055032}.
\end{proof}

\begin{theorem} \label{thm:main-top-int} Let $D$ be a welded link diagram. The homomorphism of \(\pi\)-modules, $$ \Psi^D\colon \B(D) \to \pi_{(1,2)}\big(\mathbb{R}^4 \setminus \Tube(D),*\big),$$ 
is an isomorphism at the level of bottom groups, i.e. $\psi^D_1\colon \W(D) \to \pi_1\big(\mathbb{R}^4 \setminus \Tube(D),*\big)$ is an isomorphism, and an injection at the level of module groups, i.e. $\psi^D_2\colon B(D) \to \pi_2\big(\mathbb{R}^4 \setminus \Tube(D),*\big)$ is injective.
\end{theorem}
\begin{proof}
At the level of bottom groups this is a result of Shin Satoh \cite{satoh2000virtual}, following \cite{ojm/1353055032}. The proof of injectivity, for the module groups, is done in the following Appendix~\ref{sec: proof of injectivity}, using (Brown-Higgins) higher van Kampen theorem for crossed modules, \cite{Brown1999,BHS}.
\end{proof}

\subsubsection{Compatibility with Welded Reidemeister moves}
Let  $\mu\colon D \to D'$ be a welded Reidemeister move between $D$ and $D'$. In section \ref{sec-maps-pi-modules-weld-equiv} we proved that $\mu$ gives rise to an isomorphism $\Phi_{(\mu)}\colon \B(D) \to \B(D')$ of $\pi$-modules. On the other hand
$\mu\colon D \to D'$  induces a diffeomorphism $f'_\mu\colon \R^4 \to \R^4$  sending $\Tube(D)$ to $\Tube(D')$, which we can suppose is the identity outside $\R^3\times [-1,1]$, and in particular does not move our base-point $*$. 

Let \( f_\mu\colon (\mathbb{R}^4\setminus \Tube(D) ,*) \to (\mathbb{R}^4\setminus \Tube(D'),*)\) be the pointed map obtained from the restriction of $f'_\mu\colon \R^4 \to \R^4$ to the complement of $\Tube(D)$. It is easy to see that the induced map on $\pi$-modules, \[( f_\mu)_*\colon \pi_{(1,2)} (\mathbb{R}^4\setminus \Tube(D), *) \to \pi_{(1,2)} (\mathbb{R}^4\setminus \Tube(D'),*),\] depends only on the Reidemeister move $\mu\colon D \to D'$.

\begin{lemma}\label{lem:invariance-of topological-pi-module}
The following diagram commutes
\[\begin{tikzcd}[column sep=large]
	{\B(D)} & {\B(D')} \\
	{\pi_{(1,2)}\big(\R^4\setminus \Tube(D), *\big)} & {\pi_{(1,2)}\big(\R^4\setminus \Tube(D'), *\big).}
	\arrow["{\Phi_\mu}", from=1-1, to=1-2]
	\arrow["{\Psi^D}"', from=1-1, to=2-1]
	\arrow["{\Psi^{D'}}", from=1-2, to=2-2]
	\arrow[swap,"{(f_\mu)*}", from=2-1, to=2-2]
\end{tikzcd}\]
 
\end{lemma}
\begin{proof}
     Let \(S \subset \R^2\) be a 2-disk associated to a Reidemeister move \(\mu\), outside of which the move acts trivially, as seen previously.  As seen in the proof of Theorem~\ref{thm:pi-module-is-invariant}, \(\B(D)\) is generated (both the group and module) by elements in \(\B(D,\mathbb{R}^2\setminus S)\), on which \(\Phi_\mu\) acts as identity. Moreover, since the diffeomorphism \(f_\mu\) acts as identity on the space \((\mathbb{R}^2 \setminus S) \times \mathbb{R} \times [-1,1] \), for generators associated to arcs outside of the disk \(S\), the diagram trivially commutes.
\end{proof}

\begin{remark}
    Although we will not explore the connection to motions of ribbon knotted tori here, it is clear, from the previous results, that the balloon submodule (and therefore the fundamental \(\pi\)-module of the associated welded link diagram), provides a representation of a certain subgroup of motions of ribbon knotted tori, i.e. those that can be seen as arising from weld-equivalences. In fact, it is easy to construct sequences of welded Reidemeister moves, and hence motions of knotted tori, that are distinguished by this representation, but not by the representation induced by the Wirtinger group. 
\end{remark}

\subsection{Higher peripheral structure and free loop spaces}

Let $D$ be a welded link diagram.
Theorem~\ref{thm:main-top-int} shows that $\B(D)$ naturally injects into $\pi_{(1,2)}\big (\R^4 \setminus \Tube(D),*\big)$, thus providing a topological interpretation of the \(\pi\)-module \(\B(D)\).
We now propose to show how our higher version of the peripheral system can similarly be explained using elementary algebraic topology invariants.

For simplicity, we will consider only welded links \(D\) with a single component in this section, i.e. welded knots. However, these results immediately extend to the case of welded links by considering the following constructions for each component.

We first need an interpretation of the semidirect product \(\W(D) \ltimes B(D)\).
\subsubsection{Preliminaries on loop spaces}
For any space \(X\), we denote by \(\L(X)\) the free loop space of \(X\), i.e. the space \(\Top(S^1,X)\) of continuous maps \(S^1 \to X\), equipped with the compact-open topology.

Suppose that  \(X\) is path connected. Let \(x\) be any point in \(X\), and let \(c_x \in \L(X)\) denote the constant map to the point \(x\). The following result is folklore \cite{FLP-Math-Stack-exchange} and follows from the fibration \(\Omega_x X \hookrightarrow \L(X) \to X\), where \(\Omega_x X\) denotes the based loop space of \(X\) at \(x\), whose fundamental group \(\pi_1(\Omega_x X,c_x)\) is canonically isomorphic to \(\pi_2(X,x)\).

\begin{lemma}\label{lem: loop space semidirect prod iso}
There is an isomorphism 
\begin{align*}
   \Theta\colon \pi_1(X,x) \ltimes \pi_2(X,x) &\to \pi_1(\L(X),c_x) \\
   \big[(f,F)\big] &\mapsto \Bigg[(t,s) \mapsto \begin{cases}
 f(2t),\ t\in [0,1/2] \\
 F(2t-1, s),\ t\in[1/2,1]  
 \end{cases}\Bigg]
\end{align*}
\end{lemma}
The figure below should clarify the intuition behind this group isomorphism,
\begin{center}
    \begin{tikzpicture}
    \node at (-3.2,0) {\(\Bigg ( \)};
    \node at (-0.1,0) {\(\Bigg ) \)};
    \node at (0,0) {\includegraphics{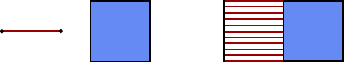}};
        \node at (-1.6,0) {\( , \)};
    \node at (0.3,0) {\(\mapsto\)};
     \node at (8,0) {\includegraphics[scale = 0.8]{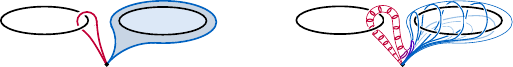}};
    \node at (8,0) {\(\mapsto\)};
    \node at (5.35,0) {};
\end{tikzpicture}
\end{center}

Let the unit circle $S^1\subset \mathbb{C}$ be based at $1$. 
 Suppose we are given a continuous map $F\colon S^1 \times S^1 \to X$. This then can be `curried' to a continuous map  $F'\colon S^1 \to \Top(S^1,X)$, where $F(s,t)=F'(s)(t)$. By looking at the map induced on fundamental groups, and at the positive generator of $\pi_1(S^1,1)\cong \mathbb{Z}$, this gives rise to an element in $\pi_1\big(\mathbf{Top}(S^1,X),F'(1)\big)$.

\begin{example}\label{ex: loop for single circle complement}
Let $X$ be the complement of an unknotted loop in the interior of $D^3$, based at some arbitrary point of $\partial D^3$. As already discussed in Example~\ref{ex: unknot pi-module}, in this case $\pi_{(1,2)}(X,*)\cong \big ( \langle t\rangle , \Z[t,t^{-1}] )\big)$, where $\langle t\rangle$ is the multiplicative infinite cyclic group. We illustrate below, from left to right, the images under $\Theta$ of the elements \((t,0)\), \((1,1)\), and \((t,1)\) as elements of the loop space \(\pi_1(\L(X),c_*) \cong \langle t \rangle \ltimes \Z[t,t^{-1}]\).

\begin{center}
    \begin{tikzpicture}
    \node at (0,0) {\includegraphics{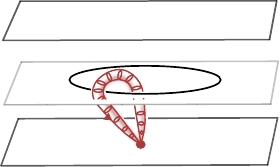}};
    \node at (5,0) {\includegraphics{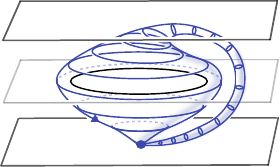}};
    \node at (10,0) {\includegraphics{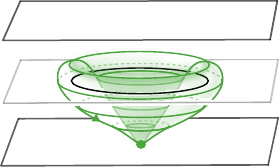}};
   
\end{tikzpicture}
\end{center}

\end{example}

\begin{lemma}Let $D$ be a welded knot diagram.
   There exists an injective group homomorphism 
   \[\Psi^D\colon\W(D) \ltimes B(D) \to \pi_1\big(\L\big(\R^4 \setminus \Tube(D)\big),c_*\big).\]
\end{lemma}
\begin{proof}This follows immediately from Theorem~\ref{thm:main-top-int}, along with Lemma~\ref{lem: loop space semidirect prod iso}.\end{proof}

\subsubsection{A regular neighbourhood of $\Tube(D)$}
Following \cite{winter2009classification}, we first parametrize a regular neighbourhood, $N^D\subset \R^4$ of $\Tube(D)$. Recall that we suppose that $D$ has a single component. Take $D$ to be the image of an immersion $F_D\colon S^1 \to \R^2 \times \{0\}$, and then we build from \(F_D\colon S^1 \to \R^2\times \{0\}\) an embedding $\tilde{F}_D\colon S^1 \times S^1 \to \R^3\times (-1,1)$. Given a pointing \(a \in \Arcs(D)\), we will from now on consider the pointed knot diagram, \(F_D \colon (S^1,1) \to (\mathbb{R}^2, \hat{a})\), where \(\hat{a}\) is some point on the arc \(a\). (This means that $F_D\colon S^1 \to \R^2$ is an immersion, with $F_D(S^1)=D$ and $F_D(1)=\hat{a}$.) Let $D^2$ be the unit disk in $\mathbb{C}$. We then further extend the map $\tilde{F}_D\colon S^1 \times S^1 \to \R^3\times (-1,1)$ to a map $\mathcal{F}_D\colon S^1 \times S^1 \times D^2\to \R^3 \times (-1,1)$ where:
\begin{itemize}
    \item $\mathcal{F}_D(\alpha,s,0)=\tilde{F}_D(\alpha,s)$, for $\alpha, s \in S^1$.
\item Let $\alpha\in S^1$. Let $\x=F_D(\alpha)$. We assume that for $s\in S^1$ and $v \in D^2$, that  $${\mathcal{F}}_D(\alpha,s,v)\in H_{\x}\times (-1,1),$$
(recall  that \(H_{\x)}\subset \R^3\) is the plane orthogonal to  the derivative of \(F\) at \(\alpha\)).
Furthermore we impose that $(s,v)\mapsto \mathcal{F}_D(\alpha,s,v)$ parametrises a regular neighbourhood  of $\tilde{F}_D(\alpha,S^1)$, inside $H_{\x} \times (-1,1)$, with zero framing, and positive orientation, as depicted in the middle figure below.
\item The embedding \(\alpha \mapsto \mathcal{F}_D(\alpha,1,x)\), where \(x\in \partial D^2\), has linking number \(0\) with the surface \(\Tube(D)\) and follows the orientation of the diagram \(D\); for an explanation, see \cite[Section 4.1]{winter2009classification}. (The former condition is the 4-dimensional analogue of the condition that the linking number of the preferred longitude with a knot is zero.)
\end{itemize}
\begin{center}
     \begin{tikzpicture}[scale=1, line width=1pt, >=stealth]

\begin{scope}[xshift = -5cm]

\node at (0,0){\includegraphics[scale = 0.35]{Images/orthogonal_plane_to_knot_diagram.pdf}};
\node at (0.2,0) {\small \(x\)};
\node at (0.9,0) {\scriptsize \(H_{\x}\)};
\node at (1.2,1.5) {\scriptsize \(F_D(S^1)\)};

\node at (5,0){\includegraphics[scale = 1.25]{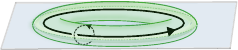}};
\node at (8.2,0) {\small \(H_{\x} \times \{0\}\)};
\node at (5,0.8) {\small \( \mathcal{F}_D(\alpha\times S^1 \times D^2) \)};

\node at (10,0){\includegraphics[scale = 0.5]{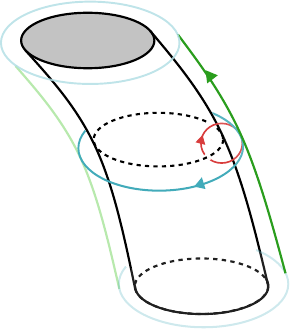}};
\node at (10.2,0.2){\scriptsize \textcolor{red}{$m$}};
    \node at (10.8,0.7){\scriptsize \color{ForestGreen}{$l$}};
    \node at (10.5,-0.4){\scriptsize \color{SkyBlue}{$\gamma$}};

\end{scope}
\end{tikzpicture}

\end{center}
The isotopy type of the embedding $\mathcal{F}_D\colon S^1 \times S^1 \times D^2\to \R^3 \times (-1,1)$ depends only on the pointed diagram $(D,a)\subset \R^2\times \{0\}$, which we recall is oriented. We let $N^D$ be the image of $\mathcal{F}_D$. This $N^D$ is our chosen regular neighbourhood of $\Tube(D)$.

\begin{remark}
Since the mapping class group of \(S^1 \times S^1 \times S^1\) is $\GL(3,\Z)$, given a submanifold $T$ of $\R^4$ diffeomorphic to the three-torus, any parametrisation
\(F\colon S^1 \times S^1 \times S^1 \to T \) of $T$ is specified, up to isotopy, by the three restrictions $l$, $\gamma$ and $m$ of $F$ to $S^1\times \{1\} \times \{1\}$, $\{1\} \times S^1\times \{1\} $, and $ \{1\} \times \{1\} \times S^1$.\end{remark}

Let $\mathcal{F}'_D\colon S^1 \times S^1 \times S^1 \to \R^3 \times (-1,1)$ be the restriction of $\mathcal{F}_D$ to the boundary of $S^1 \times S^1 \times D^2$. Choose positively oriented generators, $s_m$ of $\pi_1(\{1\} \times \{1\} \times S^1)$, $s_\gamma$ of $\pi_1(\{1\}\times S^1 \times \{1\})$ and $s_l$ of $\pi_1(S^1\times \{1\} \times \{1\})$. Note, as seen in the rightmost diagram above, the third generator \(s_\gamma\) is always mapped to the identity element of $\pi_1(\R^4 \setminus \Tube(D),*)$ by \((\mathcal{F}'_D)_*\).

\begin{proposition}[\cite{winter2009classification}]
    For a welded knot diagram \(D\), let \((\W(D),m,l)\) denote its peripheral system. The isomorphism \(\psi_1^D\colon \W(D) \to \pi_1(\mathbb{R}^4\setminus \Tube(D),*)\), of groups, is such that,
   $$ \psi_1^D(m)=(\mathcal{F}_D')_*(s_m)\qquad  \textrm{ and } \qquad \psi_1^D(l)= (\mathcal{F}_D')_*(s_l),$$
   where $( - )_{*}$ denotes induced map on fundamental groups.
\end{proposition}

 The result above lifts the classical topological interpretation of the peripheral system to welded knots. However, we may be able to retain more homotopical information derived from the parametrisation of the regular neighbourhood \(N^D\) of $\Tube(D)$ if we do not discard the trivial loop \((\mathcal{F}_D')_*(s_\gamma)\). 

\begin{define}
    Consider the map  \(\mathcal{F}_D^\gamma \colon S^1 \times S^1 \to \L\big (\R^4 \setminus \Tube(D) \big)  \) constructed by currying the embedding $\mathcal{F}'_D\colon S^1 \times S^1 \times S^1 \to \R^3 \times (-1,1)$ over the contractible loop \(\gamma\), i.e. 
    \begin{align*}
    \mathcal{F}_D^\gamma \colon S^1 \times S^1 &\to \L\big(\mathbb{R}^4\setminus \Tube(D)\big) \\
    (s,t) &\mapsto \big( r \mapsto \mathcal{F}_D' (s, r,t)\big).
    \end{align*}
    We then define the elements \(\Mh_\gamma\) and \(\Lh_\gamma\), of the fundamental group of the free loop space, respectively, as the images of the positive generators of \(\pi_1(\{1\} \times S^1)\) and  \(\pi_1(S^1\times \{1\})\), under the induced map, 
    \begin{align*}
    (\mathcal{F}_D^\gamma)_* \colon \pi_1(S^1 \times S^1) &\to \pi_1\big(\L(\mathbb{R}^4\setminus \Tube(D)), \gamma \big)    \end{align*}
Here $\gamma=\mathcal{F}^\gamma_D(1,1)$, so $\gamma\colon S^1 \to \R^4 \setminus \Tube(D)$ is the loop $r \mapsto \mathcal{F}_D' (1,r,1) $.
\end{define}

\begin{figure}[H]
    \centering

    \begin{tikzpicture}
    \node at (0,0){\includegraphics[scale = 0.5]{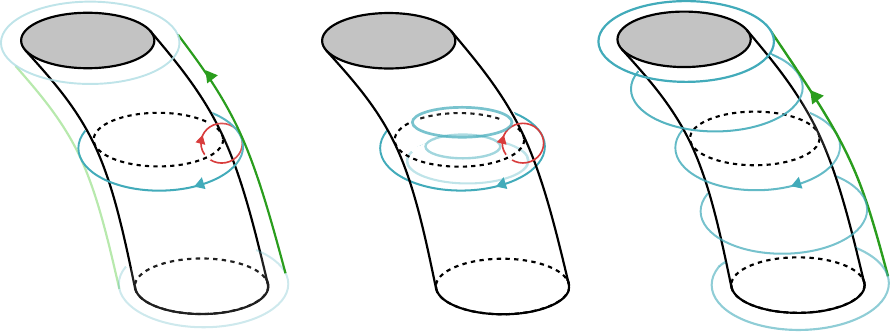}};
    \node at (-2.3,0.2){\scriptsize \textcolor{red}{$m$}};
    \node at (-1.7,0.7){\scriptsize \color{ForestGreen}{$l$}};
    \node at (-2,-0.4){\scriptsize \color{SkyBlue}{$\gamma$}};
    \node at (-0.73,0){\scriptsize{$\Mh_\gamma$}};
    \node at (3.8,0){\scriptsize{$\Lh_\gamma$}};
\end{tikzpicture}

    \caption{The higher peripheral system of \(D\) in the loop space of \(\Tube(D)\)}
    \label{fig:loopspace}
\end{figure}
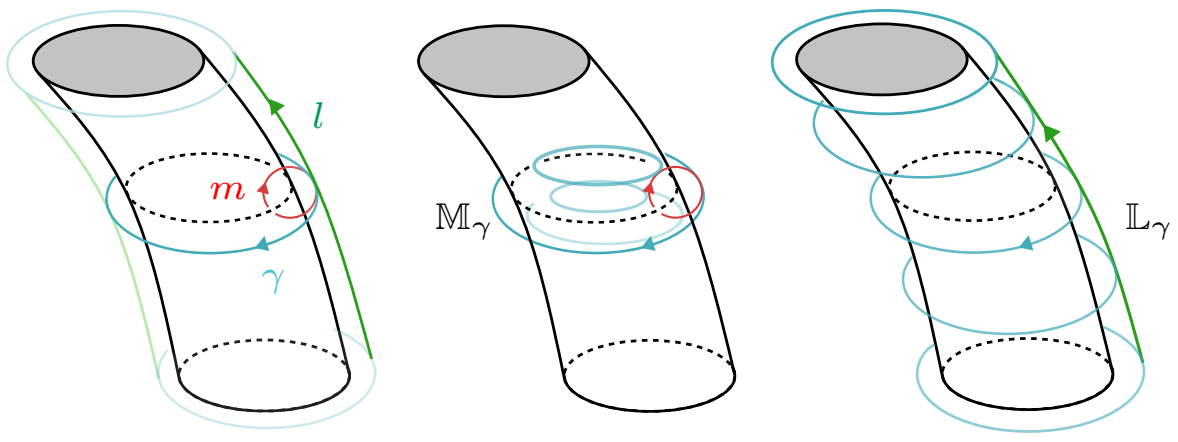

We visualise these two elements, $\Mh_\gamma, \Lh_\gamma \in \pi_1\big(\L(\mathbb{R}^4\setminus \Tube(D)), \gamma \big)$  in  Figure \ref{fig:loopspace}. 

\begin{wrapfigure}{r}{0.3\textwidth} 
\setlength{\columnsep}{1pt}
\centering 
    \begin{tikzpicture}[scale=1, line width=1pt, >=stealth]

\begin{scope}

\node at (0,0){\includegraphics[scale = 0.95]{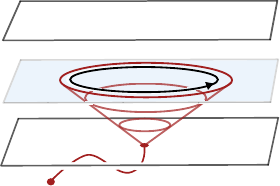}};
 \node at (-1,-0.7) {\small \(\Gamma_{b}\)};
\node at (-1.62,-1.35) {\scriptsize \(*\)};
\node at (2.4,0.1) {\scriptsize \(H_{\x}\)};
\node at (1.65,0.1) {\scriptsize $\gamma_b$};
\end{scope}   
\end{tikzpicture}
    \end{wrapfigure}
    Recall that $c_*$ is the constant loop at our base point $*$. Since \(\gamma\) is contractible, we can choose a path \(\Gamma\) in \(\L(\mathbb{R}^4\setminus \Tube(D))\), from \(c_*\) to \(\gamma\),  to obtain elements of $\pi_1(\L(\mathbb{R}^4\setminus \Tube(D)), c_* )$, namely \(\Mh_\Gamma :=  \Gamma \Mh_\gamma \Gamma^{-1}\) and \( \Lh_\Gamma :=  \Gamma \Lh_\gamma \Gamma^{-1} \). Note that this step is not canonical, and depends on the choice of the path \(\Gamma\) `contracting' $\gamma$ to the  constant loop. 
    
    We need to use further explicit contractions of paths. For each   arc \(b\in \Arcs(D)\),  choose a point \(x_b\in S^1\) such that \(F_D(x_b)\) lies on the arc \(b\) away from critical points and crossings of the diagram. We then likewise fix a path \(\Gamma_b\) from \(c_*\) to the contractible loop \(\gamma_b=\mathcal{F}_D^\gamma ( x_b,1)\) in \(\L(\mathbb{R}^4\setminus \Tube(D))\).
    (So our initial $\Gamma$ is $\Gamma_{a}$: recall that our diagram $D$ comes with a choice of arc $a\in \Arcs(D)$.)
\begin{theorem}\label{thm: topological interpretation of the higher meridian and longitude}
    Let $D$ be a welded knot diagram with higher peripheral system $ \big(\W(D),B(D),(m,M),(l,L)\big)$. The injective homomorphism \(\Psi^D\colon \W(D)\ltimes B(D) \to \pi_1(\L(\mathbb{R}^4\setminus \Tube(D)),c_*)\) satisfies that
    \[\Psi^D(m,M) = \Mh_\Gamma \qquad \textrm{ and } \qquad \Psi^D(l,L)= \Lh_\Gamma.\]
\end{theorem}
\begin{proof} 
(Sketch) The proof follows the same type of pattern as for the computation of the meridian and longitude of a classical knot in terms of Wirtinger generators, see e.g. \cite[Chapter 3]{BurdeZieschangHeusener+2013}.
To see that the image of the higher meridian coincides with \(\Mh_\Gamma\), we simply apply the base case for \(\pi_1(\L(D^3\setminus S^1))\) laid out in Example~\ref{ex: loop for single circle complement}.

Let us sketch what happens for the higher longitude. Fix the representative \(F^\gamma_\Lh\) of \(\Lh_\gamma\), defined as:
\begin{align*}
F_\Lh^\gamma \colon S^1 &\to \L(\mathbb{R}^4\setminus \Tube(D)) \\
(t) &\mapsto \big( r \mapsto \mathcal{F}'_D(t,r,1)\big).
\end{align*}
Let us identify $S^1$ with $[0,2\pi]/(0\sim 2\pi)$.
We choose points $0=x_{b_1}< x_{b_2} < \dots <x_{b_n}<2\pi$, going around the knot diagram $D$ starting at point $\hat{a}$ and so that $F_D(x_{b_i})$ chooses a point of each arc $b_i$, away from crossings and critical points.
Setting $x_{b_{n+1}}=2\pi$, we then decompose $F_\Lh^\gamma$ as the concatenation of paths $P_{b_1} P_{b_2} \dots P_{b_n}$ in the free loop space, where $P_{b_i}$ is obtained from $F^\gamma_\Lh$ between $x_{b_i}$ and $x_{b_{i+1}}$.
We choose the points so that each $P_{b_i}$ `meets' a unique crossing of $D$. This looks like the sketch below.

\begin{center}
    \begin{tikzpicture}
        \node at (0,0) {\includegraphics[scale = 0.3]{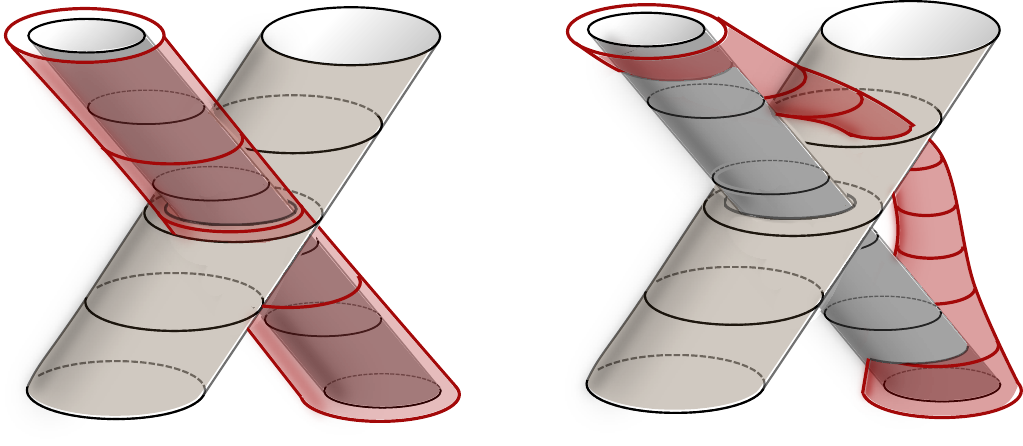}};
        \node at (0,0) {\small \(\sim\)};
         \node at (7,0) {\small \(\sim\)};
        \node at (7,0) {\includegraphics[scale = 0.3]{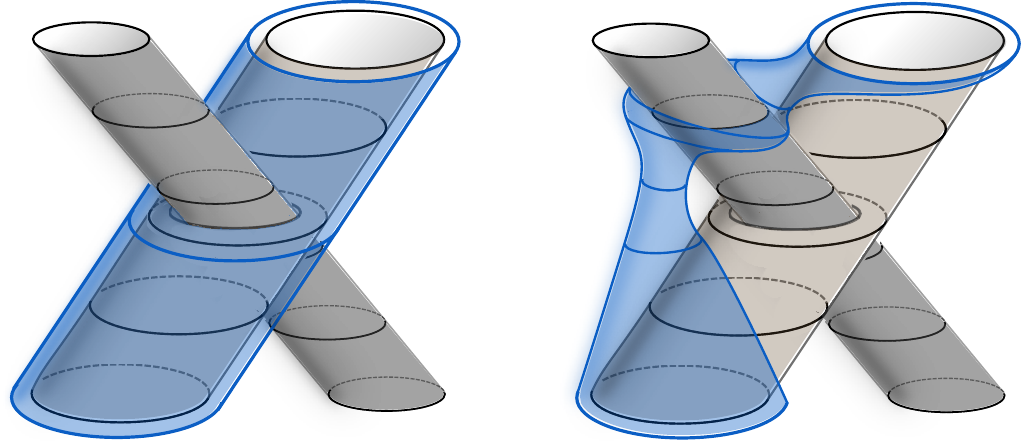}};
    \end{tikzpicture}
\end{center}

Recalling the images of the standard generators from Example~\ref{ex: loop for single circle complement}, we see from the figures above that the paths \(\Gamma_{b_i} P_{b_i} \Gamma_{b_{i+1}}^{-1}\) represent the elements \(\Psi^D([b_i],0)^{\pm1}\) and \(\Psi^D(1,K_{b_i})^{\pm 1}\) when underpassing and overpassing, respectively, an arc labelled \(b_i\) to the right of the crossing (where, again, the signs are determined by the sign of the crossing, as in the definition of the higher partial longitude, defined in Subsection~\ref{sec: he higher peripheral system for welded knots}).

Note that as discussed in Remark~\ref{rem: framing components}, we can consider the framing to be accounted for by a global term, i.e. considering the longitude to be given by the expression \(P_D^F(a,a)(m,M)^{u(D)}\). Here, \(P_D^F(a,a)\) denotes the frame-dependent longitude based at \(a\), defined exactly by multiplying by the elements \(([b],0)^{\pm1}\) and \((1,K_b)^{\pm1}\) when under or over passing an arc labelled \(b\), as defined in Definition~\ref{def: Higher Partial longitude for framed links}. As noted, this is equivalent to our usual convention of local framing for the partial longitude, and we are only choosing to adopt this convention here to make the diagrams above, and the homotopies they illustrate, easier to visualise. Now, recall that to enforce the framing independence of the element \(\Lh_\Gamma\), the parametrisation of the boundary \(\mathcal{F}_D\) was chosen such that the image of the classical longitude \((\mathcal{F}_D')_*(s_l)\) has linking number \(0\). This is achieved by composing the framing-dependent longitude (in the classical case) by a term \(\psi_1^D(m)^{u(D)}\), where \(u(D)\) denotes the algebraic crossing number of \(D\) (as defined in Remark~\ref{rem: framing components}) since \(D\) is assumed to have one component here. Then, it is clear that tracing the loop \(\gamma\) along this path, recovers by definition the path \(M_\Gamma\). Hence, it follows that \(\Psi^D(l,L) = \Psi^D(P_D^F(a,a))\Psi^D(m,M)^{u(D)} = \Lh_\Gamma.\)
\end{proof} 

    \renewcommand{\thesection}{A}
\section{Appendix}

\subsection{Colimits of $\pi$-modules}\label{sec: Colimits of pi-modules}

Note that we have a `forgetful' functor $F\colon\boldsymbol{\pi}\mathbf{Mod} \to \mathbf{Grp}$, sending $(G,A,\rhd)$ to $G$, and analogously for maps between $\pi$-modules, $F(\phi_1,\phi_2)=\phi_1$. This functor has a right adjoint sending $G$ to $(G,\{0\},\rhd)$. In particular the functor $F$ preserves colimits.

\begin{lemma}\label{lem:coeq}
    Coequalisers in \(\boldsymbol{\pi}\mathbf{Mod}\) exist. Furthermore, consider $f=(f_1,f_2)$ and $h=(h_1,h_2)$, both $\pi$-module maps $(G,A,\rhd )  \to (H,B,\rhd')$. Let $K=\Coeq_{\mathbf{Grp}}(f_1,h_1)$, the coequalizer in the category of groups,  and $M=\Coeq_{\mathbf{Ab}}(f_2,h_2)$, the coequalizer in the category of abelian groups, and the corresponding coequalizer diagrams,
    \[\begin{tikzcd}
        G \ar[r, shift left, "f_1"] \ar[r, shift right, "h_1"'] &H \ar[r, "q_1"] & K
    \end{tikzcd} \qquad \textrm{ and } \qquad \begin{tikzcd}
        A \ar[r, shift left, "f_2"] \ar[r, shift right, "h_2"'] &B \ar[r, "p_2"] & M.
    \end{tikzcd}\]
 
Consider the $\pi$-module  obtained from the action of $K$ on $\Z[K]\otimes_{\Z} M$,  via multiplication  in the group ring. Let $N$ be the quotient (of $\Z[K]$-modules), of $\Z[K]\otimes_{\Z} M$ under the relations below,    \[z \otimes p_2(y \rhd Y) = zq_1(y) \otimes p_2(Y),\]
 and let $P\colon \Z[K]\otimes_{\Z} M \to N$ be the quotient map. This gives a $\pi$-module $(K,N,\rhd'')$. The diagram below is then a coequalizer diagram in the category of $\pi$-modules, where $q=(q_1,q_2),\ q_2(Y):=P\circ (1 \otimes p_2(Y))$,
\[\begin{tikzcd}
        (G,A,\rhd ) \ar[r, shift left, "f"] \ar[r, shift right, "h"'] &(H,B,\rhd') \ar[r, "q"] & (K,N,\rhd'').
    \end{tikzcd}\]

\end{lemma}

\begin{lemma}\label{lem: coproducts of pi modules}
    Coproducts in \(\boldsymbol{\pi}\mathbf{Mod}\) exist. Indeed, given $\pi$-modules $(G,A,\rhd )$ and $(H,B,\rhd )$ their coproduct is given by the diagram below, where we consider tensor products over non-abelian rings 
    \[\begin{tikzcd}
        (G,A,\rhd ) \ar[r, "i^{(1)}"] & \Big(G \amalg H , \big(\Z[G \amalg H] \otimes_{\Z[G]} A\big) \oplus \big (\Z[G\amalg H] \otimes_{\Z[H]} B\big), \rhd' \Big) & \ar[l, "i^{(2)}"']  (H,B,\rhd )
    \end{tikzcd}\]
    where the action \(\rhd' \) is the obvious action by left multiplication. Here $G\amalg H$ is the usual coproduct in the category of groups, also known as free product. Furthermore $i^{(1)}_1\colon G \to G\amalg H$ is the natural injection, and $i^{(1)}_2(a)=1\otimes_{\Z[G]} a$, and $i^{(2)}$ is analogously defined.
\end{lemma}

From the previous two lemmas, it follows that the category of $\pi$-modules has all small colimits. In particular it has all pushouts.

    \subsection{Proof of the injectivity of $ \Psi^D\colon \B(D) \to \pi_{(1,2)}\big(\mathbb{R}^4 \setminus \Tube(D),*\big)$.}
   \label{sec: proof of injectivity} 
In this Subsection, we prove Theorem~\ref{thm:main-top-int}.
Our proof uses the Higher van Kampen theorem for crossed modules \cite{Brown1999,BHS}, as a higher analogue of the well known van Kampen theorem. Some nomenclature and notation needs to be introduced.

\subsubsection{Preliminaries on crossed modules}
We shall now identify the fundamental $\pi$-module of a welded knot diagram $D$ with the fundamental crossed module of a certain pair of spaces defined from a welded knot diagram (though not functorially). This then gives another proof of existence of the fundamental $\pi$-module and a concrete topological way to understand the higher peripheral structure in terms of loop spaces.

\begin{define}
    A \emph{crossed module} $\Gc=(\partial\colon E \to G,\rhd)$ is given by a group homomorphism, $\partial \colon E \to G$, together with a left-action $\rhd$ of $G$ on $E$ by automorphisms such that the following conditions hold:
    \begin{align}
    \partial(g \rhd e)&=g \partial(e) g^{-1}\\
        \partial(e) \rhd e'&=e e' e^{-1}.
    \end{align}
  A \emph{crossed module morphism} $\phi=(\phi_1,\phi_2)\colon (\partial\colon E \to G,\rhd) \to (\partial\colon E' \to G',\rhd)$ is given by group morphisms $\phi_1\colon G \to G'$ and $\phi_2\colon E \to E'$, such that $\partial'\circ \phi_2=\phi_1\circ \partial$, and that $\phi_2(g \rhd e)=\phi_1(g) \rhd' \phi_2(e)$, for $e\in E$ and $g \in G$.   
A crossed module is called \emph{automorphic} if $\partial(E)=\{1_G\}$.
\end{define}
\noindent Crossed modules and their morphisms form a category, which we will denote \(\mathbf{Crs}\). For recent references on crossed modules, and their homotopy theory, and higher van Kampen type theorems, see \cite{Brown1999,BHS}.

The following are well-known properties, if $\Gc=(\partial\colon E \to G,\rhd)$ is a crossed module.
\begin{enumerate} \item $\ker(\partial)$ is a central subgroup of $E$, in particular it is abelian, and moreover it is fixed set-wise by the action of $G$. Furthermore, $\partial(E)$ is normal in $G$.

\item Each $\pi$-module $(G,A,\rhd)$ gives a crossed module $J(G,A,\rhd)=(t\colon A \to G, \rhd)$, where $t(a)=1_G$, for all $a \in A$. This can be extended to a functor, $J\colon \boldsymbol{\pi}\mathbf{Mod}\to \mathbf{Crs}$, which gives an isomorphism of categories between the category of $\pi$-modules and that of automorphic crossed module, considered as a full subcategory of the category of crossed modules.
\end{enumerate}

\begin{lemma}\label{Lem:def-A}Let $\Gc=\big(\partial\colon E \to G,\rhd\big)$ be a crossed module. We have a $\pi$-module, \[\mathcal{A}(\Gc)=\left(  G/\partial(E),E/[E,E], \rhd)\right)\] where $[g]\rhd [e]=[g \rhd e]$. Furthermore, this defines a functor $\mathcal{A}\colon 
 \mathbf{Crs}    \to \boldsymbol{\pi}\mathbf{Mod}$, which is a left adjoint to $J\colon \boldsymbol{\pi}\mathbf{Mod}\to \mathbf{Crs}$. Furthermore, $\mathcal{A} \circ J$ is naturally isomorphic to the identity of $\boldsymbol{\pi}\mathbf{Mod}$. 
\end{lemma}
In particular, $\boldsymbol{\pi}\mathbf{Mod}$ is a reflective subcategory of $\mathbf{Crs}$. 
\begin{proof}
    First, we must verify that \(\mathcal{A}\) is a functor. Given a morphism of crossed modules
    \[(f_1,f_2) \colon (\partial\colon E \to G,\rhd) \to (\partial\colon E' \to G',\rhd),\]
     we can define group homomorphisms 
    \begin{align*}
        \mathcal{A}(f_1)&\colon G/\partial(E) \to G'/\partial(E'),\quad [g] \mapsto[f_1(g)], \\
        \mathcal{A}(f_2)&\colon E/[E,E] \to E'/[E',E'],\quad [e] \mapsto[f_2(e)].
    \end{align*}
    To see that \(\mathcal{A}(f_1)\) is well defined, note that for any \(g\in G\), and \(e\in E\), we have that \( [f_1(\partial (e))]=[\partial'\circ f_2(e)]=[1_G]\). That \(\mathcal{A}(f_2)\) is well-defined is an immediate general property of the abelianisation. Finally, this gives a morphism of \(\pi\)-modules, by definition of the action. Now, to see this gives an adjunction, it is clear that there is a bijection, letting \(\mathcal{G} = (\partial E \to G,\rhd)\), (using the universal property of the abelianisation):
    \begin{align*}
        Hom_\pi\big(\mathcal{A(G)}, (H,A,\rhd')\big) &:= \{ f_1,f_2 \colon (G/\partial(E), E/[E,E]) \to (H,A), \mid f_2([g \rhd e])=f_1([g]) \rhd' f_2([e]) \}  \\
         &\cong \{ (f_1',f_2') \colon (G,E) \to (H,A) \mid f_1' \circ \partial(E) = 1_H, f'_2(g \rhd e)=f'_1(g) \rhd' f_2(e) \}  \\
         &\cong \Hom_\mathbf{Crs}\big((\partial E \to G,\rhd),J(H,A,\rhd')\big) . \qedhere
    \end{align*}
\end{proof}

\subsubsection{The fundamental crossed module of a pair}
A crucial example of a crossed module is the one, $\Pi_2(X,Y,*)$ given by a pair of pointed spaces, $(X,Y,x)$, where $x \in Y$, defined as $$\Pi_2(X,Y,x)=\big(\partial\colon \pi_2(X,Y,x) \to \pi_1(Y,x), \rhd'\big),$$
where $\partial$ is the well-known map appearing in the homotopy long exact sequence of a pair, and $\rhd$ is the usual action of $\pi_1$ on (relative) $\pi_2$. For details on the construction, including that of the action of $\pi_1(Y,x)$ on $\pi_2(X,Y,x)$  see \cite[2.1 Homotopy groups and relative homotopy groups]{BHS}.

This fundamental crossed module of a pair of spaces is usually computationally easy to compute, and for instance it satisfies a 2-dimensional van Kampen theorem \cite{Brown1999,BHS}.

\begin{define}
    A pointed pair of spaces $(X,Y,y)$ is called \emph{automorphic} if $\Pi_2(X,Y,y)$ is automorphic.
\end{define}
By the long exact sequence of a pointed pair $(X,Y,y)$, whose last terms are
\begin{equation}\label{les}
\dots \to \pi_2(Y,y) \to \pi_2(X,y) \xrightarrow{j} \pi_2(X,Y,y) \xrightarrow{\partial} \pi_1(Y,y) \xrightarrow{i_*} \pi_1(X,y), \end{equation}
the pair
$(X,Y,y)$ is automorphic if, and only if the map  $i_*\colon\pi_1(Y,y) \to \pi_1(X,y)$ induced  by the inclusion $i\colon Y \to X$ is injective. This latter is quite  a mild condition, e.g.
\begin{lemma}\label{lem:ret}
Suppose that subspace $Y$ of $X$ is a retract of $X$, meaning that there exists $P\colon X \to Y$ with $P\circ i=id_Y$. Then given a base point $y\in Y$, $\Pi_2(X,Y,y)$ is automorphic.
\end{lemma}
\begin{proof}
    This follows because the homomorphism $\pi_1(Y,y) \to \pi_1(X,y)$ induced by the inclusion is then injective, because it has a right inverse given by $P_*\colon \pi_1(X,y) \to \pi_1(Y,y)$.
\end{proof}

\begin{lemma}\label{lem: kappa map for automoprhic pi modules}
    Consider a subspace \(Y \) of \( X\), such that $\Pi_2(X,Y)$ is automorphic, and the induced inclusion \(i_* \colon \pi_1(Y,y) \to \pi_1(X,y)\) is surjective (hence by the comments before this Lemma an isomorphism). Then there exists a \(\pi\)-module morphism, $\kappa=(\kappa_1,\kappa_2)$, namely
    \[\kappa \colon J\big(\pi_{(1,2)}(X,y)\big) \to \Pi_2(X,Y,y),\] where \(\kappa_1 := i^{-1}_* \colon \pi_1(X,y) \to \pi_1(Y,y) \) and \(\kappa_2 := j \colon \pi_2(X,y) \to \pi_2(X,Y,y) \),  is the map appearing in \eqref{les}.

\end{lemma}
\begin{proof}
    Both these maps are immediately well defined as group homomorphisms, given that \(i_*\colon \pi_1(Y,y) \to \pi_1(X,y)\) is an isomorphism. To see this gives a morphism of crossed modules, we must check  compatibility with actions, namely that  for $g\in \pi_1(X,y)$ and $A \in \pi_2(X,y)$,
 $$\kappa_2 (g \rhd A )=\kappa_1(g) \rhd' \kappa_2(A).$$
    The latter follows by writing down explicitly the actions  $\rhd$ and $\rhd'$,  and the equivalence relations defining $\pi_2(X,Y,x)$ and $\pi_2(X,x)$. This is as illustrated below, picking a representative of $\pi_1(X,x)$ that takes values in $Y$, which we can because $i_*\colon \pi_1(X,y) \to \pi_1(Y,y)$ is an isomorphism,
\begin{center}
    \begin{tikzpicture}
    \node at (-0.9,0) {\small \(g:\)};
        \node at (0,0) {\includegraphics[scale=1]{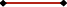}};
        \node at (1.6,0) {\small \(A:\)};
        \node at (2.5,0) {\includegraphics[scale=1]{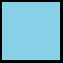}};
        \node at (5,0) {\small \(g \rhd A:\)};
        \node at (6.1,0) {\includegraphics[scale=1]{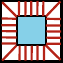}};
        \node at (7.7,0) {\small \(\sim g \rhd' A:\)};
        \node at (9,0) {\includegraphics[scale=1]{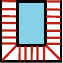}};
    \end{tikzpicture}
    \end{center}
\end{proof}
\begin{lemma} If, in addition to the conditions of Lemma~\ref{lem: kappa map for automoprhic pi modules}, \(\pi_2(Y)\) is trivial then $\kappa \colon J\big(\pi_{(1,2)}(X,y)\big) \to \Pi_2(X,Y,y)$ is an isomorphism of crossed modules.    
\end{lemma}
\begin{proof}
  We apply the fact that $j \colon \pi_2(X,y) \to \pi_2(X,Y,y)$ is then injective. That \(j\) is surjective is true for all automorphic pairs, since \(\partial\) is trivial.
\end{proof}

A crucial example is the following one.
\begin{example}\label{ex-ret-pointed-pair}
Define the spaces,
$$ D^3:=\big\{(x, z,w) \mid x \in  [-1,1], z \in [-1,1]\textrm{ and } w \in [-1,1]\big\} 
\quad \textrm{ and }\quad  D^3_-:=D^3 \cap \{ z\leq 0\}.$$ Consider the $n$-component unlink, $U_n$, made out of $n$-circles living in the $w=0$ plane  $D^3$,  and all with  centers located in the $z=0$ plane, and  so that the circles are not nested inside each other. This looks like the figure below, for $n=4$. 

\begin{center}
    \begin{tikzpicture}
        \node at (0,0) {\includegraphics[scale=1.2]{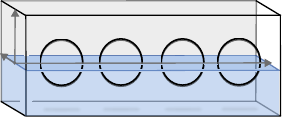}};
        \node at (-3,0.15) {\scriptsize \(w\)};
        \node at (2.65,0.05) {\scriptsize \(x\)};
        \node at (-2.7,0.7) {\scriptsize \(z\)};
    \end{tikzpicture}
\end{center}
Choose a base-point, $*$ for which $w=-1$ and $z\leq 0$. The pair $\big(D^3 \setminus U_n, D^3_- \setminus U_n , *\big)$ is automorphic. Indeed,  there is an obvious retraction of $D^3 \setminus U_n$ onto  $D^3_- \setminus U_n $. 

Furthermore, the space $D^3_-\setminus U_n$ is aspherical, and in particular $\pi_2( D^3_-\setminus U_n,*)$ is trivial. It follows that $\kappa\colon J(\pi_{{1,2}} \big ( D^3\setminus U_n,*)\big ) \to \Pi_2 \big(   D^3\setminus U_n,  D^3_-\setminus U_n, * \big )$ is an isomorphism of crossed modules. 
Recall that $\pi_{(1,2)}(D^3\setminus U_n,+)\cong \M_n$, as explained in Lemma~\ref{lem:ball-hoops}. This discussion, or an easy application of van Kampen theorem, also gives that the inclusion provides an isomorphism, $\pi_1(D^3_-\setminus U_n,*)\to \pi_1(D^3\setminus U_n,*)$.
\end{example}

Later on we will need the following theorem. See e.g. \cite[Theorem 4.]{Brown1999}. As a matter of nomenclature, we say that a pointed pair of spaces $(M,N,*)$ is connected if both $M$ and $N$ are path-connected, and the homomorphism $\pi_1(N,*) \to \pi_1(M,*)$ induced by inclusion  is surjective.
\begin{theorem}[Brown-Higgins]\label{thm: Brown-Higgins} Let $(X,Y,*)$ be a pair of spaces. Let $A,B$ be subsets of $X$ whose interiors cover $X$. Let $C=A\cap B$. Choose $* \in A \cap B$. Consider the diagram below of crossed modules, where all arrows are induced by inclusion,
 \begin{equation}\label{eq:push-CRS}
 \vcenter{\xymatrix{ \Pi_2\big ( C, Y \cap C,*\big)\ar[d] \ar[r] & \Pi_2\big ( B, Y  \cap B,*\big)\ar[d]\\
  \Pi_2\big ( A, Y  \cap A,*\big)\ar[r] & \Pi_2(X,Y,*). } }
  \end{equation}
  Suppose that the pairs $(C,Y \cap C,*)$, $(B,Y \cap B,*)$ and $(A,Y \cap A,*)$ are all connected then:
  \begin{itemize}
      \item The pair $(X,Y,*)$ is connected.
      \item The diagram in \eqref{eq:push-CRS} is a pushout in the category of crossed modules.
  \end{itemize}
\end{theorem}

For the most important case for this paper, we use:
\begin{corollary}\label{ref:cor-Brown-Higgins}Suppose that, for path connected spaces, the maps induced by inclusions give isomorphisms, of groups,
$$\pi_1(Y\cap C,*) \to \pi_1(C,*),\qquad  \pi_1(Y\cap B,*) \to \pi_1(B,*)\quad \textrm{ and } \quad \pi_1(Y\cap A,*) \to \pi_1(A,*).$$
Then the diagram in Equation \eqref{eq:push-CRS}  is a pushout in the category of crossed modules.
\end{corollary}

\subsubsection{The fish tank pair of $D$}\label{sec:fish-tank-pair} Let $D$ be a welded link diagram.
We now make use of the fish tank subspace of $\R^4\setminus \Tube(D)$, defined in Definition \ref{def:fish-tank-space}.
Consider the lower half hyperplanes of  $\R^4$,
\[\R^4_-:=\R^2 \times (-\infty,0] \times \R .\]

Analogously, if \(X \subset \R^4\), we will denote by \(X_-\) the intersection \(X_- := X \cap \R^4_-\) with the lower half space.
\begin{define}The \emph{fish tank pair}, $\mathcal{P}_D$ of $D$ is the pair of pointed spaces, 
$$\mathcal{P}_D:=\big(\R^4\setminus \Tube(D), \R^4_-\setminus \Tube(D),*\big),$$
where, recall $\R^4_-\setminus \Tube(D)$ is the fish tank subspace of $D$.
\end{define}

We need a more local version of the fish tank space.
Let $S$ be a disk on the plane that intersects $D$ transversally. We define $$S^\bot:=\big( S\times \R^2\big) \cup \big( \R^3 \times   (-\infty, -1)\big).$$ Clearly $S^\bot \setminus \Tube(D)$ deformation retracts to  $(S\times \R^2)\setminus \Tube(D)$, and our chosen basepoint $*$ is in $S^\bot$.
Note $$S^\bot_-:=\big( S\times (-\infty ,0] \times \R \big) \cup \big( \R^2 \times\   (-\infty, 0]\times   (-\infty, -1)\big).$$ 

\begin{define} The \emph{local fish tank pair}, $\mathcal{P}_{D,S}$ of $D$ is the pair of pointed spaces, 
$$\mathcal{P}_{D,S}:=\big(S^\bot\setminus \Tube(D),  S^\bot_-\setminus \Tube(D),*\big).$$
\end{define}

Consider the mapping
   $P\colon \R^4 \to \R^4_-$, $(x,y,z,w) \mapsto (x,y,-|z|,w),$ and the reflection $r(x,y,z.w)=(x,y,-z,w)$, of $\R^4$, along hyperplane $z=0$. 
 Recall from Lemma~\ref{lem:tube is symmetric}, that  $r(\Tube(D))=\Tube(D)$, given our conventions for the tube map. It then follows that the  restriction of $P\colon \R^4 \to \R^4_-$ to $\R^4\setminus \Tube(D)$ gives a right inverse for the inclusion of $\R^4_-\setminus \Tube(D)$ into $\R^4\setminus \Tube(D)$, and analogously for that of the inclusion of $S^\bot_- \setminus \Tube(D)$ inside $S^\bot \setminus \Tube(D)$.

Recall $J\colon \boldsymbol{\pi}\mathbf{Mod}\to \mathbf{Crs}$ is the obvious inclusion functor.

\begin{lemma}\label{lem:pairs-automorphic} The pairs
    $\mathcal{P}_D$, and  $\mathcal{P}_{D,S}$ are automorphic. In particular, the homomorphisms, $$\pi_1\big(S^\bot_- \setminus \Tube(D),*\big) \to \pi_1\big(S^\bot \setminus \Tube(D),*\big) \textrm{ and } \pi_1\big( \R^4_- \setminus \Tube(D),*\big) \to \pi_1\big( \R^4 \setminus \Tube(D),*\big),$$ induced by inclusion are injective, and we have well defined crossed module maps,
    \begin{align*}
        \kappa\colon J\big(\pi_{(1,2)}\big(S^\bot \setminus \Tube(D),*\big)\big) & \to \Pi_2\big(\mathcal{P}_{D,S}\big), \\
        \kappa\colon J\big(\pi_{(1,2)}\big( \R^4 \setminus \Tube(D),*\big)\big) &\to \Pi_2\big(\mathcal{P}_{D}\big).
    \end{align*}
\end{lemma}
\begin{proof}
    Applying lemma~\ref{lem:ret} to the observation before the Lemma gives the  result.
\end{proof}

We now intend to show that we have an isomorphism of crossed module $\Pi_2(\mathcal{P}_D)\cong J\big (\B(D) \big)$.
Recall from section~\ref{sec:push - piMod} the local \(\pi\)-module \(\B(D,S)\). 
    The construction in Lemma~\ref{mapintopimodule} that gives a homomorphism of  \(\pi\)-modules, 
    $$ \Psi^D\colon \B(D) \to \pi_{(1,2)}\big(\mathbb{R}^4 \setminus \Tube(D),*\big).$$
This generalises immediately to give a  \(\pi\)-module morphism $$\Psi^{D,S} \colon \B(D,S) \to \pi_{(1,2)}\big( S^\bot \setminus \Tube(D) , *\big).$$

At the level of bottom groups, a standard application of the usual van Kampen's theorem as in \cite{ojm/1353055032} yields that each \(\psi^{D,S}_1 \colon \W(D,S) \to \pi_1\big(S^\bot\setminus \Tube(D) , *\big)\) is an isomorphism, of groups.
\begin{lemma}\label{Lem-inclusion-pi-iso}
     Let \(S \cong D^2 \subseteq \mathbb{R}^2\) be a 2-disk, intersecting $D$ transversally. The homomorphisms of fundamental groups induced by inclusion are isomorphisms,
\[ \pi_1\big(S^\bot_-\setminus \Tube(D) , *\big) \cong \pi_1\big(S^\bot\setminus \Tube(D) ,*\big),\]
and
\[\pi_1\big(\R^4_- \setminus \Tube(D) ,*\big) \cong \pi_1\big(\R^4 \setminus \Tube(D)  , *\big).\]
\end{lemma}
\begin{proof}
    The homomorphism induced by inclusion is injective.
    We have an isomorphism \(\psi_1^S \colon \W(D,S) \to \pi_1\big(S^\bot \setminus \Tube(D) \big).\) It is clear from the construction of this map, that the generators \(g_x\), for $x$ a point in $D$, far away from crossings,  are homotopic to paths lying entirely inside \(S^\bot_- \setminus \Tube(D)\). Hence the homomorphism of fundamental groups induced by the inclusion of this subspace must also be surjective. 
    \begin{center}
    \begin{tikzpicture}
        \node at (0,0) {\includegraphics[scale = 1]{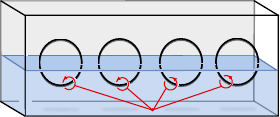}};
    \end{tikzpicture}
\end{center}
The other case is analogous.
\end{proof}
 
\begin{notation}Given a welded link diagram $D$, and $S$ a disk embedded in $\R^2$ intersecting $D$ transversally, we define the crossed module map $\Upsilon_{D,S}\colon J\big( \B(D,S)\big) \to \Pi_2(\mathcal{P}_{D,S})$ as the composite,
$$J\big(\B(D,S)\big)\xrightarrow{{J(\psi^{D,S})}} J\big(\pi_{(1,2)}\big( S^\bot \setminus \Tube (D) , *\big)\big)\xrightarrow{\kappa}\Pi_2\big(\mathcal{P}_{D,S}\big). $$
Also define,
 $\Upsilon_{D}\colon J\big( \B(D)\big) \to \Pi_2(\mathcal{P}_{D})$ as the composite,
$$J\big(\B(D)\big)\xrightarrow{{J(\psi^{D})}} J\big(\pi_{(1,2)}\big( \R^4 \setminus \Tube (D) , *\big)\big)\xrightarrow{\kappa}\Pi_2\big(\mathcal{P}_{D}\big). $$
\end{notation}

We now consider $S=[0,1]^2$. Let $\beta$ be a braid diagram, with $n$-strands, connecting $n$ points in $[0,1]\times \{1\}$ with $n$ points on $[0,1]\times \{0\}$. (NB: here $\beta$ is considered on its own, and not under any Reidemeister moves. This is for reasons that will be clarified later.) We let $D_\beta$ be the Markov closure of $\beta$, a welded link diagram, for which we suppose that $D_\beta \cap S=\beta$.
\begin{lemma}\label{lem: topological isomoprhism for braids}
    The crossed module map below is an isomorphism of crossed modules, $$\Upsilon_{D_\beta,S}\colon J\big( \B(D_\beta,S)\big) \to \Pi_2(\mathcal{P}_{D_\beta,S}).$$
\end{lemma}
\noindent The proof makes use of the lifted Artin presentation in \cite{damiani2021canonical} as reviewed in section \ref{seq:lift-artin}.

\begin{proof}

We prove that we have isomorphisms  of crossed modules,
\begin{equation}
\xymatrix{
J\big(\B(D_\beta,S)\big)\ar[rr]^-{\cong}_-{J(\psi^{D,S})}&& J\big(\pi_{(1,2)}\big( S^\bot \setminus \Tube (D_\beta) , *\big)\big)\ar[rr]^-{\kappa}_-\cong &&\Pi_2\big(\mathcal{P}_{D_\beta,S}\big).
}
\end{equation}

Recall $U_n$ denotes the unknotted unlink with $n$ components. The pointed pair   $\mathcal{P}_{D_\beta,S}$  is homotopic (as a pointed  pair) to the pointed pair \(\big(D^3 \setminus U_n, D^3_- \setminus U_n, *) \) considered in Example \ref{ex-ret-pointed-pair}. To see this we promote $\beta$ to an ambient isotopy of $U_n$ inside $D^3$, \cite{damiani2017journey,damiani2021canonical}. This ambient isotopy preserves the local fish tank pair $\mathcal{P}_{D_\beta,S}$ of $D_\beta$ given our construction of $\Tube(D_\beta)$ which is symmetric with respect to $z=0$ (as pictured in Figure~\ref{fig: subspace at classical crossings}). This then gives a map of pairs,
$T_\beta\colon \mathcal{P}_{D_\beta,S} \to \big(D^3 \setminus U_n, D^3_- \setminus U_n , *\big)$, which gives our pair homotopy equivalence. 

Now let us consider the diagram in the equation below. Looking at the quadrilateral on the left, it commutes,  by definition of all the maps appearing. the downward arrows   are isomorphisms, because $T_\beta$ is a homotopy equivalence, of pairs. The horizontal left pointing arrow in the bottom is an isomorphism by Example~\ref{ex-ret-pointed-pair}.
$$ \vcenter{\xymatrix{ & J\big(\pi_{(1,2)}\big( S^\bot \setminus \Tube (D_\beta) , *\big)\big)\ar[dl]_{\kappa}\ar[dd]_\cong^{T_\beta}\\ \Pi_2\big(\mathcal{P}_{D_{\beta,S}}\big) \ar[d]^{T_\beta}_\cong  &
& J\big(\B(D_\beta,S)\big)\ar[ul]_{J\big ( \psi^{D,S}\big)}\ar[d]^\cong\\
 \Pi_2 \big(   D^3\setminus U_n,  D^3_-\setminus U_n, * \big ) &  J(\pi_{{1,2}}\ar[l]_-\kappa^-\cong \big ( D^3\setminus U_n,*)\big )\ar[r]_-\cong  & J\left (\M_n \right )
}
} 
$$
Therefore, the left-most diagonal arrow, $\kappa \colon J\big(\pi_{(1,2)}\big( S^\bot \setminus \Tube (D_\beta) , *\big)\big)\ \to \Pi_2\big(\mathcal{P}_{D_\beta,S}\big)$ is an isomorphism of crossed modules.

The right quadrilateral commutes by the construction in  Lemma~\ref{lem: pimod of a braid}, and hence the top diagonal, 
$$\psi^{D,S}\colon J\big(\B(D_\beta,S)\big) \to J\big(\pi_{(1,2)}\big( S^\bot \setminus \Tube (D_\beta) , *\big)\big),$$
is an isomorphism.
\end{proof}

\begin{warning} The isotopy type of $T_\beta\colon \mathcal{P}_{D_\beta,S} \to \big(D^3 \setminus U_n, D^3_- \setminus U_n , *\big)$
considered as a map of pairs, is not necessarily invariant under virtual Reidemeister-II moves. As a consequence, we do not treat the pair of spaces $\mathcal{P}_{D_\beta}$ as an invariant of welded knots. This construction is however used in our proof of Theorem~\ref{thm:main-top-int}. 
\end{warning}

We continue to let $\beta\subseteq [0,1]^2$ be a welded braid diagram, and $D_\beta$ be its Markov closure.

\begin{lemma}\label{lem: isomoprhism to topological crossed module}
The crossed module map, $\Upsilon_{D_\beta}\colon J\big( \B(D_\beta\big) \to \Pi_2(\mathcal{P}_{D_\beta})$
is an isomorphism.
\end{lemma}

\begin{proof} Our main tool here is Brown-Higgins higher van Kampen theorem for crossed modules, see Theorem~\ref{thm: Brown-Higgins}, and also Brown, Theorem 4.1, \cite{Brown1999} for crossed modules. We will use its immediate consequence, Corollary \ref{ref:cor-Brown-Higgins}.

Suppose that \(\beta\) is a welded braid diagram $\beta$ contained in $ S=[0,1]^2$. Suppose (without loss of generality by applying planar isotopies to the diagram) that the diagram \(D_\beta\) is contained entirely inside the larger square \(S' := [0,2] \times [-1,2]\) as depicted below, and as before that $D_\beta \cap S=\beta$.

 \begin{center}
\begin{tikzpicture}[scale=0.8, line width=1pt, >=stealth, baseline=3]
    \begin{scope}[yshift=-0.25cm]
         \draw [-] (-0.5,1) .. controls +(0,-0.5) and +(0,-0.5) .. (0.5, 1);
     \draw [-] (-1.25,1) .. controls +(0,-1.25) and +(0,-1.25) .. (1.25, 1);
    \end{scope}
    \begin{scope}[yshift=0.25cm]
      \draw [-] (-0.5,1.5) .. controls +(0,0.5) and +(0,0.5) .. (0.5, 1.5);
     \draw [-] (-1.25,1.5) .. controls +(0,1.25) and +(0,1.25) .. (1.25, 1.5);
    \end{scope}
    \draw[-] (-1.35,1) -- (-0.4,1);
        \draw[-] (-1.35,1.5) -- (-0.4,1.5);
            \draw[-] (-1.35,1) -- (-1.35,1.5);
                \draw[-] (-0.4,1) -- (-0.4,1.5);
     \draw[-] (1.25,1.75) -- (1.25,0.75);
     \draw[-] (0.5,1.75) -- (0.5,0.75);
     \draw[-] (-1.25,1.75) -- (-1.25,1.5);
     \draw[-] (-0.5,1.75) -- (-0.5,1.5);
     \draw[-] (-1.25,0.75) -- (-1.25,1);
     \draw[-] (-0.5,0.75) -- (-0.5,1);
     \draw[gray, dashed] (-0.1,1.9) -- (-0.1,0.6);
     \draw[gray, dashed] (-1.65,0.6) -- (-0.1,0.6);
     \draw[gray, dashed] (-1.65,1.9) -- (-0.1,1.9);
     \node at (-0.875,1.25) {\small \(\beta\)};
     \node at (-0.875,0.85) {\scriptsize \(\hdots\)};
          \node at (-0.875,1.65) {\scriptsize \(\hdots\)};
                 \node at (0.875,1.25) {\scriptsize \(\hdots\)};
         \node[circle,fill=black!, scale=0.3] at (-0.47,1.9) {};
         \node[circle,fill=black!, scale=0.3] at (-1.24,1.9) {};
                  \node[circle,fill=black!, scale=0.3] at (-0.47,0.6) {};
         \node[circle,fill=black!, scale=0.3] at (-1.24,0.6) {};
         \draw[gray, dashed] (-1.65,2.85) -- (-1.65,-0.4);
         \draw[gray, dashed] (1.65,2.85) -- (1.65,-0.4);
         \draw[gray, dashed] (-1.65,-0.4) -- (1.65,-0.4);
         \draw[gray, dashed] (1.65,2.85) -- (-1.65,2.85);
      
        \node at (-2,1.25) {\small \(S\)};
         \node at (2,2) {\small \(S'\)};
   \end{tikzpicture}\end{center}

We apply Corollary~\ref{ref:cor-Brown-Higgins}. We let $A$ be a closed disk obtained by extending $S$ slightly, inside $S'$, and $B$ be a closed disk obtained by extending $S'\setminus S$ slightly, inside $S'$. (We extend each set slightly so that their interiors cover $S'$.) Then the diagram below is a pushout of crossed modules, where all maps are induced by inclusion. Recall also that $\mathcal{P}_{D_\beta,S'}=\big({S'}^\bot \setminus \Tube(D_\beta), {S'}^\bot_- \setminus \Tube(D_\beta)   , *\big)$.
$$\xymatrix{ \Pi_2\big((B^\bot\cap A^\bot) \setminus \Tube(D_\beta), (B^\bot_- \cap A^\bot_- )\setminus \Tube(D_\beta)   , *\big)\ar[r]\ar[d]  &  \Pi_2\big(A^\bot \setminus \Tube(D_\beta), A^\bot_- \setminus \Tube(D_\beta)   , *\big)\ar[d]
\\\Pi_2\big(B^\bot \setminus \Tube(D_\beta), B^\bot_- \setminus \Tube(D_\beta)   , *\big)\ar[r]
              & \Pi_2\big({S'}^\bot \setminus \Tube(D_\beta), {S'}^\bot_- \setminus \Tube(D_\beta)   , *\big).} $$
Indeed the conditions of Corollary~\ref{ref:cor-Brown-Higgins} follow immediately from Lemma~\ref{Lem-inclusion-pi-iso} and Example~\ref{ex-ret-pointed-pair}.

Applying Lemma \ref{lem: topological isomoprhism for braids} and  Example~\ref{ex-ret-pointed-pair} again, we get the following pushout
$$\xymatrix{J \big (\pi_{(1,2)}\big((B^\bot\cap A^\bot) \setminus \Tube(D_\beta) , *\big)\big) \ar[r]\ar[d]  &   J \big (\pi_{(1,2)}\big(A^\bot \setminus \Tube(D_\beta), *\big)\big)\ar[d]
\\  J\big ( \pi_{(1,2)}\big(B^\bot \setminus \Tube(D_\beta)   , *\big)\big)\ar[r]
              & \Pi_2\big({S'}^\bot \setminus \Tube(D_\beta), {S'}^\bot_- \setminus \Tube(D_\beta)   , *\big).}$$
If we compute the fundamental crossed modules appearing, we obtain the pushout on the left, in the category of crossed modules,  where $n$ is the number of strands of $\beta$. Lemma \ref{lem: pimod of a braid} gives the pushout on the right, in the category of $\pi$-modules,
 $$\vcenter{\xymatrix@C=40pt{ J \big ( \M_n \sqcup \M_n\big) \ar[r]^-{J \left ( \langle id, \mathbf{A}_\beta \rangle \right)}\ar[d]_{J\left ( \langle id,id \rangle\right)}  &   J \big ( \M_n\big)\ar[d]
\\  J \big (\M_n)\ar[r]
              & \Pi_2\big(\mathcal{P}_{D_\beta,S'} \big),}} \qquad \textrm{ and } \qquad  \vcenter{\xymatrix@C=40pt{  \M_n \sqcup \M_n \ar[r]^-{ \langle id, \mathbf{A}_\beta \rangle }\ar[d]_{ \langle id,id \rangle}  &    \M_n\ar[d]
\\  \M_n\ar[r]
              & \B(D_\beta).}}  $$ 
Because   $J\colon \boldsymbol{\pi}\mathbf{Mod}\to \mathbf{Crs}$, has a left adjoint $\mathcal{A}\colon 
 \mathbf{Crs}    \to \boldsymbol{\pi}\mathbf{Mod}$, by Lemma~\ref{Lem:def-A}, since $\mathcal{A} \circ J\cong Id_{\boldsymbol{\pi}\mathbf{Mod}}$,   we obtain a canonical isomorphism, $\B(D_\beta) \cong \mathcal{A}\big( \Pi_2\big( \mathcal{P}_{D_\beta,S'}\big)\big)$. 

 By Lemma~\ref{lem:pairs-automorphic}, the crossed module $\mathcal{P}_{D_\beta,S'}$ is automorphic,  Hence we also have an isomorphism, $J\big(\B(D_\beta)\big) \cong  \Pi_2\big( \mathcal{P}_{D_\beta,S'}\big)$. This is
 realised by the composite
$$J(\B(D_\beta)) \xrightarrow[\cong] {}J(\B(D_\beta,S')) \xrightarrow[\cong]{\Upsilon^{D_\beta,S'}} \Pi_2\big( \mathcal{P}_{D_\beta,S'}\big).$$
Given that $\mathcal{P}_{D_\beta,S'}$ is a strong deformation retract of $\mathcal{P}_{D_\beta}$ this gives  that $\Upsilon^D\colon J(\B(D_\beta)) \to \Pi_2\big (\mathcal{P}_{D_\beta}\big)$ is an isomorphism of crossed modules.
\end{proof}

Let $D$ be a welded link diagram. The following diagram commutes, which follows by inspection,
    \[\xymatrix{&  J \big(\B(D) \big)\ \ar[dr]^-{\Upsilon^{D}} \ar[dl]_-{J(\Psi^{D})} \\  J\big(\pi_{(1,2)}\big(\mathbb{R}^4 \setminus \Tube(D) , *\big) \big)\ar[rr]_-{\kappa} && \Pi_2\big(\mathcal{P}_{D}).  }\]   
For the case $D=D_\beta$, where $\beta$ is a welded braid diagram, since $\Upsilon_{D_\beta}\colon J\big( \B(D_\beta\big) \to \Pi_2(\mathcal{P}_{D_\beta})$ is an isomorphism it follows that $\Psi^{D_\beta}\colon \B(D_\beta) \to \pi_{(1,2)}\big(\mathbb{R}^4 \setminus \Tube(D) , *\big)$ is injective. This also holds for general link diagrams.

We hence have the main theorem of this section:
\begin{theorem}
 Let $D$ be a welded knot diagram. The $\pi$-module map  $$\Psi^D\colon \B(D) \to \pi_{(1,2)} (\R^4\setminus \Tube(D),*)$$ is an injection at the level of module groups. This means that $\Psi^D_2\colon B(D) \to \pi_2\big(\R^4 \setminus \Tube(D),*\big)$ is injective. Note we already know that $\Psi^D_1\colon \W(D) \to \pi_1\big(\R^4 \setminus \Tube(D),*\big)$ is an isomorphism, see \cite{satoh2000virtual}.
\end{theorem}

\begin{proof}
    First, we choose a welded braid diagram $\beta$ whose closure, $D_\beta$ is welded equivalent to $D$. Note, that by Theorems~\ref{thm:pi-module-is-invariant}, and Lemma~\ref{lem:invariance-of topological-pi-module}, welded equivalence preserves, up to commuting isomorphisms, both the fundamental \(\pi\)-module \(\B(D)\) and the topological \(\pi\)-module \(\pi_{(1,2)}(\mathbb{R}^4 \setminus \Tube(D))\).  This gives the following commutative diagram,
\[\begin{tikzcd}[column sep=large]
	{\B(D)} & {\B(D_\beta)} \\
	{\pi_{(1,2)}\big(\R^4\setminus \Tube(D), *\big)} & {\pi_{(1,2)}\big(\R^4\setminus \Tube(D_\beta), *\big).}
	\arrow["{\cong}", from=1-1, to=1-2]
	\arrow["{\Psi^D}"', from=1-1, to=2-1]
	\arrow["{\Psi^{D_\beta}}", from=1-2, to=2-2]
	\arrow[swap,"{\cong}", from=2-1, to=2-2]
\end{tikzcd}\]
Given that $\Psi^{D_\beta}$ is injective, it hence follows that so is $\Psi^D$.
\end{proof}

\begin{corollary}
    It follows from the previous result, and the long exact sequence, that, as abelian groups,
    \[\pi_2(\mathbb{R}^4 \setminus \Tube(D)) \cong \pi_2(\R^4_- \setminus \Tube(D)) \oplus B(D).\]
\end{corollary}
\begin{proof}
    To see this, we need only recall the retraction \(P_D: \mathbb{R}^4\setminus \Tube(D) \to \R^4_- \setminus \Tube(D))\), which enforces that the inclusion \(\pi_2(\R^4_- \setminus \Tube(D))) \to \pi_2(\mathbb{R}^4 \setminus \Tube(D))\) is injective, along with the previous result identifying \(\pi_2(\mathcal{P}_D)\) with \(B(D)\):
    \[\begin{tikzcd}[column sep=small]
	{\pi_2(\mathbb{R}^4_-\setminus \Tube(D)) } & {\pi_2\big(\mathbb{R}^4\setminus \Tube(D)\big)} & {\pi_2(\mathcal{P}_D)} & {\pi_1(\mathbb{R}_-^4\setminus \Tube(D))} & \pi_1\big(\mathbb{R}^4\setminus \Tube(D)\big)
	\arrow[hook, "", from=1-1, to=1-2]
	\arrow["", from=1-2, to=1-3]
	\arrow["0", from=1-3, to=1-4]
	\arrow["\cong", from=1-4, to=1-5]. \qedhere
\end{tikzcd}\] 
\end{proof}

\begin{remark}
    Much of the topological discussion to this point can also be considered via the view point of motions of wickets, in the sense of \cite{brendle2010configurationspacesringswickets}. Specifically, one can consider the `wicket' braid group \(wB_n\) as motions of \(\mathbb{R}^3_- \setminus W_n\) , where \(W_n\) denotes a collection of \(n\) unknotted, unlinked embeddings of the interval \(I \hookrightarrow \mathbb{R}^3_-\) with both endpoints on the boundary \(\partial \mathbb{R}^3_- \cong \R^2\). There is then a (surjective) group homomorphism \(q\colon wB_n \to LB_n\), seen on these geometrically by `reflecting' the motion \(\mathbb{R}^3_- \setminus W_n\) to a motion \(\mathbb{R}^3 \setminus U_n\). Importantly, the representation \(\rho_{\pi_1}\) of \(LB_n\) induced by the action of these motions on \(\pi_1\) of the complement, coincides exactly with that of \(LB_n\), i.e. there is an isomorphism (as described previously) \(r\colon \pi_1(\mathbb{R}^3_- \setminus W_n) \to \pi_1(\mathbb{R}^3 \setminus U_n)\) such that the following diagram commutes:
    \[\begin{tikzcd}
     wB_n \ar[d, "q"] \ar[r, "\rho_{\pi_1}"]  & \pi_1(\mathbb{R}^3_- \setminus W_n) \ar[d, "r"] \\ LB_n \ar[r, "\rho_{\pi_1}"'] & \pi_1(\mathbb{R}^3 \setminus U_n). 
    \end{tikzcd}\]
\end{remark}

\subsection{Calculations for Theorems~\ref{thm:pi-module-is-invariant} and~\ref{thm: higher periph is invariant}}\label{appendix: calculations}

In this appendix, we verify the calculations for Theorem~\ref{thm:pi-module-is-invariant}, showing that each Reidemeister move induces an isomorphism of \(\pi\)-modules. Specifically, we wish to prove that the map that equates all generators associated to corresponding arcs outside the move diagram (including those intersecting the boundary) gives an isomorphism of the fundamental \(\pi\)-modules (for the entire diagram). To show this, as noted in Section~\ref{sec-maps-pi-modules-weld-equiv}, we need to verify the following facts for each move:
\begin{enumerate}
    \item Each generator associated to an arc within the move diagram, can be written entirely in terms of generators associated to arcs intersecting the boundary, i.e. the map induced by the inclusion of the move boundary is surjective.
    \item The relations induced between generators associated to arcs intersecting the boundary are equivalent.
\end{enumerate}
Again, for discussion on why these conditions are sufficient, see Section~\ref{sec-maps-pi-modules-weld-equiv}. In the following calculations, in order to make clear when the second condition above is satisfied, we use identical labels for corresponding arcs intersecting the boundary of diagrams, in which case it is obvious that the induced relations between these elements are equivalent. 
Moreover, we verify that each of these isomorphisms fixes the meridian and longitude (up to an appropriate choice of basing) for the proof of Theorem~\ref{thm: higher periph is invariant}. Again, this is shown by expressing the partial longitudes obtained travelling along each strand of the move diagram, in terms of the generators associated to arcs intersecting the boundary, and verifying these expressions are equivalent before and after each move. 
A generating set for classical Reidemeister moves is given in \cite{polyak2010minimal}. 

Note that throughout these appendices, to avoid overly crowded notation and make calculations easier to parse, for an arc \(x\) in a welded link diagram \(D\), we denote the element \([x]\in \W(D)\) simply by \(x\), and likewise the element \(K_x \in B(D)\) by \(X\).

\begin{table}[htbp]
\centering
\begin{NiceTabular}{lcll}[hvlines]
\Block{4-1}{R1.a} & \Block{2-1}{
\begin{tikzpicture}[scale=0.35, line width=1pt, >=stealth]
              \draw[gray, dashed, line width =1](-1,-2) -- (-1,1);
    \draw[gray, dashed, line width =1](-1,1) -- (3,1);
     \draw[gray, dashed, line width =1](3,1) -- (3,-2);
    \draw[gray, dashed, line width =1](3,-2) -- (-1,-2);

    \begin{scope}[xshift = 1.5cm, yshift = -0.5cm]
        \draw [->](-0.5,1.5) -- (-0.5,-1.5) ;
         \node at (-1.1,1) {\small $x$ };
    \end{scope};
         \end{tikzpicture} } & \Block{1-1}{\small{Relations}} & \begin{minipage}{0.1\textwidth}
             {\small \begin{align*} 
             \emptyset
    \end{align*}}
         \end{minipage}  \\ 
 && \Block{1-1}{\small{Longitudes}} & \begin{minipage}{0.1\textwidth}{\small \begin{align*}   
 P_D(x,x)=(1,0)
    \end{align*}}\end{minipage} \\ 
 & \Block{2-1}{ 
   \begin{tikzpicture}[scale=0.4, line width=1pt, >=stealth]
              \draw[gray, dashed, line width =1](-1,-2) -- (-1,1);
    \draw[gray, dashed, line width =1](-1,1) -- (3,1);
     \draw[gray, dashed, line width =1](3,1) -- (3,-2);
    \draw[gray, dashed, line width =1](3,-2) -- (-1,-2);

    \begin{scope}[xshift = 1cm, yshift = -0.5cm]
        \draw (-0.5,1.5) -- (-0.5,0.5) ;
  \draw (-0.5,0.5) .. controls +(0,-0.25) and +(-0.25,0) .. (0.5, -0.5);
  \draw (0.5, -0.5) .. controls +(0.25,0) and +(0,-0.25) .. (1,0);
  \draw[white, line width=10pt] (-0.5,-0.3) -- (0.5,0.6);
  \draw (1,0) .. controls +(0,0.25) and +(0.25,0) .. (0.5,0.5);
  \draw (0.5,0.5) .. controls +(-0.25,0) and +(0,0.25) .. (-0.5,-0.5);
  \draw (-0.5,-0.5) -- (-0.5,-1.5) ;
  \draw [->](-0.5,-0.5) -- (-0.5,-1.5) ;

  \node at (-1.1,1) {\small $x$ };
  \node at (1.5,0) {\small $y$ };
  \node at (-1.1,-1) {\small $z$ };
    \end{scope};

         \end{tikzpicture}
} & \Block{1-1}{\small{Relations}} & \begin{minipage}{0.1\textwidth}
             {\small \begin{align*} 
             (y,Y)&=(y^{-1}xy , y^{-1} \rhd X )=(x,x^{-1}\rhd X) \\
    (z,Z) &= (y, Y+X-y^{-1}\rhd X)=(x,X)
    \end{align*}}
         \end{minipage}  \\ 
 && \Block{1-1}{\small{Longitudes}} & \begin{minipage}{0.1\textwidth}
             {\small \begin{align*} 
             P_D(x,z)  = (1,X)^{-1}(y^{-1},0)(x,X)=(1,0)
    \end{align*}}
         \end{minipage} \\
         \Block{4-1}{R1.b} & \Block{2-1}{
\begin{tikzpicture}[scale=0.35, line width=1pt, >=stealth]
              \draw[gray, dashed, line width =1](-1,-2) -- (-1,1);
    \draw[gray, dashed, line width =1](-1,1) -- (3,1);
     \draw[gray, dashed, line width =1](3,1) -- (3,-2);
    \draw[gray, dashed, line width =1](3,-2) -- (-1,-2);

    \begin{scope}[xshift = 1.5cm, yshift = -0.5cm]
         \draw [<-](-0.5,1.5) -- (-0.5,-1.5) ;
         \node at (-1.1,0.6) {\small $x$ };
    \end{scope};
         \end{tikzpicture} } & \Block{1-1}{\small{Relations}} & \begin{minipage}{0.1\textwidth}
             {\small \begin{align*} 
             \emptyset
    \end{align*}}
         \end{minipage}  \\ 
 && \Block{1-1}{\small{Longitudes}} & \begin{minipage}{0.1\textwidth}{\small \begin{align*}   
 P_D(x,x)=(1,0)
    \end{align*}}\end{minipage} \\
 & \Block{2-1}{ 
   \begin{tikzpicture}[scale=0.4, line width=1pt, >=stealth]
              \draw[gray, dashed, line width =1](-1,-2) -- (-1,1);
    \draw[gray, dashed, line width =1](-1,1) -- (3,1);
     \draw[gray, dashed, line width =1](3,1) -- (3,-2);
    \draw[gray, dashed, line width =1](3,-2) -- (-1,-2);

    \begin{scope}[xshift = 1cm, yshift = -0.5cm]
     \draw[<-] (-0.5,1.5) -- (-0.5,0.5) ;
  \draw (-0.5,0.5) .. controls +(0,-0.25) and +(-0.25,0) .. (0.5, -0.5);
  \draw (0.5, -0.5) .. controls +(0.25,0) and +(0,-0.25) .. (1,0);
  \draw[white, line width=10pt] (-0.5,-0.3) -- (0.5,0.6);
  \draw (1,0) .. controls +(0,0.25) and +(0.25,0) .. (0.5,0.5);
  \draw (0.5,0.5) .. controls +(-0.25,0) and +(0,0.25) .. (-0.5,-0.5);
  \draw (-0.5,-0.5) -- (-0.5,-1.5) ;
  \draw [-](-0.5,-0.5) -- (-0.5,-1.5) ;
  
  \node at (-1.1,1) {\small $x$ };
  \node at (1.5,0) {\small $y$ };
  \node at (-1.1,-1) {\small $z$ };
    \end{scope};

         \end{tikzpicture}
} & \Block{1-1}{\small{Relations}} & \begin{minipage}{0.1\textwidth}
             {\small \begin{align*} 
             (y,Y)&=(z , Z + Y - z^{-1} \rhd Y ) \\
    (x,X) &= (z^{-1}yz, z^{-1} \rhd Y)=(z,Z)
    \end{align*}}
         \end{minipage}  \\ 
 && \Block{1-1}{\small{Longitudes}} & \begin{minipage}{0.1\textwidth}
             {\small \begin{align*} 
             P_D(z,x)=(z,0)^{-1}(y,Y)(1,-Y)=(1,0)
    \end{align*}}
         \end{minipage}  \\
         \Block{4-1}{R2} & \Block{2-1}{ \begin{tikzpicture}[scale=0.5, line width=1pt, >=stealth]
              \draw[gray, dashed, line width =1](-1,-2) -- (-1,1);
    \draw[gray, dashed, line width =1](-1,1) -- (3,1);
     \draw[gray, dashed, line width =1](3,1) -- (3,-2);
    \draw[gray, dashed, line width =1](3,-2) -- (-1,-2);

\begin{scope}[xshift = 0.5cm]
      \draw [->](0,1) -- (0,-2) ;
  \draw [->](1,1) -- (1,-2) ;

  \node at (-0.5,0) {\small $x$ };
  \node at (1.5,0) {\small $y$ };
\end{scope}

         \end{tikzpicture}} & \Block{1-1}{\small{Relations}} & \begin{minipage}{0.1\textwidth}
             {\small \begin{align*} 
             \emptyset
    \end{align*}}
         \end{minipage}  \\ 
 && \Block{1-1}{\small{Longitudes}} & \begin{minipage}{0.1\textwidth}{\small \begin{align*}      
 P_D(x,x) &= (1,0)\\
 P_D(y,y) &= (1,0)
    \end{align*}}\end{minipage} \\ 
 & \Block{2-1}{      \begin{tikzpicture}[scale=0.5, line width=1pt, >=stealth]
              \draw[gray, dashed, line width =1](-1,-2) -- (-1,1);
    \draw[gray, dashed, line width =1](-1,1) -- (3,1);
     \draw[gray, dashed, line width =1](3,1) -- (3,-2);
    \draw[gray, dashed, line width =1](3,-2) -- (-1,-2);

\begin{scope}[xshift = 0.5cm]
  \draw (0,1) -- (1,0) ;

  \draw[white, line width=10pt] (0,0) -- (1,1); 
  \draw (0,0) -- (1,1); 

  \draw (0,0) -- (0,-1);
  \draw (1,0) -- (1,-1);

  \draw [<-](0,-2) -- (1,-1); 
  \draw[white, line width=10pt] (0,-1) -- (1,-2); 
\draw [->](0,-1) -- (1,-2) ;

  \node at (-0.5,0.7) {\small $x_1$ };
  \node at (1.5,0.7) {\small $y_1$ };
  \node at (-0.5,-0.5) {\small $y_2$ };
  \node at (1.5,-0.5) {\small $x_2$ };
  \node at (-0.5,-1.7) {\small $x_3$ };
  \node at (1.5,-1.7) {\small $y_3$ };
\end{scope}

         \end{tikzpicture}
 } & \Block{1-1}{\small{Relations}} & \begin{minipage}{0.1\textwidth}
             {\small \begin{align*}   
             (x_2,X_2)&=(y_1^{-1}x_1y_1, y_1^{-1} \rhd X_1) \\
    (x_3, X_3) &= (y_2x_2y_2^{-1}, y_2 \rhd X_2)= (x_1,X_1) \\
    (y_2, Y_2) &= (y_1, Y_1 + X_1 - y_1^{-1} \rhd X_1) \\
    (y_3, Y_3) &= (y_2, Y_2 + X_2 - y_2 \rhd X_2) =(y_1,Y_1)
    \end{align*}}
         \end{minipage}  \\ 
 && \Block{1-1}{\small{Longitudes}} & \begin{minipage}{0.1\textwidth}
             {\small \begin{align*}         
             P_D(x_1,x_3)&=(y_2,0)(x_2,X_2)^{-1}(y_1,0)^{-1}(x_1,X_1)\\ &= (y_1x_2^{-1}y_1^{-1}x_1,\ -x_1^{-1}y_1x_2 \rhd X_2 + X_1) = (1,0)\\
    P_D(y_1,y_3)&=(1,y_2 \rhd X_2)(1,X_1)^{-1}=(1,0).
    \end{align*}}
         \end{minipage} \\
         \Block{4-1}{R3} & \Block{2-1}{        \begin{tikzpicture}[scale=0.6, line width=1pt, >=stealth]
              \draw[gray, dashed, line width =1](-1,-2) -- (-1,1);
    \draw[gray, dashed, line width =1](-1,1) -- (3,1);
     \draw[gray, dashed, line width =1](3,1) -- (3,-2);
    \draw[gray, dashed, line width =1](3,-2) -- (-1,-2);

     \draw [<-] (0,1) -- (0,0) ;
  \draw [<-] (2,1) -- (1,0) ;
  
  \draw (2, 0) -- (2, -1);

  \draw[white, line width=10pt] (2,0) -- (1,1); 
  \draw (2,0) -- (1,1); 

  \draw (0,0) -- (1,-1);
  \draw[white, line width=10pt] (1, 0) -- (0, -1);
  \draw (1,0) -- (0,-1);

  \draw [-](2,-2) -- (1,-1); 
  \draw[white, line width=10pt] (2,-1) -- (1,-2); 
\draw [-](0,-1) -- (0,-2) ;
\draw [->] (2,-1) -- (1, -2);

  \node at (-0.3,1.3) {\small $x_3$ };
  \node at (0.9,1.3) {\small $y_1$ };
  \node at (2.3,1.3) {\small $z_3$ };

  \node at (-0.3,-2.3) {\small $z_1$ };
  \node at (0.9,-2.3) {\small $y_3$ };
  \node at (2.3,-2.3) {\small $x_1$ };

   \node at (0.7,0.2) {\small $z_2$ };
  \node at (2.4,-0.5) {\small $y_2$ };
  \node at (1.3,-0.8) {\small $x_2$ };
         \end{tikzpicture}} & \Block{1-1}{\small{Relations}} & \begin{minipage}{0.1\textwidth}
             {\small \begin{align*} \big(x_2,X_2\big) &= \big(y_2x_1y_2^{-1}, y_2 \rhd X_1\big)= \big(y_1x_1y_1^{-1}, y_1 \rhd X_1\big) \\
        \big(x_3,X_3\big) &= \big(z_1^{-1}x_2z_1, z_1^{-1} \rhd X_2\big) = \big(z_1^{-1}y_1x_1y_1^{-1}z_1, z_1^{-1}y_1 \rhd X_1\big) \\
        \big(y_2,Y_2\big) &= \big(y_1, Y_1 + Z_2 - y_1^{-1} \rhd Z_2\big) = \big(y_1, Y_1 + Z_2 - y_1^{-1} \rhd Z_2\big) \\
        \big(y_3, Y_3\big) &= \big(y_2, Y_2 + X_1 - y_2 \rhd X_1\big) \\
        &= \big(y_1, Y_1 + Z_1 - z_1^{-1} y_1 \rhd X_1 - y_1^{-1} \rhd (Z_1  - z_1^{-1} y_1 \rhd X_1)  \big) \\
        \big(z_2, Z_2\big) &= \big(z_1, Z_1 + X_2 - z_1^{-1} \rhd X_2\big)= \big(z_1, Z_1 + y_1 \rhd X_1 - z_1^{-1} y_1 \rhd X_1\big) \\
        \big(z_3, Z_3\big) &= \big(y_1^{-1}z_2y_1, y_1^{-1} \rhd Z_2\big) \\ &= \big(y_1^{-1}z_1y_1, y_1^{-1} \rhd Z_1 +  X_1 - y_1^{-1} z_1^{-1} y_1 \rhd X_1)\big)
    \end{align*}}
         \end{minipage}  \\ 
 && \Block{1-1}{\small{Longitudes}} & \begin{minipage}{0.1\textwidth}{\small \begin{align*}
         P_D(x_1,x_3)&=(z_2,0)^{-1}(x_2,X_2)(y_2,0)(x_1,X_1)^{-1}=(z_1^{-1}y_1,0) \\
         P_D(y_1,y_3)&=(1,y_2 \rhd X_1)(1,Z_2)^{-1} = (1,z_1^{-1} y_1 \rhd X_1-Z_1  ) \\
         P_D(z_1,z_3)&=(y_1,0)^{-1}(z_2,Z_2)(1,X_2)^{-1} = (y_1^{-1}z_1,Z_1  - z_1^{-1} y_1 \rhd X_1)
    \end{align*}}\end{minipage} \\ 
 & \Block{2-1}{ \begin{tikzpicture}[scale=0.6, line width=1pt, >=stealth]
              \draw[gray, dashed, line width =1](-1,-2) -- (-1,1);
    \draw[gray, dashed, line width =1](-1,1) -- (3,1);
     \draw[gray, dashed, line width =1](3,1) -- (3,-2);
    \draw[gray, dashed, line width =1](3,-2) -- (-1,-2);

     \draw [<-] (0,1) -- (1,0) ;
  \draw [<-] (2,1) -- (2,0) ;
   \draw (1,0) -- (2,-1);
  \draw[white, line width=10pt] (2, 0) -- (1, -1);
  \draw (2, 0) -- (1, -1);

  \draw[white, line width=10pt] (0,0) -- (1,1); 
  \draw (0,0) -- (1,1); 

  \draw (0,0) -- (0,-1);

  \draw [-] (2,-1) -- (2, -2);

  \draw [-](0,-2) -- (1,-1); 
  \draw[white, line width=10pt] (0,-1) -- (1,-2); 
\draw [->](0,-1) -- (1,-2) ;

  \node at (-0.3,1.3) {\small $x_3$ };
  \node at (0.9,1.3) {\small $y_1$ };
  \node at (2.3,1.3) {\small $z_3$ };

  \node at (-0.3,-2.3) {\small $z_1$ };
  \node at (0.9,-2.3) {\small $y_3$ };
  \node at (2.3,-2.3) {\small $x_1$ };

   \node at (0.7,-0.8) {\small $z_2$ };
  \node at (-0.5,-0.5) {\small $y_2$ };
  \node at (1.35,0.2) {\small $x_2$ };
         \end{tikzpicture}} & \Block{1-1}{\small{Relations}} & \begin{minipage}{0.1\textwidth}
             {\small \begin{align*} 
             (x_2,X_2) &= (z_2^{-1}x_1z_2, z_2^{-1} \rhd X_1) =  (y_1^{-1}z_1^{-1}y_1x_1y_1^{-1}z_1y_1, y_1^{-1}z_1^{-1}y_1\rhd X_1) \\
    (x_3,X_3) &= (y_1x_2y_1^{-1}, y_1 \rhd X_2) = (z_1^{-1}y_1x_1y_1^{-1}z_1, z_1^{-1}y_1\rhd X_1) \\
    (y_2,Y_2) &= (y_1, Y_1 + X_2 - y_1 \rhd X_2) \\ &= (y_1, Y_1 + y_1^{-1}z_1^{-1}y_1\rhd X_1 - z_1^{-1}y_1\rhd X_1) \\
    (y_3, Y_3) &= (y_2, Y_2 + Z_1 - y_2^{-1} \rhd Z_1) \\
    &= (y_1, Y_1 + y_1^{-1}z_1^{-1}y_1\rhd X_1 - z_1^{-1}y_1\rhd X_1 + Z_1 - y_1^{-1} \rhd Z_1) \\
    (z_2, Z_2) &= (y_2^{-1}z_1y_2, y_2^{-1} \rhd Z_1) = (y_1^{-1}z_1y_1, y_1^{-1} \rhd Z_1) \\
    (z_3, Z_3) &= (z_2, Z_2 + X_1 - z_2^{-1} \rhd X_1) \\
    &= (y_1^{-1}z_1y_1, y_1^{-1} \rhd Z_1+ X_1 - y_1^{-1}z_1^{-1}y_1 \rhd X_1)
    \end{align*}}
         \end{minipage}  \\ 
 && \Block{1-1}{\small{Longitudes}} & \begin{minipage}{0.1\textwidth}
             {\small \begin{align*} 
              P_D(x_1,x_3)&= (y_1,0)(x_2,X_2)^{-1}(z_2,0)^{-1}(x_1,X_1)=(z_1^{-1}y_1,0)\\
         P_D(y_1,y_3)&= (1,Z_1)^{-1}(1,y_1 \rhd X_2)=(1,-Z_1+z_1^{-1}y_1\rhd X_1)\\
         P_D(z_1,z_3)&= (1,X_1)^{-1}(y_2,0)^{-1}(z_1,Z_1)=(y_1^{-1}z_1,-z_1^{-1}y_1\rhd X_1 + Z_1)
    \end{align*}}
         \end{minipage}   \\ 
\end{NiceTabular}
\caption{Classical Reidemeister moves}
\label{calculations}
\end{table}

\subsubsection{Welded Moves}

Since each welded crossing is assigned trivial relations, the conditions are immediately satisfied, and the partial longitudes are trivial for each strand.

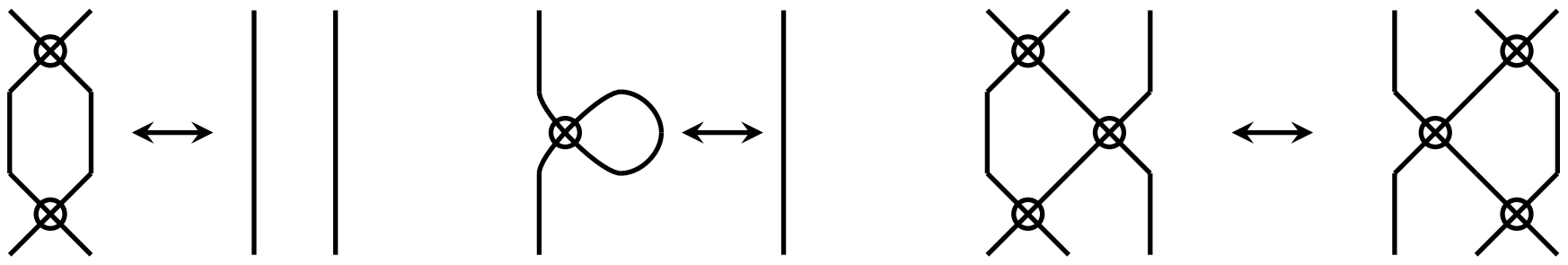
\begin{figure}[h!]
    \centering

\begin{tikzpicture}[scale=0.6, line width=1pt, >=stealth]

\begin{scope}

\begin{scope}[xshift=0cm]
 
  \draw (0,1) -- (1,0) ;
  
  \draw (0,0) -- (1,1); 

  \draw (0,0) -- (0,-1);
  \draw (1,0) -- (1,-1);

  \draw [-](0,-2) -- (1,-1); 
\draw [-](0,-1) -- (1,-2) ;

  \node at (-0.1,1.1) {\small };
  \node at (1.1,1.1) {\small };  

  \draw[black, line width =1](0.5,0.5) circle (5pt);
  \draw[black, line width =1](0.5,-1.5) circle (5pt);

  \draw [<->] (1.5,-0.5) -- (2.5,-0.5);

\end{scope}

\begin{scope}[xshift=3cm]
  
  \draw (0,1) -- (0,-2); 
  \draw (1,1) -- (1,-2) ;

\end{scope}

\end{scope}

\begin{scope}[xshift=7cm,yshift=-0.5cm]
 
  \draw (-0.5,1.5) -- (-0.5,0.5) ;
  \draw (-0.5,0.5) .. controls +(0,-0.25) and +(-0.25,0) .. (0.5, -0.5);
  \draw (0.5, -0.5) .. controls +(0.25,0) and +(0,-0.25) .. (1,0);
  \draw (1,0) .. controls +(0,0.25) and +(0.25,0) .. (0.5,0.5);
  \draw (0.5,0.5) .. controls +(-0.25,0) and +(0,0.25) .. (-0.5,-0.5);
  \draw (-0.5,-0.5) -- (-0.5,-1.5) ;
  
\draw[black, line width =1](-0.18,0) circle (5pt);
   
 \draw (2.5,1.5) -- (2.5,-1.5);

  \node at (-0.1,1.1) {\small };
  \node at (1.1,1.1) {\small };  

  \draw [<->] (1.25,0) -- (2.25,0);
  
\end{scope}

\begin{scope}[xshift=12cm, yshift=0cm]

\begin{scope}[xshift=0cm]
 
  \draw (0,1) -- (1,0) ;
  \draw (2,1) -- (2,0) ;
  
  \draw (2, 0) -- (1, -1);

  \draw (0,0) -- (1,1); 

  \draw (0,0) -- (0,-1);
  
  \draw (1,0) -- (2,-1);

  \draw [-] (2,-1) -- (2, -2);
  
  \draw [-](0,-2) -- (1,-1); 
\draw [-](0,-1) -- (1,-2) ;

  \node at (-0.1,1.1) {\small };
  \node at (1.1,1.1) {\small };  

   \draw [<->] (3,-0.5) -- (4,-0.5);

   \draw[black, line width =1](0.5,0.5) circle (5pt);
   \draw[black, line width =1](1.5,-0.5) circle (5pt);
   \draw[black, line width =1](0.5,-1.5) circle (5pt);

\end{scope}

\begin{scope}[xshift=5cm]
 
  \draw (0,1) -- (0,0) ;
  \draw (2,1) -- (1,0) ;
  
  \draw (2, 0) -- (2, -1);

  \draw (2,0) -- (1,1); 

  \draw (0,0) -- (1,-1);
  
  \draw (1,0) -- (0,-1);

  \draw [-](2,-2) -- (1,-1); 

\draw [-](0,-1) -- (0,-2) ;
\draw  (2,-1) -- (1, -2);

  \node at (-0.1,1.1) {\small };
  \node at (1.1,1.1) {\small };  

  \draw[black, line width =1](1.5,0.5) circle (5pt);
   \draw[black, line width =1](0.5,-0.5) circle (5pt);
   \draw[black, line width =1](1.5,-1.5) circle (5pt);

\end{scope}

\end{scope}

\end{tikzpicture}

    \caption{Welded Moves}
    \label{fig:Appendix weldedmoves}
\end{figure}

\subsubsection{Mixed Moves} 

We now see that again, by an appropriate sequence of mixed moves and R\(2\) moves, we can generate all possible combinations of orientations on the diagrams once have the move for one specific orientation. However, it is not clear that we can generate the mixed move with a negative classical crossing from that with a positive crossing, (and vice-versa) so we provide the isomorphisms and calculations for both cases. 

\begin{table}[htbp]
\centering
\begin{NiceTabular}{lcll}[hvlines]
\Block{4-1}{mR.a} & \Block{2-1}{              \begin{tikzpicture}[scale=0.6, line width=1pt, >=stealth]
              \draw[gray, dashed, line width =1](-1,-2) -- (-1,1);
    \draw[gray, dashed, line width =1](-1,1) -- (3,1);
     \draw[gray, dashed, line width =1](3,1) -- (3,-2);
    \draw[gray, dashed, line width =1](3,-2) -- (-1,-2);

    \begin{scope}[xshift=0cm]
 
  \draw [<-] (0,1) -- (1,0) ;
  \draw [<-] (2,1) -- (2,0) ;
  
  \draw (2, 0) -- (1, -1);

  \draw (0,0) -- (1,1); 

  \draw (0,0) -- (0,-1);

 \draw[white, line width=6pt] (1,0) -- (2,-1);
  
  \draw (1,0) -- (2,-1);

  \draw [-] (2,-1) -- (2, -2);
  
  \draw [-](0,-2) -- (1,-1); 
\draw [->](0,-1) -- (1,-2) ;

  \node at (-0.1,1.1) {\small };
  \node at (1.1,1.1) {\small };

   \draw[black, line width =1](0.5,0.5) circle (5pt);
   
   \draw[black, line width =1](0.5,-1.5) circle (5pt);

\node at (-0.3,1.3) {\small $x_3$ };
  \node at (0.9,1.3) {\small $y_1$ };
  \node at (2.3,1.3) {\small $z_3$ };

  \node at (-0.3,-2.3) {\small $z_1$ };
  \node at (0.9,-2.3) {\small $y_3$ };
  \node at (2.3,-2.3) {\small $x_1$ };

   \node at (0.7,-0.8) {\small $z_2$ };
  \node at (-0.5,-0.5) {\small $y_2$ };
  \node at (1.35,0.2) {\small $x_2$ };
  
\end{scope}

         \end{tikzpicture}} & \Block{1-1}{\small{Relations}} & \begin{minipage}{0.1\textwidth}
             {\small \begin{align*} 
              (x_2,X_2) &= (x_1, X_1 + Z_2 - x_1 \rhd Z_2)=  (x_1, X_1 + Z_1 - x_1 \rhd Z_1) \\
    (x_3,X_3) &= (x_2, X_2) =  (x_1, X_1 + Z_1 - x_1 \rhd Z_1) \\
    (y_2,Y_2) &= (y_1, Y_1) \\
    (y_3, Y_3) &= (y_2, Y_2)=(y_1,Y_1) \\
    (z_2, Z_2) &= (z_1, Z_1) \\
    (z_3, Z_3) &= (x_1z_2x_1^{-1}, x_1 \rhd Z_2) = (x_1z_1x_1^{-1}, x_1 \rhd Z_1)
    \end{align*}}
         \end{minipage}  \\ 
 && \Block{1-1}{\small{Longitudes}} & \begin{minipage}{0.1\textwidth}{\small \begin{align*}      
    P_{D}(x_1,x_3)&=(1,0)(1, x_1 \rhd Z_2)  = (1,Z_3)\\
    P_{D}(y_1,y_3)&=(1,0)\\
    P_{D}(z_1,z_3)&=(x_1,0)(z_2,Z_2)^{-1}(1,0) = (x_1z_1^{-1},-z_1 \rhd Z_1)
    \end{align*}}\end{minipage} \\ 
 & \Block{2-1}{             \begin{tikzpicture}[scale=0.6, line width=1pt, >=stealth]
              \draw[gray, dashed, line width =1](-1,-2) -- (-1,1);
    \draw[gray, dashed, line width =1](-1,1) -- (3,1);
     \draw[gray, dashed, line width =1](3,1) -- (3,-2);
    \draw[gray, dashed, line width =1](3,-2) -- (-1,-2);

\begin{scope}[xshift=0cm]
 
  \draw [<-] (0,1) -- (0,0) ;
  \draw [<-] (2,1) -- (1,0) ;
  
  \draw (2, 0) -- (2, -1);
  \draw (1,0) -- (0,-1);
  \draw (2,0) -- (1,1); 
 \draw[white, line width=6pt] (0,0) -- (1,-1);

  \draw (0,0) -- (1,-1);

  \draw [-](2,-2) -- (1,-1); 

\draw [-](0,-1) -- (0,-2) ;
\draw  [->](2,-1) -- (1, -2);

  \node at (-0.1,1.1) {\small };
  \node at (1.1,1.1) {\small };  

  \draw[black, line width =1](1.5,0.5) circle (5pt);
   
   \draw[black, line width =1](1.5,-1.5) circle (5pt);

    \node at (-0.3,1.3) {\small $x_3$ };
  \node at (0.9,1.3) {\small $y_1$ };
  \node at (2.3,1.3) {\small $z_3$ };

  \node at (-0.3,-2.3) {\small $z_1$ };
  \node at (0.9,-2.3) {\small $y_3$ };
  \node at (2.3,-2.3) {\small $x_1$ };

   \node at (0.7,0.1) {\small $z_2$ };
  \node at (2.4,-0.5) {\small $y_2$ };
  \node at (1.3,-0.8) {\small $x_2$ };

\end{scope}

         \end{tikzpicture} } & \Block{1-1}{\small{Relations}} & \begin{minipage}{0.1\textwidth}
             {\small \begin{align*}
              (x_2,X_2) &= (x_1, X_1) \\
    (x_3,X_3) &= (x_2, X_2 + Z_1 - x_2 \rhd Z_1)= (x_1, X_1 + Z_1 - x_1 \rhd Z_1) \\
    (y_2,Y_2) &= (y_1, Y_1) \\
    (y_3, Y_3) &= (y_2, Y_2) = (y_1, Y_1) \\
    (z_2, Z_2) &= (x_2z_1x_2^{-1}, x_2 \rhd Z_1) = (x_1z_1x_1^{-1}, x_1 \rhd Z_1) \\
    (z_3, Z_3) &= (z_2, Z_2) = (x_1z_1x_1^{-1}, x_1 \rhd Z_1)
    \end{align*}}
         \end{minipage}  \\ 
 && \Block{1-1}{\small{Longitudes}} & \begin{minipage}{0.1\textwidth}
             {\small \begin{align*} 
               P_{D}(x_1,x_3)&= (1,x_2 \rhd Z_1)(1,0) = (1,Z_3) \\
                 P_{D}(y_1,y_3)&=(1,0)\\
    P_{D}(z_1,z_3)&=(1,0)(x_2,0)(z_1,Z_1)^{-1} = (x_1z_1^{-1},-z_1 \rhd Z_1)
    \end{align*}}
         \end{minipage}  \\
         \Block{4-1}{mR.b} & \Block{2-1}{              \begin{tikzpicture}[scale=0.6, line width=1pt, >=stealth]
              \draw[gray, dashed, line width =1](-1,-2) -- (-1,1);
    \draw[gray, dashed, line width =1](-1,1) -- (3,1);
     \draw[gray, dashed, line width =1](3,1) -- (3,-2);
    \draw[gray, dashed, line width =1](3,-2) -- (-1,-2);

\begin{scope}[xshift=0cm]
 
  \draw [<-] (0,1) -- (1,0) ;
  \draw [<-] (2,1) -- (2,0) ;

\draw (1,0) -- (2,-1);
  \draw (0,0) -- (1,1); 
\draw[white, line width=6pt] (2,0) -- (1,-1);
\draw (2, 0) -- (1, -1);

  \draw (0,0) -- (0,-1);

  \draw [-] (2,-1) -- (2, -2);
  
  \draw [-](0,-2) -- (1,-1); 
\draw [->](0,-1) -- (1,-2) ;

  \node at (-0.1,1.1) {\small };
  \node at (1.1,1.1) {\small };

   \draw[black, line width =1](0.5,0.5) circle (5pt);
  
   \draw[black, line width =1](0.5,-1.5) circle (5pt);

\node at (-0.3,1.3) {\small $x_3$ };
  \node at (0.9,1.3) {\small $y_1$ };
  \node at (2.3,1.3) {\small $z_3$ };

  \node at (-0.3,-2.3) {\small $z_1$ };
  \node at (0.9,-2.3) {\small $y_3$ };
  \node at (2.3,-2.3) {\small $x_1$ };

   \node at (0.7,-0.8) {\small $z_2$ };
  \node at (-0.5,-0.5) {\small $y_2$ };
  \node at (1.35,0.2) {\small $x_2$ };
  
\end{scope}

         \end{tikzpicture}} & \Block{1-1}{\small{Relations}} & \begin{minipage}{0.1\textwidth}
             {\small \begin{align*} 
              (x_2,X_2) &= (z_2^{-1}x_1z_2, z_2^{-1} \rhd X_1)= (z_1^{-1}x_1z_1, z_1^{-1} \rhd X_1)\\
    (x_3,X_3) &= (x_2, X_2)=(z_1^{-1}x_1z_1, z_1^{-1} \rhd X_1) \\
    (y_2,Y_2) &= (y_1, Y_1) \\
    (y_3, Y_3) &= (y_2, Y_2)= (y_1, Y_1) \\
    (z_2, Z_2) &= (z_1, Z_1 ) \\
    (z_3, Z_3) &= (z_2, Z_2 + X_1 - z_2^{-1} \rhd X_1) = (z_1, Z_1 + X_1 - z_1^{-1} \rhd X_1) 
    \end{align*}}
         \end{minipage}  \\ 
 && \Block{1-1}{\small{Longitudes}} & \begin{minipage}{0.1\textwidth}{\small \begin{align*}      
    P_{D}(x_1,x_3)&= (1,0)(z_2,0)^{-1}(x_1,X_1) = (z_1^{-1}x_1,X_1)\\
    P_{D}(y_1,y_3)&=(1,0)\\
    P_{D}(z_1,z_3)&= (1,X_1)^{-1}(1,0)= (1,-X_1)
    \end{align*}}\end{minipage} \\ 
 & \Block{2-1}{             \begin{tikzpicture}[scale=0.6, line width=1pt, >=stealth]
              \draw[gray, dashed, line width =1](-1,-2) -- (-1,1);
    \draw[gray, dashed, line width =1](-1,1) -- (3,1);
     \draw[gray, dashed, line width =1](3,1) -- (3,-2);
    \draw[gray, dashed, line width =1](3,-2) -- (-1,-2);

\begin{scope}[xshift=0cm]
 
 \draw [<-] (0,1) -- (0,0) ;
  \draw [<-] (2,1) -- (1,0) ;
  
  \draw (2, 0) -- (2, -1);

  \draw (2,0) -- (1,1); 

  \draw (0,0) -- (1,-1);
  \draw[white, line width=6pt] (1,0) -- (0,-1);
  \draw (1,0) -- (0,-1);

  \draw [-](2,-2) -- (1,-1); 

\draw [-](0,-1) -- (0,-2) ;
\draw  [->] (2,-1) -- (1, -2);

  \node at (-0.1,1.1) {\small };
  \node at (1.1,1.1) {\small };  

  \draw[black, line width =1](1.5,0.5) circle (5pt);
   
   \draw[black, line width =1](1.5,-1.5) circle (5pt);

    \node at (-0.3,1.3) {\small $x_3$ };
  \node at (0.9,1.3) {\small $y_1$ };
  \node at (2.3,1.3) {\small $z_3$ };

  \node at (-0.3,-2.3) {\small $z_1$ };
  \node at (0.9,-2.3) {\small $y_3$ };
  \node at (2.3,-2.3) {\small $x_1$ };

   \node at (0.7,0.1) {\small $z_2$ };
  \node at (2.4,-0.5) {\small $y_2$ };
  \node at (1.3,-0.8) {\small $x_2$ };

\end{scope}

         \end{tikzpicture} } & \Block{1-1}{\small{Relations}} & \begin{minipage}{0.1\textwidth}
             {\small \begin{align*}
             (x_2,X_2) &= (x_1, X_1) \\
    (x_3,X_3) &= (z_1^{-1}x_2z_1, z_1^{-1} \rhd X_2) = (z_1^{-1}x_1z_1, z_1^{-1} \rhd X_1) \\
    (y_2,Y_2) &= (y_1, Y_1) \\
    (y_3, Y_3) &= (y_2, Y_2 )= (y_1, Y_1) \\
    (z_2, Z_2) &= (z_1, Z_1 + X_2 - z_1^{-1} \rhd X_2) = (z_1, Z_1 + X_1 - z_1^{-1} \rhd X_1)  \\
    (z_3, Z_3) &= (z_2, Z_2 ) = (z_1, Z_1 + X_1 - z_1^{-1} \rhd X_1)     \end{align*}}
         \end{minipage}  \\ 
 && \Block{1-1}{\small{Longitudes}} & \begin{minipage}{0.1\textwidth}
             {\small \begin{align*} 
               P_{D}(x_1,x_3)&= (z_1,0)^{-1}(x_2,X_2)(1,0) = (z_1^{-1}x_1,X_1)\\
    P_{D}(y_1,y_3)&=(1,0)\\
    P_{D}(z_1,z_3)&= (1,0)(1,X_2)^{-1}= (1,-X_1)
    \end{align*}}
         \end{minipage} \\
\end{NiceTabular}
\caption{Mixed moves}
%\label{calculations}
\end{table}

\subsubsection{Over-passing Forbidden Moves}

\begin{figure}[h!]
    \centering
    
\begin{tikzpicture}[scale=0.5, line width=0.9pt, >=stealth]

\draw [<-](0,1) -- (1,0) ;
  \draw[white, line width=6pt] (1,1) -- (0,0);
  \draw [<-](2,1) -- (2,0) ;
  
  \draw (2, 0) -- (1, -1);

  \draw [->](0,0) -- (1,1); 

  \draw (0,0) -- (0,-1);
  
  \draw (1,0) -- (2,-1);

  \draw [-] (2,-1) -- (2, -2);
  
  \draw [-](0,-2) -- (1,-1); 
  \draw[white, line width=6pt] (0,-1) -- (1,-2);
\draw [-](0,-1) -- (1,-2) ;

  \node at (-0.1,1.1) {\small };
  \node at (1.1,1.1) {\small };  

   \draw [->] (3,-0.5) -- (4,-0.5);
   \node at (3.4,0) {\scriptsize R2};

   \draw[black, line width =1](1.5,-0.5) circle (5pt);

   \begin{scope}[xshift=5cm]
       \draw [<-](0,1) -- (1,0) ;
  \draw[white, line width=6pt] (1,1) -- (0,0);
  \draw [<-](3,1) -- (2,0) ;
  
  \draw (2, 0) -- (1, -1);

  \draw [->](0,0) -- (1,1); 

  \draw (0,0) -- (0,-1);
  
  \draw (1,0) -- (2,-1);

  \draw [-] (2,-1) -- (3, -2);
  
  \draw [-](0,-2) -- (1,-1); 
  \draw[white, line width=6pt] (0,-1) -- (1,-2);
\draw [-](0,-1) .. controls +(0,-0.25) and +(-0.25,0) ..  (1.25,-1.75) ;
\draw[white, line width=6pt] (2,-2) -- (3,-1);
\draw [-](2,-2) -- (3,-1);
\draw[white, line width=6pt] (3,-1) -- (3,0);
\draw [-](3,-1) -- (3,0);
\draw[white, line width=6pt] (3,0) -- (2.25,0.75);
\draw [-] (3,0) -- (2.25,0.75);
\draw [-] (2.25,0.75) .. controls +(-0.25,0.25) and +(-0.25,0.25) ..  (1.75,0.25);
\draw[white, line width=6pt] (1.75,0.25) -- (2.25,-0.25);
\draw [-] (1.75,0.25) -- (2.25,-0.25);
\draw [->]  (2.25,-0.25) -- (2.25,-0.75);
\draw[white, line width=6pt] (2.26,-0.7) .. controls +(0,-0.25) and +(0.5,0) .. (1.25,-1.75);
\draw [-]  (2.26,-0.7) .. controls +(0,-0.25) and +(0.5,0) .. (1.25,-1.75);

  \node at (-0.1,1.1) {\small };
  \node at (1.1,1.1) {\small };  

   \draw [->] (3.5,-0.5) -- (4.5,-0.5);
\node at (3.9,0) {\scriptsize F1a};
   
   \draw[black, line width =1](1.5,-0.5) circle (5pt);
   \end{scope}

   \begin{scope}[xshift=10cm]
       \draw [<-](0,1) -- (1,0) ;
  \draw[white, line width=6pt] (1,1) -- (0,0);
  \draw [<-](3,1) -- (2,0) ;
  
  \draw (2, 0) -- (1, -1);

  \draw [->](0,0) -- (1,1); 

  \draw (0,0) -- (0,-1);
  
  \draw (1,0) -- (2,-1);

  \draw [-] (2,-1) -- (3, -2);
  
  \draw [-](0,-2) -- (1,-1); 
  \draw[white, line width=6pt] (0,-1) -- (1,-2);
\draw [-](0,-1) .. controls +(0,-0.25) and +(-0.4,-0.25) ..  (1.25,-1.75) ;
\draw[white, line width=6pt] (2,-2) -- (3,-1);
\draw [-](2,-2) -- (3,-1);
\draw[white, line width=6pt] (3,-1) -- (3,0);
\draw [-](3,-1) -- (3,0);
\draw[white, line width=6pt] (3,0) -- (2.25,0.75);
\draw [-] (3,0) -- (2.25,0.75);
\draw [-] (2.25,0.75) .. controls +(-0.25,0.25) and +(0.25,0.25) ..  (1.25,0.25);
\draw[white, line width=6pt] (1.25,0.25) -- (0.75,-0.25);
\draw [-] (1.25,0.25) -- (0.75,-0.25);
\draw [->]  (0.75,-0.25) -- (0.75,-0.75);
\draw[white, line width=6pt] (0.75,-0.73) .. controls +(0,-0.25) and +(0.5,0) .. (1.25,-1.75);
\draw [-]  (0.75,-0.73) .. controls +(0,-0.25) and +(0.25,0.25) .. (1.25,-1.75);

  \node at (-0.1,1.1) {\small };
  \node at (1.1,1.1) {\small };  

   \draw [->] (3.5,-0.5) -- (4.5,-0.5);
\node at (3.9,0) {\scriptsize R2};
   
   \draw[black, line width =1](1.5,-0.5) circle (5pt);
   \end{scope}

   \begin{scope}[xshift=15cm]

        \draw [<-](0,1) -- (0,0) ;
  \draw [<-](2,1) -- (1,0) ;
  
  \draw (2, 0) -- (2, -1);

  \draw[white, line width=6pt] (1,1) -- (2,0);

  \draw [->](2,0) -- (1,1); 

  \draw (0,0) -- (1,-1);
  
  \draw (1,0) -- (0,-1);

  \draw [-](2,-2) -- (1,-1); 
  \draw[white, line width=6pt] (2,-1) -- (1,-2);

\draw [-](0,-1) -- (0,-2) ;
\draw  (2,-1) -- (1, -2);

  \node at (-0.1,1.1) {\small };
  \node at (1.1,1.1) {\small };

   \draw[black, line width =1](0.5,-0.5) circle (5pt);

   \end{scope}
    
\end{tikzpicture}
    \caption{Generating other orientations of Forbidden moves  using F1a}
    \label{fig:Mixedgenset}
\end{figure}
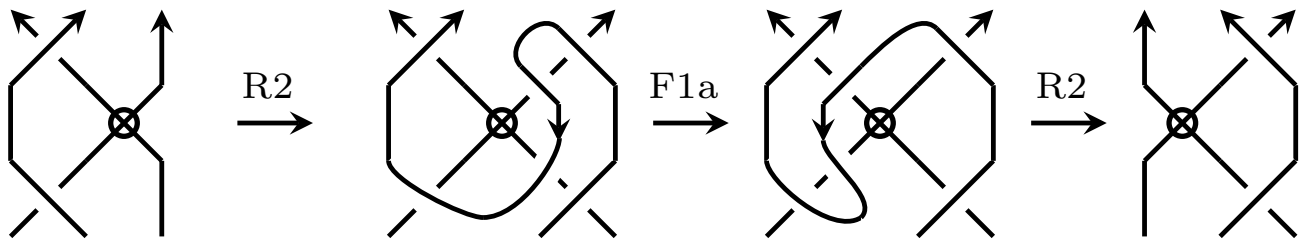

Finally, we see that, again, we can generate all possible orientations of the over-passing forbidden move from the one checked here, via the process depicted in Figure \ref{fig:Mixedgenset}.

\begin{table}[htbp]
\centering
\begin{NiceTabular}{lcll}[hvlines]
\Block{4-1}{OF} & \Block{2-1}{        \begin{tikzpicture}[scale=0.6, line width=1pt, >=stealth]
              \draw[gray, dashed, line width =1](-1,-2) -- (-1,1);
    \draw[gray, dashed, line width =1](-1,1) -- (3,1);
     \draw[gray, dashed, line width =1](3,1) -- (3,-2);
    \draw[gray, dashed, line width =1](3,-2) -- (-1,-2);

\begin{scope}[xshift=0cm]
 
 \draw [<-](0,1) -- (1,0) ;
  \draw[white, line width=6pt] (1,1) -- (0,0);
  \draw [<-](2,1) -- (2,0) ;
  
  \draw (2, 0) -- (1, -1);

  \draw [-](0,0) -- (1,1); 

  \draw (0,0) -- (0,-1);
  
  \draw (1,0) -- (2,-1);

  \draw [-] (2,-1) -- (2, -2);
  
  \draw [-](0,-2) -- (1,-1); 
  \draw[white, line width=6pt] (0,-1) -- (1,-2);
\draw [->](0,-1) -- (1,-2) ;

  \node at (-0.1,1.1) {\small };
  \node at (1.1,1.1) {\small };

   \draw[black, line width =1](1.5,-0.5) circle (5pt);

\node at (-0.3,1.3) {\small $x_3$ };
  \node at (0.9,1.3) {\small $y_1$ };
  \node at (2.3,1.3) {\small $z_3$ };

  \node at (-0.3,-2.3) {\small $z_1$ };
  \node at (0.9,-2.3) {\small $y_3$ };
  \node at (2.3,-2.3) {\small $x_1$ };

   \node at (0.7,-0.8) {\small $z_2$ };
  \node at (-0.5,-0.5) {\small $y_2$ };
  \node at (1.35,0.2) {\small $x_2$ };
  
\end{scope}

         \end{tikzpicture}} & \Block{1-1}{\small{Relations}} & \begin{minipage}{0.1\textwidth}
             {\small \begin{align*} 
             (x_2,X_2) &= (x_1, X_1) \\
    (x_3,X_3) &= (y_1x_2y_1^{-1}, y_1 \rhd X_2) = (y_1x_1y_1^{-1}, y_1 \rhd X_1) \\
    (y_2,Y_2) &= (y_1, Y_1 + X_2 - y_1 \rhd X_2) = (y_1, Y_1 + X_1 - y_1 \rhd X_1) \\
    (y_3, Y_3) &= (y_2, Y_2 + Z_1 - y_2^{-1} \rhd Z_1) \\
    &= (y_1, Y_1 + X_1 - y_1 \rhd X_1 + Z_1 - y_1^{-1} \rhd Z_1) \\
    (z_2, Z_2) &= (y_2^{-1}z_1y_2, y_2^{-1} \rhd Z_1)= (y_1^{-1}z_1y_1, y_1^{-1} \rhd Z_1) \\
    (z_3, Z_3) &= (z_2, Z_2) = (y_1^{-1}z_1y_1, y_1^{-1} \rhd Z_1) 
    \end{align*}}
         \end{minipage}  \\ 
 && \Block{1-1}{\small{Longitudes}} & \begin{minipage}{0.1\textwidth}{\small \begin{align*}      
  P_D(x_1,x_3) &= (y_1,0)(x_2,X_2)^{-1}(1,0) =(y_1x_1^{-1}, -x_1 \rhd X_1) \\
  P_D(y_1,Y_3) &= (1,Z_1)^{-1}(1,y_1 \rhd X_2) = (1, - Z_1 + y_1 \rhd X_1) \\
  P_D(z_1,z_3) &= (1,0)(y_2,0)^{-1}(z_1,Z_1) = (y_1^{-1}z_1, Z_1)
    \end{align*}}\end{minipage} \\ 
 & \Block{2-1}{             \begin{tikzpicture}[scale=0.6, line width=1pt, >=stealth]
              \draw[gray, dashed, line width =1](-1,-2) -- (-1,1);
    \draw[gray, dashed, line width =1](-1,1) -- (3,1);
     \draw[gray, dashed, line width =1](3,1) -- (3,-2);
    \draw[gray, dashed, line width =1](3,-2) -- (-1,-2);

\begin{scope}[xshift=0cm]

  \draw [<-](0,1) -- (0,0) ;
  \draw [<-](2,1) -- (1,0) ;
  
  \draw (2, 0) -- (2, -1);

  \draw[white, line width=6pt] (1,1) -- (2,0);

  \draw [-](2,0) -- (1,1); 

  \draw (0,0) -- (1,-1);
  
  \draw (1,0) -- (0,-1);

  \draw [-](2,-2) -- (1,-1); 
  \draw[white, line width=6pt] (2,-1) -- (1,-2);

\draw [-](0,-1) -- (0,-2) ;
\draw  [->](2,-1) -- (1, -2);

  \node at (-0.1,1.1) {\small };
  \node at (1.1,1.1) {\small };

   \draw[black, line width =1](0.5,-0.5) circle (5pt);

    \node at (-0.3,1.3) {\small $x_3$ };
  \node at (0.9,1.3) {\small $y_1$ };
  \node at (2.3,1.3) {\small $z_3$ };

  \node at (-0.3,-2.3) {\small $z_1$ };
  \node at (0.9,-2.3) {\small $y_3$ };
  \node at (2.3,-2.3) {\small $x_1$ };

   \node at (0.7,0.1) {\small $z_2$ };
  \node at (2.4,-0.5) {\small $y_2$ };
  \node at (1.3,-0.8) {\small $x_2$ };

\end{scope}

         \end{tikzpicture} } & \Block{1-1}{\small{Relations}} & \begin{minipage}{0.1\textwidth}
             {\small \begin{align*}       
             (x_2,X_2) &= (y_2x_1y_2^{-1}, y_2 \rhd X_1) = (y_1x_1y_1^{-1}, y_1 \rhd X_1) \\
    (x_3,X_3) &= (x_2, X_2) = (y_1x_1y_1^{-1}, y_1 \rhd X_1)\\
    (y_2,Y_2) &= (y_1, Y_1 + Z_2 - y_1^{-1} \rhd Z_2) = (y_1, Y_1 + Z_1 - y_1^{-1} \rhd Z_1) \\
    (y_3, Y_3) &= (y_2, Y_2 + X_1 - y_2 \rhd X_1) \\
    &= (y_1, Y_1 + Z_1 - y_1^{-1} \rhd Z_1 + X_1 - y_1 \rhd X_1) \\
    (z_2, Z_2) &= (z_1, Z_1) \\
    (z_3, Z_3) &= (y_1^{-1}z_2y_1, y_1^{-1}\rhd Z_2) = (y_1^{-1}z_1y_1, y_1^{-1}\rhd Z_1) 
    \end{align*}}
         \end{minipage}  \\ 
 && \Block{1-1}{\small{Longitudes}} & \begin{minipage}{0.1\textwidth}
             {\small \begin{align*}   
             P_D(x_1,x_3) &= (1,0)(y_2,0)(x_1,X_1)^{-1} =(y_1x_1^{-1}, -x_1 \rhd X_1) \\
  P_D(y_1,Y_3) &= (1,y_2 \rhd X_1)(1,Z_2)^{-1} = (1,y_1 \rhd X_1 - Z_1)\\
  P_D(z_1,z_3) &= (y_1,0)^{-1}(z_2,Z_2)(1,0) = (y_1^{-1}z_1, Z_1)
    \end{align*}}
         \end{minipage}   
\end{NiceTabular}
\caption{Overpassing forbidden moves}
%\label{calculations}
\end{table}

 \clearpage
 \begin{flushleft}
 \bibliographystyle{alpha}
 \bibliography{Welded}
 \end{flushleft}

\end{document}